\documentclass[10pt,leqno]{article}
\usepackage[paperwidth=6.75in,paperheight=10in,
  textwidth=5.125in,textheight=598pt,centering]{geometry}
\usepackage{amssymb,mathtools,amsthm}
\usepackage{enumitem,booktabs,array,graphicx,needspace}
\usepackage{algorithm}
\usepackage[noend]{algpseudocode}
\usepackage{xcolor,ifpdf,titlesec}
\usepackage[
  hypertexnames=false,
  colorlinks=true,
  linkcolor=black,
  citecolor=black,
  urlcolor=black
]{hyperref}
\graphicspath{{figures/}}
\setlist[enumerate]{
  topsep=2pt,
  itemsep=2pt,
  parsep=0pt,
  partopsep=0pt
}

\numberwithin{equation}{section}
\numberwithin{algorithm}{section}
\newtheorem{theorem}{Theorem}[section]
\newtheorem{lemma}[theorem]{Lemma}
\newtheorem{proposition}[theorem]{Proposition}
\newtheorem{corollary}[theorem]{Corollary}
\newtheorem{assumption}[theorem]{Assumption}
\newtheorem{condition}{Condition}
\renewcommand{\thecondition}{\ifcase\value{condition}\or G\or V\fi}
\theoremstyle{remark}
\newtheorem{remark}[theorem]{Remark}

\newcommand{\email}[1]{\href{mailto:#1}{\nolinkurl{#1}}}
\newenvironment{keywords}
  {\par\smallskip\small\noindent\textbf{Key words.}\ }{\par}
\newenvironment{MSCcodes}
  {\par\smallskip\small\noindent\textbf{MSC codes.}\ }{\par}

\newcommand{\R}{\mathbb R}\newcommand{\E}{\mathbb E}\newcommand{\Prob}{\mathbb P}
\newcommand{\eps}{\varepsilon}\newcommand{\Bin}{B_{\rm in}}
\newcommand{\norm}[1]{\left\lVert#1\right\rVert}
\newcommand{\ip}[2]{\left\langle #1,#2\right\rangle}
\newcommand{\ceil}[1]{\left\lceil #1\right\rceil}
\newcommand{\prox}{\operatorname{prox}}\newcommand{\dom}{\operatorname{dom}}
\newcommand{\Hfun}{\mathsf H}\newcommand{\Phiinf}{\Phi_{\inf}}
\newcommand{\cF}{\mathcal F}\newcommand{\Gsig}{\mathcal G}
\newcommand{\GEN}{\texttt{GEN}}\newcommand{\VAL}{\texttt{VAL}}
\newcommand{\accept}{\mathrm{accept}}\newcommand{\reject}{\mathrm{reject}}
\newcommand{\run}{\mathrm{run}}
\newcommand{\SPECTRA}{\textup{\textsc{Spectra}}}
\newcommand{\sv}{\sigma_{\rm v}}
\newcommand{\rev}[1]{#1}
\newcommand{\mgrev}[1]{{#1}}

\usepackage{microtype}
\AddToHook{para/begin}{\looseness=-1}

\titleformat{\section}[runin]{\normalfont\bfseries}
  {\thesection.}{.5em}{}[.]
\titleformat{\subsection}[runin]{\normalfont\bfseries}
  {\thesubsection.}{.5em}{}[.]
\titleformat{\subsubsection}[runin]{\normalfont\bfseries}
  {\thesubsubsection.}{.5em}{}[.]
\titlespacing{\section}
  {1.5em}{1.6ex plus .5ex minus .2ex}{.5em}
\titlespacing{\subsection}
  {1.5em}{1.2ex plus .5ex minus .2ex}{.5em}
\titlespacing{\subsubsection}
  {1.5em}{1.2ex plus .5ex minus .2ex}{.5em}
\titleformat{name=\section,numberless}[block]
  {\normalfont\bfseries}{}{0pt}{}
\titlespacing{name=\section,numberless}{0pt}{1ex}{.5ex}

\title{\bfseries SPECTRA: Stochastic Proximal-Gradient with\\
Explicit Certification for Stationarity,\\
Restarts, and Adaptivity%
\thanks{This work was supported in part by the Office of
Naval Research under Grants N00014-24-1-2628 and
N00014-24-1-2666.}}
\date{}

\author{Mert G\"urb\"uzbalaban\thanks{Department of Management Science and Information Systems, Rutgers University, Piscataway, NJ 08854 (\email{mg1366@rutgers.edu}, \email{mak555@scarletmail.rutgers.edu}).}
\and Mustafa A. Kutbay\footnotemark[2]
\and N. Serhat Aybat\thanks{Department of Industrial and Manufacturing Engineering, Pennsylvania State University, University Park, PA 16802 (\email{nsa10@psu.edu}).}}

\ifpdf
\hypersetup{
  pdftitle={SPECTRA: Stochastic Proximal-Gradient with Explicit Certification for Stationarity, Restarts, and Adaptivity},
  pdfauthor={M. Gurbuzbalaban, M. A. Kutbay, and N. S. Aybat}
}
\fi

\begin{document}
\maketitle

\begin{abstract}
Complexity guarantees for stochastic nonconvex optimization typically
bound the expected stationarity residual of a randomly selected iterate;
they do not certify the point actually returned. To minimize the sum of
a smooth, possibly nonconvex expectation and a proper closed convex
function, we develop \SPECTRA{}, a restart-and-certify framework that
separates candidate generation from certification. A generator produces
candidates by stochastic proximal-gradient steps, using estimates of the
unknown smoothness and variance constants. A validator tests each
candidate on fresh samples, with a preassigned share of the failure
budget $\bar p$; after repeated rejections, both estimates increase
geometrically. Under abstract conditions on both components, \SPECTRA{}
stops almost surely, and its output has proximal-gradient residual at
most $\varepsilon$ with probability at least $1-\bar p$. With \SPECTRA{}, the expected number of stochastic
gradient evaluations, including validation, is
$O(\varepsilon^{-4}+\varepsilon^{-2}\log(1/\bar p))$ with fixed batches
and, under mean-square smoothness,
$O(\varepsilon^{-3}+\varepsilon^{-2}\log(1/\bar p))$ with variance
reduction. For bounded noise,
these bounds hold for two sequential validators: a Bennett-type
sample-variance test and a new empirical Bernstein test that, given a
range bound, adapts its sample size to the local variance. Both
extend to unbounded noise under a sub-Gaussian tail condition. With exact gradients, we recover the
$O(\varepsilon^{-2})$ rate. We illustrate certified stopping on a
synthetic problem, with and without $\ell_1$ regularization, and in
training comment-moderation classifiers on real data; in both settings,
variance reduction lowered the median total cost per certified run.
\end{abstract}


\begingroup
\setlength{\parindent}{1.5em}
\setlength{\parskip}{2pt plus .5pt minus .5pt}
\setlength{\emergencystretch}{2em}
\vspace{1in}
\section{Introduction}\label{sec:intro}
Reliable stopping criteria are fundamental to optimization.
For stochastic first-order methods in nonconvex optimization,
typical complexity results guarantee that, after a prescribed
number of stochastic gradient evaluations, a randomly selected
iterate has a small stationarity residual in expectation
\cite{bottou2018,ghadimi2013}. Such guarantees do not directly provide an implementable
stopping rule. Moreover, the prescribed stepsizes, batch
sizes, and iteration budgets often depend on smoothness
and noise parameters that are rarely known in practice.

Even with well-chosen stepsizes and batch sizes, the computational
effort required to reach a prescribed stationarity tolerance
can vary substantially across independent runs. Pilot runs may
help select an iteration budget, but the chosen budget alone
cannot certify that the point returned in a subsequent run
meets the tolerance. This difficulty also arises in automated
machine learning, where many candidate models are trained
with limited human intervention
\cite{li2018hyperband,feurer2022autosklearn}.

With access to exact gradients, checking whether a given
point satisfies the stationarity requirement is straightforward.
In stochastic optimization, however, the objective typically
involves an expectation whose gradient may be infeasible to
evaluate exactly. Approximating the expectation by a sample
average of $n$ terms generally requires $n$ stochastic gradient
evaluations per candidate to compute the corresponding gradient,
which remains an estimate of the true gradient. While increasing
the sample size improves estimation accuracy, using excessively
large batches can make certification prohibitively expensive,
especially when many candidates are tested. Moreover, when
the noise level is unknown, determining how many samples
suffice is itself a statistical problem. The challenge is
therefore to certify stationarity at a prescribed confidence
level using only stochastic gradients, while keeping the cost
of certification small relative to that of optimization.

We study this question for the composite stochastic optimization problem
\begin{equation}\label{eq:problem}
 \min_{x\in\R^d}\;\Phi(x):=f(x)+g(x),\qquad f(x):=\E[F(x,\xi)],
\end{equation}
where $f$ is smooth and possibly nonconvex, $g$ is proper, closed,
and convex, and only unbiased stochastic gradients
$\nabla F(x,\xi)$ are available. We measure stationarity using
the proximal-gradient mapping $G_\eta(x)$ defined in
\eqref{eq:gen-map}, which reduces to $\nabla f(x)$ when
$g\equiv0$. Given a tolerance $\eps>0$ and a failure budget
$\bar p\in(0,1)$, we seek a method that determines when to
stop and returns a point $x_{\rm out}$ and a stepsize
$\eta_{\rm out}$ satisfying
$\norm{G_{\eta_{\rm out}}(x_{\rm out})}\le\eps$ with
probability at least $1-\bar p$.
Remark~\ref{rem:scale} discusses the role of the returned
stepsize when $g\not\equiv0$.

Two observations guide our approach. First, a stochastic
proximal-gradient trial can produce a point within tolerance
even when the stepsize is too large or the batch size too
small for the usual convergence guarantees to apply. By
testing the point directly, we can stop without first
determining whether the trial parameters were well chosen. Second, certification does not require a precise estimate of
the local noise variance. A small residual computed from the
sample mean gradient can arise by chance, and individual
stochastic gradients can vary widely even at a stationary
point. We use the sample variance to assess whether the
gradient estimate is accurate enough to support a decision.
\mgrev{If the evidence is inconclusive, further sampling
at the same point may suffice to certify it, saving an
entire optimization trial.} This raises a natural question about the cost of confidence. For fixed
$\eps$, can we certify stationarity with arbitrarily high
confidence while keeping the expected cost of generating
candidates uniformly bounded? 

We show that this is possible with \SPECTRA{} (\textbf{S}tochastic
\textbf{P}roximal-Gradient with \textbf{E}xplicit
\textbf{C}er\textbf{t}ification for Stationarity,
\textbf{R}estarts, and \textbf{A}daptivity). In each trial,
a \emph{generator} proposes a candidate using estimates of the
smoothness constant $L$ and the noise level $\sigma$, where
$\sigma^2$ bounds the variance of the stochastic gradients. A \emph{validator} then tests the candidate using fresh
stochastic gradients drawn independently of the optimization
trial. Validation is \emph{sequential}: at each stage, the
validator accepts the candidate, rejects it, or draws
additional samples at the same point.
\SPECTRA{} stops at the first acceptance. After repeated
rejections, it increases both estimates geometrically and
begins a new round of trials from the initial point.

\mgrev{Sequential sampling poses two statistical challenges.
Within a trial, the same observations determine when to stop
sampling and whether to accept the candidate. A confidence
bound for a fixed sample size need not remain valid at this
data-dependent stopping time. Across trials, each new
candidate creates another opportunity for false acceptance.
We therefore allocate the failure budget $\bar p$ across
all trials and validation stages. Under our validation
assumptions, the probability of ever accepting a point with
residual above $\eps$ is at most $\bar p$, regardless of
how many candidates are tested.} \SPECTRA{} requires no prior knowledge of $L$ or $\sigma$
and uses neither function values nor a prescribed total
iteration budget. Under the assumptions summarized below,
it stops almost surely. Our default restart schedule keeps
the expected cost of generating candidates uniformly
bounded in $\bar p$, so that the factor $\log(1/\bar p)$
enters only the expected validation cost.
For fixed $\bar p$, the expected total validation cost,
including the cost of testing rejected candidates, is
$\widetilde O(\eps^{-2})$, where $\widetilde O$
suppresses logarithmic factors. Thus, certification incurs
a lower-order cost in $\eps$ than candidate generation.
The expected total number of stochastic gradient
evaluations, including validation, remains
$O(\eps^{-4})$ with fixed batches and, under mean-square
smoothness, $O(\eps^{-3})$ with variance reduction. These rates match the dependence on $\eps$ in classical
bounds for methods given $L$ and $\sigma$
\cite{ghadimi2013,fang2018spider} and in the lower bounds
for the corresponding bounded-variance oracle models
\cite{arjevani2023}.

\subsection{\textbf{Contributions}}
To state our contributions, we briefly describe the
restart mechanism. Fix initial estimates $L_0,\sigma_0>0$
and a factor $\gamma\in(0,1)$. At \emph{level}
$\ell=0,1,\ldots$, our generators use the proxies
\[
    L_\ell:=L_0\gamma^{-\ell},
    \qquad
    \sigma_\ell:=\sigma_0\gamma^{-\ell}
\]
in place of $L$ and $\sigma$, respectively, where
$\sigma^2$ is a uniform upper bound on the noise variance. The method performs at most
$R_\ell$ trials at this level, each starting from the
initial point $x^0$. If all candidates are rejected,
it proceeds to the next level. The residual of a candidate
$x$ is measured by $\norm{G_{\eta_\ell}(x)}$, where
$\eta_\ell$ is the stepsize of the generator at that level. For our two generators, we call a level \emph{safe} if
$L_\ell\ge L$ and $\sigma_\ell\ge\sigma$. Let $\bar\ell$ denote the first safe level and write
$\widehat L:=L_{\bar\ell}$ and
$\widehat\sigma:=\sigma_{\bar\ell}$.
These quantities enter only the analysis. In particular,
\SPECTRA{} can certify a candidate and stop before reaching
the first safe level. Our five main contributions are as follows.

\emph{(i) An abstract restart-and-certify theorem}
(Theorem~\ref{thm:abstract}).
We give a condition on the validator
(Condition~\ref{cond:V}) under which, with probability
at least $1-\bar p$, every tested candidate with residual
at most $\eps/2$ is accepted and every candidate with
residual above $\eps$ is rejected. This guarantee requires
no convergence assumptions on the generator.
If, in addition, the generator produces such good candidates
with probability bounded away from zero at safe levels
(Condition~\ref{cond:G}), then \SPECTRA{} stops almost
surely. We bound the expected total cost by the cost bound
below the first safe level plus a restart tail, which is
finite for linearly growing restart counts whenever
per-trial cost bounds grow at most geometrically
(Corollary~\ref{cor:linear}).

\emph{(ii) Two stochastic proximal-gradient generators}
(section~\ref{sec:generators}).
We establish Condition~\ref{cond:G} for fixed-batch
proximal stochastic gradient (PSG) and, under mean-square
smoothness (Assumption~\ref{ass:mss}), for a
variance-reduced (VR) generator of SARAH/SPIDER type
\cite{fang2018spider,nguyen2017sarah}.
Both generators use a supplied upper bound $\Delta_0>0$
on the initial objective gap $\Phi(x^0)-\inf_x\Phi(x)$
to determine their trial lengths.
At every safe level, each generator produces a candidate
with residual at most $\eps/2$ with conditional probability
at least $1/2$ per trial.
Under our default restart schedule, for sufficiently
small $\eps$, the expected total generation costs,
including all restarts, are
\[
\begin{cases}
O(\Delta_0\widehat L\widehat\sigma^2\eps^{-4}),
& \text{for PSG},\\
O(\Delta_0\widehat L\widehat\sigma\eps^{-3}
+\widehat\sigma^2\eps^{-2}),
& \text{for VR}.
\end{cases}
\]
The implied constants depend only on $\gamma$ and
$\bar\ell$, uniformly in $\bar p$.
Thus, variance reduction improves the leading dependence
on both the accuracy and the noise proxy. If no valid bound $\Delta_0$ is available, the gap can be
searched for in the same way as $L$ and $\sigma$, which
preserves these orders in $\eps$
(Remark~\ref{rem:unknown-gap}).
With exact gradients, the framework recovers the
classical $O(\eps^{-2})$ complexity
(Corollary~\ref{cor:det}).

\emph{(iii) Two sequential validators.}
We develop two sequential validators for bounded and
norm-sub-Gaussian noise. Both adapt their sampling effort
at a fixed candidate, drawing additional stochastic
gradients whenever the available evidence is insufficient
to accept or reject it, without restarting the optimization.

The Bennett validator (section~\ref{sec:bennett}) builds
on the sample-variance test of SGDA-B \cite{aybat2026sgdab}
and its tail bounds. Starting from an initial variance
proxy $\sigma_{{\rm v},0}^2>0$, it applies the test with
slack $c\in(0,1]$ to a fresh batch at each stage.
If the test fails, it increases the variance proxy
geometrically and draws another batch at the same
candidate. Once the test passes, it accepts or rejects
the candidate using the residual estimated from that batch.
For noise bounded in norm by $B>0$, Bennett requires
no range bound when
$\eps\le c\,\sigma_{{\rm v},0}^2/(64B)$
(Remark~\ref{rem:bennett}). In this regime, its
per-call cost is
$\widetilde O(1+(B^2+\sigma_{{\rm v},0}^2)\eps^{-2})$
almost surely. Supplying an upper bound $\Bin\ge B$
removes the restriction on $\eps$.

Our empirical Bernstein (EB) validator
(section~\ref{sec:eb}) uses \emph{cumulative sampling}.
At each stage, it computes the sample mean and variance
from all stochastic gradients collected during the
current validation call. Thus, doubling the sample size
from $m$ to $2m$ requires only $m$ additional gradients. Since the stopping stage depends on the observed samples,
a fixed-sample confidence bound alone does not suffice.
We therefore establish a vector empirical Bernstein bound
that holds simultaneously at all stages
(Lemma~\ref{lem:eb}). To our knowledge, this is the first use of cumulative
empirical Bernstein sampling to certify the
proximal-gradient residual of an individual candidate
in nonconvex composite stochastic optimization.

For bounded noise, EB requires a positive range bound
$\Bin\ge B$ but no variance proxy. Its sample size
adapts to the local noise variance
$s^2(x):=\E\norm{\nabla F(x,\xi)-\nabla f(x)}^2$
at the candidate $x$, with a per-call cost of
$\widetilde O(1+s^2(x)\eps^{-2}+\Bin\eps^{-1})$
both with high probability and in conditional expectation.
Since Bennett can only increase its initial variance
proxy, EB can require substantially fewer samples when
$s^2(x)$ is small relative to $\sigma_{{\rm v},0}^2$,
as illustrated by our numerical experiments.
Here $\widetilde O$ suppresses validator-dependent
constants and logarithmic factors, including
$\log((d+1)/\bar p)$.

Appendix~\ref{app:sg} extends both validators to
norm-sub-Gaussian noise under a known uniform upper
bound on the ratio of the sub-Gaussian proxy to the
local noise variance wherever the latter is positive.
Neither the proxy nor the variance needs to be known.
Under this assumption, both validators are valid for
every $\eps>0$ without a range bound or any change
to the generators or restart schedule.

\emph{(iv) Certified stationarity and total complexity}
(Theorem~\ref{thm:main}).
For all four pairings of our two generators and two
validators under bounded validation noise, we establish
almost-sure termination and certify $\eps$-stationarity
of the returned point with probability at least $1-\bar p$.
Under our default linear restart schedule, for sufficiently
small $\eps$, the expected total number of stochastic
gradient evaluations, including all restarts and
validation calls, is
\[
\begin{cases}
O\bigl(\Delta_0\widehat L\widehat\sigma^2\eps^{-4}
+\eps^{-2}\log((d+1)/\bar p)\bigr),
& \text{for PSG},\\
O\bigl(\Delta_0\widehat L\widehat\sigma\eps^{-3}
+\eps^{-2}\log((d+1)/\bar p)\bigr),
& \text{for VR}.
\end{cases}
\]
The VR bound additionally requires mean-square smoothness
(Assumption~\ref{ass:mss}).
The implied constants in the generation terms depend
only on $\gamma$ and $\bar\ell$, uniformly in $\bar p$,
whereas the validation terms suppress problem- and
validator-dependent constants.
The leading generation terms absorb the lower-order
contributions $O(\widehat\sigma^2\eps^{-2})$ for VR
and $O(\eps^{-2}\log(1/\eps))$ for EB validation.
Thus, the logarithmic confidence factor
$\log(1/\bar p)$ enters only the lower-order validation
cost, leaving the expected generation cost bounded
uniformly in $\bar p$.
Corollary~\ref{cor:sg} extends the certification and
complexity guarantees to norm-sub-Gaussian noise
under condition~\eqref{sm:tail}.

\emph{(v) Numerical experiments}
(section~\ref{sec:experiments}).
On a synthetic nonconvex problem, with and without
$\ell_1$ regularization, and on a real-world comment
moderation task, we assess the returned certificates,
quantify the cost of certification, compare the two
validators, and benchmark \SPECTRA{} against four
adaptive methods.
All certified outputs had exact or independently
estimated residuals below tolerance.
In both settings, variance reduction lowered the
median total cost per certified run.
We find that on the synthetic problem, EB required fewer validation
samples in the median than Bennett for both generators
and both tolerances.

\subsection{\textbf{Relation to SGDA-B}}
The closest method to ours is SGDA-B \cite{aybat2026sgdab},
developed earlier by two of the present authors and their
collaborators for nonconvex--concave minimax problems.
Its strongly concave setting includes \eqref{eq:problem}
via $f(x)=\max_y\{f(x)-\mu\norm{y}^2/2\}$ for $\mu>0$.
Both methods certify stationarity with high probability
without knowing the smoothness and variance constants.
\SPECTRA{} adapts SGDA-B's geometric search over smoothness
and noise proxies, as well as its sample-variance test
and tail bounds for Bennett validation
(Lemma~\ref{lem:bennett}). Appendix~\ref{app:sg} also
adapts its norm-sub-Gaussian assumptions and uses its
concentration inequalities
\cite[Assumptions~5--6 and Theorem~33]{aybat2026sgdab}. Both methods use a supplied bound on the initial objective
gap to set the length of their optimization runs; in
\SPECTRA{}, the geometric search extends to this bound, so
that a valid one is not required
(Remark~\ref{rem:unknown-gap}). The two approaches differ in three fundamental respects.

\emph{Additional sampling can avoid restarting optimization.}
Consider a candidate with a small estimated residual
but a sample variance too large to establish the accuracy
of the estimate. The candidate may already be stationary.
In SGDA-B with unknown variance bounds, a failed variance
test triggers a new round of optimization.
\SPECTRA{} instead allows the validator to gather
additional evidence at the same candidate, potentially
saving an entire optimization trial.
Our Bennett validator increases its variance proxy
and draws a fresh batch. SGDA-B tests the selected candidate once per
backtracking iteration. Our EB validator requires
no variance proxy and uses \emph{cumulative sampling},
repeatedly assessing the accuracy of the gradient
estimate at the same candidate while retaining all
previous observations. This introduces an additional
statistical challenge. Even for a fixed candidate,
the number of samples is random and determined by
the observations themselves. A confidence bound valid
for a prescribed sample size need not remain valid
under such adaptive stopping. We address this difficulty
by establishing a vector empirical Bernstein bound
that holds simultaneously at all validation stages
(Lemma~\ref{lem:eb}).

\emph{Higher confidence need not increase the expected
optimization cost bound.}
SGDA-B uses separate failure budgets for exceeding its
backtracking bound and returning a point outside tolerance.
With both set to $\bar p$, it generates
$\ceil{\log_2(3/\bar p)}$ independent trajectories
before testing the candidate with the smallest estimated
residual \cite[Algorithm~1]{aybat2026sgdab}.
Increasing confidence therefore increases both the
number of trajectories and their batch sizes.
Under strong concavity in $y$, bounded noise and
sufficiently small $\eps$, the resulting high-probability
oracle bound is $O(\eps^{-4}\log^2(1/\bar p))$, proved
for known variance bounds
\cite[Theorem~23 and Remark~24]{aybat2026sgdab}
and stated for unknown bounds with a modified test
\cite[section~4.3.2, following Corollary~29]{aybat2026sgdab}.

By testing candidates individually, \SPECTRA{} can
stop after a single successful trial, regardless of
the prescribed confidence level. Indeed, fewer than
four trials are expected across all safe levels.
Under our default restart schedule, the logarithmic
confidence factor enters only the lower-order validation
cost, yielding an expected total cost of
$O(\eps^{-4}+\eps^{-2}\log(1/\bar p))$ for PSG with
Bennett validation, for fixed remaining parameters.
The restart schedule also offers a trade-off between
expected and high-probability computational guarantees.
Allowing more trials per level reduces the probability
of reaching more expensive levels and yields a
high-probability PSG generation cost bound of
$O(\eps^{-4}\log(1/\bar p))$ as $\bar p\downarrow0$,
while preserving the stationarity guarantee
(section~\ref{sec:complexity}).

\emph{A general framework accommodating multiple
generators and validators.}
SGDA-B establishes its guarantees for a specific
stochastic gradient descent--ascent scheme and its
associated stopping test. Theorem~\ref{thm:abstract}
allows any generator satisfying Condition~\ref{cond:G}
to be combined with any validator satisfying
Condition~\ref{cond:V}. We demonstrate this flexibility
by establishing guarantees for all four combinations
of our two generators and two validators.
In particular, \SPECTRA{} accommodates variance
reduction, which is not covered by the SGDA-B analysis.
Under mean-square smoothness, replacing PSG by VR
improves the expected generation cost bound from
$O(\eps^{-4})$ to $O(\eps^{-3})$ without modifying
either validator or the restart schedule.
\subsection{\textbf{Related work}}
\emph{Benchmark rates.}
Deterministic line searches adapt the stepsize to local
curvature with global guarantees
\cite{armijo1966,nocedal2006}.
For composite problems, proximal-gradient methods
employ analogous backtracking procedures
\cite{beck2017,beck2009}.
In the nonconvex setting, $O(L\Delta_0\eps^{-2})$
gradient evaluations suffice to obtain
$\norm{G_{1/L}(x)}\le\eps$
\cite[Theorem~10.15(c)]{beck2017}. Stochastic approximation \cite{robbins1951} and its mini-batch variants \cite{bottou2018} reach expected squared stationarity $\eps^2$ with $O(\eps^{-4})$ stochastic gradients when stepsizes and batch sizes are chosen from $L$ and $\sigma$ \cite{ghadimi2013,ghadimi2016}. \rev{Under mean-square smoothness, SPIDER
\cite[Theorem~1]{fang2018spider}, with a SARAH-type
recursive estimator \cite{nguyen2017sarah}, achieves
an expected gradient norm of $O(\eps)$ with
$O(\eps^{-3})$ stochastic gradients.
Related proximal variants use constant stepsizes
\cite{pham2020,wang2019spiderboost}.}

\emph{Line search and trust region.}
For smooth objectives, trust-region methods with
probabilistically accurate models achieve
$\norm{\nabla f(x_k)}\to0$ almost surely, with exact
function evaluations \cite{bandeira2014} or sufficiently
accurate stochastic function estimates \cite{chen2018}.
Under suitable model accuracy assumptions and with exact
function evaluations, Gratton et al.~\cite{gratton2018}
further establish an $O(\eps^{-2})$ iteration complexity
bound for reaching first-order $\eps$-stationarity,
both in expectation and with high probability.
Iteration complexity bounds for stochastic line-search
and trust-region methods hold in expectation
\cite{blanchet2019,cartis2018,paquette2020} and,
for tolerances above the thresholds imposed by
gradient and function-value errors, with high
probability \cite{cao2024,jin2024}. Line searches may use probabilistic Wolfe conditions
\cite{mahsereci2017} or an Armijo test on a common
minibatch \cite{vaswani2019}. In stochastic derivative-free optimization, Ding et al.~\cite{dingSequential} sequentially sample
noisy function differences to test for sufficient decrease.

Under persistent noise, meeting increasingly stringent
accuracy requirements can be computationally expensive.
For example, Chen et al.~\cite{chen2018} require model
gradient and function-value errors of order $\delta_k$
and $\delta_k^2$, respectively, with sufficiently high
conditional probability, where the trust-region radius
$\delta_k$ converges to zero almost surely.
Proposed batch sizes for gradient and function-value
estimation contain terms proportional to $r^{-2}$ and
$r^{-4}$, respectively, where $r$ denotes the current
trust-region radius in \cite{chen2018,jin2025sample}
and the estimated gradient norm in
\cite[section~2.3]{paquette2020}. Thus, under persistent
noise, sampling costs can grow as the
trust-region radius or estimated gradient norm decreases.

Recent work explicitly accounts for these sampling costs.
For smooth nonconvex expected-risk minimization,
Jin et al.~\cite[Theorems~5 and~7]{jin2025sample}
report high-probability bounds of $O(\eps^{-4})$
stochastic gradient evaluations and $O(\eps^{-6})$
function-value evaluations for first-order STORM and
SASS under their oracle assumptions and with update
factors chosen for the iteration horizon.
Ha et al.~\cite[Table~1 and Theorem~5.2]{ha2025complexity}
report almost-sure bounds on total sample counts ranging
from $\widetilde O(\eps^{-6})$ without common random
numbers to $\widetilde O(\eps^{-2})$ for first-order
ASTRO with common random numbers and smooth sample paths.

The sample complexity bounds of Jin et al.\ and
Ha et al.\ concern the work required to reach the first
iterate satisfying $\norm{\nabla f(x_k)}\le\eps$.
Since the true gradient is generally unavailable, the
algorithm cannot directly observe when this condition
is first met. As Blanchet et al.~\cite[p.~94]{blanchet2019}
explicitly acknowledge, their STORM complexity bounds
do not provide a stopping criterion guaranteeing
near-stationarity of the last iterate.
None of the line-search, trust-region, or direct-search
methods cited here provides a stopping test that uses
stochastic gradients alone to certify $\eps$-stationarity
of the returned point at a prescribed confidence level.
\SPECTRA{} sequentially tests each candidate using fresh
stochastic gradients and stops at the first acceptance
(Algorithm~\ref{alg:spectra}). Under the assumptions of
Theorem~\ref{thm:main}, the returned point satisfies
$\norm{G_{\eta_{\rm out}}(x_{\rm out})}\le\eps$ with
probability at least $1-\bar p$, without function
evaluations or a relative gradient accuracy requirement
at every iteration.

\emph{Adaptive stepsizes.} \mgrev{Several stochastic methods adapt their stepsizes without
prior knowledge of $L$. The stochastic line search SLAM
\cite{wang2025slam} for composite problems uses common random
numbers and periodically resets its trial stepsize to $s$.
With batch sizes and reset periods proportional to a prescribed
iteration budget $K$, a uniformly sampled iterate $\widetilde x$
satisfies $\E\norm{G_s(\widetilde x)}^2=O(K^{-1})$.
A schedule independent of $K$ gives $O(\log(K)/K)$
\cite[Theorem~1(i) and Corollary~1]{wang2025slam}.
For a fixed batch-size multiplier, the sample complexity
bound in \cite[Theorem~1]{wang2025slam} contains a term
of order $\sigma^4\eps^{-4}$. The improved dependence
$\sigma^2\eps^{-4}$ in \cite[Remark~3(II)]{wang2025slam}
is obtained by tuning the parameters using $L$, $\sigma^2$,
and the initial objective gap. \SPECTRA{} requires neither $L$ nor $\sigma^2$
nor a prescribed total iteration budget. Given an
upper bound $\Delta_0$ on the initial objective gap,
with $L_0=\sigma_0=1$ and
$\kappa=\max\{1,L,\sigma\}$, the expected optimization
cost as $\eps\downarrow0$ is
$\widetilde O(\Delta_0\kappa^3\eps^{-4})$ for PSG
and, under mean-square smoothness,
$\widetilde O(\Delta_0\kappa^2\eps^{-3})$ for VR.
If no gap bound is available, we can also search
for it geometrically (Remark~\ref{rem:unknown-gap}). In this case, with all three initial proxies set to one, i.e.  $L_0=\sigma_0=\Delta_0=1$,  and
$\kappa_\Delta:=\max\{1,L,\sigma,\Delta_\star\}$,
where $\Delta_\star:=\Phi(x^0)-\inf_x\Phi(x)$,
the corresponding bounds become
$\widetilde O(\kappa_\Delta^4\eps^{-4})$ and
$\widetilde O(\kappa_\Delta^3\eps^{-3})$, respectively.
With a supplied gap bound, the dependence on $\sigma$
is at most cubic for PSG and quadratic for VR, up to
logarithmic factors, and disappears from both bounds
when $\sigma\le\max\{1,L\}$. Searching additionally
for the initial gap increases these worst-case exponents
to four and three, respectively, while preserving the
dependence on $\eps$. When all initial proxies are
within fixed factors of their respective constants,
we recover $O(\Delta_\star L\sigma^2\eps^{-4})$
for PSG and $O(\Delta_\star L\sigma\eps^{-3})$
for VR
(Appendix~\ref{app:sg-generation} and
Remark~\ref{rem:unknown-gap}).
Both generators admit high-probability certification
through our validation framework.}

For smooth nonconvex objectives ($g\equiv0$),
AdaGrad-Norm \cite[Theorem~2.1]{ward2020} matches
the convergence rate of tuned SGD up to a logarithmic
factor at the best iterate, without knowledge of $L$
or $\sigma$. Under sub-Gaussian-type assumptions on the gradient
noise, high-probability bounds on the average squared
gradient norm have been established for AdaGrad-type
stepsizes \cite{attia2023,kavis2022,liu2023}.
Since the true gradient norms are generally unobservable,
these guarantees do not directly provide a stopping
test that certifies the stationarity of an individual
iterate using stochastic gradients alone. \mgrev{STORM+ \cite[Theorem~1]{levy2021} uses adaptive
recursive momentum and achieves an expected gradient
norm of at most $\eps$ in $O(\eps^{-3})$ stochastic
gradient evaluations without large batches or prior
knowledge of the problem constants. Its analysis
assumes a bounded objective range, uniformly bounded
stochastic gradients, bounded variance, and uniform
samplewise smoothness. The guarantee concerns a
randomly selected iterate after a prescribed budget
and does not provide a stopping test certifying
the returned point.} \rev{For smooth nonconvex optimization over compact convex
sets, the stochastic projected gradient methods of
Lan et al.~\cite{lan2024} adapt their stepsizes without
prior knowledge of $L$. Their sample complexity bounds
for achieving an expected squared projected-gradient
norm of at most $\eps^2$ at a randomly selected iterate
have leading terms of order
$\widetilde O(\sigma^2\eps^{-4})$ without variance
reduction and $\widetilde O(\sigma\eps^{-3})$ with
variance reduction. The batch sizes or epoch lengths
used to obtain these rates require estimates of
$\sigma^2$
\cite[Sections~3.2 and~4.2]{lan2024}. The two adaptive stochastic proximal-gradient methods
of Yuan~\cite[Theorems~5.6 and~5.8]{yuan2025} require
neither $L$ nor $\sigma$ and accommodate certain
nonconvex regularizers. Under almost surely bounded
stochastic gradients, they attain
$\E[\operatorname{dist}(0,\nabla f(x)+\partial g(x))]
\le\eps$ at a uniformly selected iterate using
$\widetilde O(\eps^{-2}+\sigma^2\eps^{-4})$ and
$\widetilde O(\eps^{-2}+\sigma\eps^{-3})$ stochastic
gradient evaluations, respectively, the latter under
uniform samplewise smoothness. These guarantees hold
in expectation and do not provide a stopping test
certifying the stationarity of the returned iterate.}

For smooth, lower-bounded nonconvex objectives with
norm-sub-Gaussian gradient noise, Khaled and Jin
\cite[Assumption~4.1 and Theorem~6]{khaled2024} show
that Restarted SGD matches the high-probability rate
of tuned SGD up to polylogarithmic factors, given
intervals containing the smoothness constant,
the noise tail scale, and the initial objective gap.
Concurrently, Attia and Koren
\cite[Theorem~1]{attia2024} obtain a similar
high-probability guarantee under bounded gradient
noise by performing a geometric search over SGD
stepsizes, given an interval containing the
theoretically optimal stepsize. \SPECTRA{} also starts from hints, $L_0$ and $\sigma_0$, but its cost bounds depend polynomially, through $\widehat L$ and $\widehat\sigma$, on their distance from $L$ and $\sigma$, so it is not tuning-free in this sense. \rev{Some of these methods provide high-probability guarantees
for a point selected within a prescribed budget
\cite{attia2024,khaled2024}, but their selection rules do not
test whether the candidate meets a prescribed stationarity
tolerance before stopping. For problems of the form~\eqref{eq:problem} satisfying
our validation assumptions, \SPECTRA{} can certify
candidates produced by any of these methods.
Certification requires only Condition~\ref{cond:V}.
Almost-sure termination and the expected complexity
bounds additionally require Condition~\ref{cond:G}
and the corresponding cost bounds.}

\emph{Stopping tests.}
Assessing a candidate solution by sampling is classical in stochastic programming, where sequential procedures stop when an estimate of the optimality gap of a candidate is small and come with a probabilistic guarantee on the returned solution \cite{bayraksan2011}.  For smooth nonconvex objectives, Patel \cite{patel2022}
develops stopping criteria for SGD without requiring
knowledge of $L$. Under a uniform variance bound
$\sigma^2$, his gradient-estimation criterion stops
almost surely if $\liminf_{j\to\infty}N_j>\sigma^2/\eps^2$,
where $N_j$ is the number of fresh gradients at the $j$th
check \cite[Proposition~1]{patel2022}. When $\sigma^2$
is unknown, letting $N_j\to\infty$ suffices.
Patel derives per-test sample-size bounds and controls
false negatives, while leaving meaningful control of
premature termination to future work
\cite[section~3.3]{patel2022}. No overall sample
complexity bound is provided. \SPECTRA{} controls
both types of errors, provides a high-probability
stationarity certificate, and bounds the total
expected sample complexity.

Aolaritei and Jordan \cite{aolaritei2025} develop
anytime-valid stopping rules for SGD under conditionally
sub-Gaussian gradient noise. Their observable nonconvex
certificate uses stochastic gradients, the initial
objective value (or an upper bound on the initial gap),
and bounds on smoothness, the sub-Gaussian noise parameter,
and the true gradient norms along the trajectory
\cite[Assumption~1.2(ii) and Corollary~2.6]{aolaritei2025}.
It controls a stepsize-weighted average of squared
gradient norms, which equals the conditional expectation
of the squared gradient norm of an iterate sampled
proportionally to the stepsizes, given the realized
trajectory. We observe that applying Markov's inequality
to this conditional expectation, with confidence level
$1-\bar p/2$ and stopping threshold $\bar p\eps^2/2$,
yields an $\eps$-stationarity guarantee for the sampled
iterate with probability at least $1-\bar p$.
For $\eta_t=\eta_0/\sqrt{t}$, this conversion yields
an expected cost of
$\widetilde O(\eps^{-4}\bar p^{-2})$ stochastic gradients
\cite[sections~3 and~3.1, Theorem~3.5]{aolaritei2025}.
\SPECTRA{} accommodates composite objectives and directly
certifies the returned candidate without prior knowledge
of $L$ or $\sigma$ and without assuming uniformly bounded
gradient norms along the trajectory. Under its default
restart schedule, the logarithmic confidence factor
enters only the expected validation cost.

\rev{For smooth finite-sum problems, Yu and Li
\cite[Algorithm~2 and Theorem~4.5]{yu2026reshuffling}
develop a stopping criterion for random reshuffling
with a high-probability stationarity guarantee. Their test reuses gradients accumulated over a full
epoch, and their prescribed stepsizes depend on $L$
and a bound involving the initial objective value
and componentwise lower bounds
\cite[Lemma~3.2 and (4.4)]{yu2026reshuffling}.
\SPECTRA{} addresses composite expectation problems
and certifies individual candidates without requiring
knowledge of $L$ or a finite-sum representation. SPIDER \cite{fang2018spider,fang2018spiderextended}
includes a stopping test based on its recursive gradient
estimator, with a high-probability guarantee under
samplewise smoothness and almost surely bounded gradient
noise, requiring known $L$ and $\sigma$
\cite[(3.4), Assumption~2 and Theorem~4]{fang2018spiderextended}.
The authors also outline an alternative strategy
\cite[p.~13]{fang2018spiderextended}
for amplifying their guarantee in expectation by
estimating the gradient norm at each output using
$\widetilde O(\eps^{-2})$ additional stochastic gradients
and restarting upon failure, up to $O(\log(1/\bar p))$
times. \SPECTRA{} develops this verify-and-restart principle
for unknown $L$ and $\sigma$, with sequential validators
and a summable allocation of the failure budget across
validation calls. Our framework also accommodates
unbounded, norm-sub-Gaussian gradient noise under
the relative tail condition of Appendix~\ref{app:sg}.
}

\emph{High probability for a prescribed budget.}
\rev{Under light-tailed noise, Liu et al.~\cite{liu2023}
establish high-probability bounds on the average
squared gradient norm over a prescribed iteration budget.} The two-phase methods of \cite{ghadimi2013,ghadimi2016}
use $L$ and $\sigma^2$ to prescribe computational
budgets for high-probability stationarity guarantees.
They generate $\Theta(\log(1/\bar p))$ independent
candidates and return the one with the smallest estimated
residual, without an acceptance test against the prescribed
tolerance. Under light-tailed noise, optimization and
post-optimization require $O(\eps^{-4}\log(1/\bar p))$
and $O(\eps^{-2}\log^2(1/\bar p))$ stochastic gradients,
respectively
\cite[Corollary~2.5 and (2.38)]{ghadimi2013},
\cite[Corollary~5 and (4.43)]{ghadimi2016}.  \SPECTRA{} requires neither $L$ nor
$\sigma^2$, stops upon certification, and confines the
logarithmic confidence factor to the lower-order
validation cost in its expected complexity bounds.

\emph{Concentration tools.}
Sample-variance tests have been used in adaptive
sampling methods \cite{bollapragada2018,byrd2012}
to select batch sizes that yield sufficiently
accurate search directions. In \SPECTRA{}, such
tests serve a different purpose: they help determine
whether the available samples suffice to certify
stationarity of a candidate at a prescribed
confidence level. Empirical Bernstein bounds \cite{audibert2009,maurer2009}
have been used to develop sequential stopping rules
for scalar mean estimation \cite{mnih2008}.
\rev{Martínez-Taboada and Ramdas \cite{martinez2026}
establish dimension-free empirical Bernstein bounds
for vector-valued mean estimation in smooth Banach
spaces, valid at data-dependent stopping times.
Inspired by these statistical approaches, we develop
a sequential empirical Bernstein validator for
certifying the stationarity of individual candidates
in stochastic composite optimization.
Using matrix concentration \cite{Tropp2012}, we
derive simultaneous bounds on the gradient estimation
error and the empirical variance, with logarithmic
dependence on $d$ (Lemma~\ref{lem:eb}).
These bounds allow us to establish the validity
of the certificate and to quantify the sample cost
of reaching a validation decision, both with high
probability and in conditional expectation
(Theorem~\ref{thm:eb}).}
\par\endgroup
\Needspace{6\baselineskip}
\section{Setting and the restart-and-certify framework}\label{sec:framework}
\subsection{Setting}
We consider problem \eqref{eq:problem}, and we measure stationarity by the proximal-gradient mapping
\begin{equation}\label{eq:gen-map}
        G_\eta(x;v):=\eta^{-1}\bigl(x-\prox_{\eta g}(x-\eta v)\bigr),
        \qquad G_\eta(x):=G_\eta(x;\nabla f(x)),
\end{equation}
where $\eta>0$, $v\in\R^d$, and $\prox_{\eta g}(y):=\operatorname*{arg\,min}_{u}\{g(u)+\frac1{2\eta}\norm{u-y}^2\}$.  We call $\norm{G_\eta(x)}$ the \emph{residual} of $x\in\dom g$ for the stepsize $\eta$, and $x$ is \emph{$(\eps,\eta)$-stationary} if $\norm{G_\eta(x)}\le\eps$; the residual of a candidate produced by the method is always taken with the stepsize of its level.  Costs are counted in evaluations of stochastic gradients.  Vector norms are Euclidean and matrix norms are spectral norms, $a\vee b:=\max\{a,b\}$, $\ceil{a}_+:=\ceil a\vee0$, and $\Hfun(u):=(1+u)\log(1+u)-u$ for $u\ge0$ is the function appearing in Bennett's inequality \cite{BoucheronLugosiMassart}.\looseness=-1 

\begin{assumption}[Composite smoothness]\label{ass:smooth}
The function $g:\R^d\to\R\cup\{+\infty\}$ is proper, closed, and convex; $f$ is differentiable on an open set containing $\dom g$ and $\nabla f$ is $L$-Lipschitz on $\dom g$ for a finite constant $L>0$; $\Phi$ is bounded below by $\Phiinf$; and a number $\Delta_0>0$ with $\Delta_0\ge\Phi(x^0)-\Phiinf$ is available for the initial point $x^0\in\dom g$.
\end{assumption}
The requirement that $\Delta_0$ be a valid bound is not essential:
Remark~\ref{rem:unknown-gap} removes it by searching for the gap in the
same way as for $L$ and $\sigma$, starting from an arbitrary $\Delta_0>0$.
\begin{assumption}[Stochastic oracle]\label{ass:oracle}
There is a finite constant $\sigma\ge0$ such that, for every $x\in\dom g$, $\E[\nabla F(x,\xi)]=\nabla f(x)$ and $\E\norm{\nabla F(x,\xi)-\nabla f(x)}^2\le\sigma^2$, where $\nabla F$ is jointly measurable.  Samples called \emph{fresh} are independent copies of $\xi$ that are independent of all samples drawn before, and hence of the point at which they are used.\looseness=-1
\end{assumption}

\begin{assumption}[Bounded validation noise]\label{ass:bounded}
There is a constant $B\in[0,\infty)$ such that, for every $x\in\dom g$, the centered noise $Z(x,\xi):=\nabla F(x,\xi)-\nabla f(x)$ satisfies $\E Z(x,\xi)=0$ and $\norm{Z(x,\xi)}\le B$ almost surely.
\end{assumption}
We write $s^2(x):=\E\norm{Z(x,\xi)}^2$ for the noise variance at $x$ and $\sv^2:=\sup_{x\in\dom g}s^2(x)$; thus $\sv\le B$, and $\sv\le\sigma$ under Assumption~\ref{ass:oracle}.  The constants $L$, $\sigma$, and $B$ are not available to the algorithm; of $B$, at most an upper bound $\Bin$ is supplied (sections~\ref{sec:bennett} and~\ref{sec:eb}).  Only the validators use Assumption~\ref{ass:bounded}. Appendix~\ref{app:sg} replaces it by the tail condition \eqref{sm:tail}.  Unless it is searched for as in Remark~\ref{rem:unknown-gap}, $\Delta_0$ must be a valid upper bound, since it determines the iteration horizons. If it underestimates $\Phi(x^0)-\Phiinf$, the generators of section~\ref{sec:generators} need not satisfy Condition~\ref{cond:G}, and neither termination nor the cost bounds are guaranteed; the guarantee on an accepted point is not affected, because it rests on the validator alone (see the discussion after Theorem~\ref{thm:abstract}). Assumption~\ref{ass:bounded} holds, for example, for finite sums whose component gradients are uniformly bounded on $\dom g$.

\begin{lemma}[Perturbation, decision, and stepsize]\label{lem:perturb}
For all $x\in\dom g$, $\eta>0$, and $u,v\in\R^d$, $\norm{G_\eta(x;u)-G_\eta(x;v)}\le\norm{u-v}$.  Consequently, if $\norm{S-\nabla f(x)}\le\eps/4$, then $\norm{G_\eta(x;S)}\le3\eps/4$ implies $\norm{G_\eta(x)}\le\eps$, and $\norm{G_\eta(x)}\le\eps/2$ implies $\norm{G_\eta(x;S)}\le3\eps/4$.  Moreover, $\norm{G_\eta(x;v)}\le\norm{G_{\eta'}(x;v)}\le(\eta/\eta')\norm{G_\eta(x;v)}$ whenever $0<\eta'\le\eta$.
\end{lemma}
\begin{proof}
The first claim is the nonexpansiveness of $\prox_{\eta g}$; the second follows from it and the triangle inequality.  The third is a known monotonicity property of the proximal-gradient mapping (see, e.g., \cite[Theorem~10.9]{beck2017}); we include its short proof.  Let $a:=\eta\,G_\eta(x;v)$ and $a':=\eta'G_{\eta'}(x;v)$, so that $a/\eta-v\in\partial g(x-a)$ and $a'/\eta'-v\in\partial g(x-a')$.  The monotonicity of $\partial g$ gives $\ip{a/\eta-a'/\eta'}{a'-a}\ge0$ and hence, by the Cauchy--Schwarz inequality, $(\norm a-\norm{a'})(\norm a/\eta-\norm{a'}/\eta')\le0$.  As $\eta'\le\eta$, this is possible only if $\norm{a'}\le\norm a$ and $\norm a/\eta\le\norm{a'}/\eta'$.
\end{proof}

\subsection{The method and its abstract conditions}
\SPECTRA{} (Algorithm~\ref{alg:spectra}) runs trials indexed by $(\ell,t)$, $\ell\ge0$, $1\le t\le R_\ell$, in lexicographic order, where $R_\ell\ge1$ are deterministic restart counts and $\eta_\ell>0$ deterministic stepsizes.  Trial $(\ell,t)$ calls a generator $\GEN_\ell$, which returns a candidate $z_{\ell,t}\in\dom g$ using $N^{\rm gen}_{\ell,t}$ stochastic gradients, and then a validator $\VAL_{\ell,t}$, which draws $N^{\rm val}_{\ell,t}$ stochastic gradients at $z_{\ell,t}$ and returns $d_{\ell,t}\in\{\accept,\reject\}$; the method stops at the first acceptance.

For the analysis every trial is regarded as defined, whether or not the method has stopped before it: trial $(\ell,t)$ has its own source of randomness $\omega_{\ell,t}=(\omega^{\rm gen}_{\ell,t},\omega^{\rm val}_{\ell,t})$ (for instance two infinite sample streams, of which the generator and the validator use finitely many terms).  Let $\cF_{\ell,t}$ be the $\sigma$-field generated by $\omega_{\ell',t'}$ for all trials $(\ell',t')$ preceding $(\ell,t)$, and let $\Gsig_{\ell,t}$ be the $\sigma$-field generated by $\cF_{\ell,t}$ and $\omega^{\rm gen}_{\ell,t}$.  The candidate $z_{\ell,t}$ and the count $N^{\rm gen}_{\ell,t}$ are functions of the randomness of the preceding trials and of $\omega^{\rm gen}_{\ell,t}$, hence $\Gsig_{\ell,t}$-measurable, and $d_{\ell,t}$ and $N^{\rm val}_{\ell,t}$ are functions of these and of $\omega^{\rm val}_{\ell,t}$.  Let $\run_{\ell,t}\in\cF_{\ell,t}$ be the event that all preceding trials reject, that is, that trial $(\ell,t)$ is executed.  The following conditions are required to hold almost surely on $\run_{\ell,t}$, for every $(\ell,t)$.

\begin{algorithm}[t]
\caption{\SPECTRA{} (abstract form)}\label{alg:spectra}
\begin{algorithmic}[1]
\Require $x^0$; tolerance $\eps>0$; restart counts $\{R_\ell\}$; stepsizes $\{\eta_\ell\}$; generators $\{\GEN_\ell\}$; validators $\{\VAL_{\ell,t}\}$, which involve the failure budget $\bar p\in(0,1)$
\Ensure a point $x_{\rm out}$ and a stepsize $\eta_{\rm out}$
\For{$\ell=0,1,2,\ldots$}
  \For{$t=1,\ldots,R_\ell$}
     \State $z_{\ell,t}\gets\GEN_\ell(x^0,\eps)$ \Comment{fresh optimization samples}
     \State $d_{\ell,t}\gets\VAL_{\ell,t}(z_{\ell,t},\eta_\ell,\eps)$ \Comment{fresh validation samples}
     \If{$d_{\ell,t}=\accept$} \Return $(x_{\rm out},\eta_{\rm out}):=(z_{\ell,t},\eta_\ell)$ \EndIf
  \EndFor
\EndFor
\end{algorithmic}
\end{algorithm}

\begin{condition}[Generator]\label{cond:G}
Each call of $\GEN_\ell$ terminates almost surely, and there exist a finite level $\bar\ell$, a constant $q_{\rm gen}\in(0,1]$, and numbers $C^{\rm gen}_\ell\in[0,\infty)$ such that
\begin{enumerate}[label=(G\arabic*),leftmargin=3em,nosep]
\item $\Prob\bigl(\norm{G_{\eta_\ell}(z_{\ell,t})}\le\eps/2\mid\cF_{\ell,t}\bigr)\ge q_{\rm gen}$ whenever $\ell\ge\bar\ell$;
\item $\E[N^{\rm gen}_{\ell,t}\mid\cF_{\ell,t}]\le C^{\rm gen}_\ell$.
\end{enumerate}
\end{condition}
\begin{condition}[Validator]\label{cond:V}
There exist $\delta_{\ell,t}\in[0,1)$, with $\sum_{\ell\ge0}\sum_{t=1}^{R_\ell}\delta_{\ell,t}\le\bar p$, such that
\begin{enumerate}[label=(V\arabic*),leftmargin=3em,nosep]
\item the call $\VAL_{\ell,t}$ terminates almost surely and returns $\accept$ or $\reject$;
\item $\Prob(d_{\ell,t}=\accept\mid\Gsig_{\ell,t})\le\delta_{\ell,t}$ on $\{\norm{G_{\eta_\ell}(z_{\ell,t})}>\eps\}$, and $\Prob(d_{\ell,t}=\reject\mid\Gsig_{\ell,t})\le\delta_{\ell,t}$ on $\{\norm{G_{\eta_\ell}(z_{\ell,t})}\le\eps/2\}$.
\end{enumerate}
\end{condition}
Candidates with residual in $(\eps/2,\eps]$ may be decided either way.  Condition~\ref{cond:V} requires error control conditional
on $\Gsig_{\ell,t}$. Since the candidate $z_{\ell,t}$ is
$\Gsig_{\ell,t}$-measurable, fresh validation samples
independent of $\Gsig_{\ell,t}$ allow us to apply
concentration inequalities treating the candidate as fixed. The union bound over the calls is taken once, in the proof of Theorem~\ref{thm:abstract}; the validators are analyzed one call at a time.  The levels $\ell\ge\bar\ell$ of Condition~\ref{cond:G} are called \emph{safe}; $\bar\ell$ is not known to the method.

Fix $\bar\ell$, $q_{\rm gen}$, and $(C^{\rm gen}_\ell)_{\ell\ge0}$ as in Condition~\ref{cond:G}; they are not unique, and the statements below hold for every admissible choice.  Set $\delta_{\max}:=\sup_{\ell,t}\delta_{\ell,t}\le\bar p$ and $q:=q_{\rm gen}(1-\delta_{\max})>0$; by Step~1 of the proof below, $q$ is a lower bound on the conditional probability that a trial at a safe level ends with an acceptance.  For $\ell\ge\bar\ell$ let $S_\ell:=\sum_{j=\bar\ell}^{\ell-1}R_j$ be the number of trials at the levels $\bar\ell,\ldots,\ell-1$ (with the convention $(1-q)^0:=1$ if $q=1$), and let $N_{\rm gen}:=\sum_{\ell,t}N^{\rm gen}_{\ell,t}\mathbf 1_{\run_{\ell,t}}$ and $N_{\rm val}:=\sum_{\ell,t}N^{\rm val}_{\ell,t}\mathbf 1_{\run_{\ell,t}}$ be the total numbers of stochastic gradients used by the generator and by the validation calls.  For a nonnegative sequence $C=(C_\ell)_{\ell\ge0}$ let
\begin{equation}\label{eq:restart-tail}
\begin{aligned}
   T(C)&:=\sum_{\ell\ge\bar\ell}(1-q)^{S_\ell}C_\ell,\qquad
   U(C):=\sum_{\ell\ge\bar\ell}(1-q)^{S_\ell}R_\ell C_\ell,\\
   W(C)&:=\sum_{\ell<\bar\ell}R_\ell C_\ell+\min\bigl\{T(C)/q,\,U(C)\bigr\}.
\end{aligned}
\end{equation}

\begin{theorem}[Abstract guarantee]\label{thm:abstract}
Assume Conditions~\ref{cond:G} and~\ref{cond:V}.  Then:
\begin{enumerate}[label=(\roman*),leftmargin=2.4em,nosep]
\item \SPECTRA{} stops almost surely.
\item With probability at least $1-\bar p$, no executed validation call accepts a candidate with $\norm{G_{\eta_\ell}(z_{\ell,t})}>\eps$ or rejects one with $\norm{G_{\eta_\ell}(z_{\ell,t})}\le\eps/2$; in particular $\norm{G_{\eta_{\rm out}}(x_{\rm out})}\le\eps$ with probability at least $1-\bar p$.
\item If $c_{\ell,t}\ge0$ are random variables with $\E[c_{\ell,t}\mid\cF_{\ell,t}]\le C_\ell$ almost surely on $\run_{\ell,t}$, then $\E\sum_{\ell,t}c_{\ell,t}\mathbf 1_{\run_{\ell,t}}\le W(C)$.  In particular $\E N_{\rm gen}\le W(C^{\rm gen})$, and $\E N_{\rm val}\le W(C^{\rm val})$ whenever $\E[N^{\rm val}_{\ell,t}\mid\cF_{\ell,t}]\le C^{\rm val}_\ell$ almost surely on $\run_{\ell,t}$.
\end{enumerate}
\end{theorem}
\begin{proof}
Write $A_{\ell,t}:=\{d_{\ell,t}=\accept\}$ and $Q_{\ell,t}:=\{\norm{G_{\eta_\ell}(z_{\ell,t})}\le\eps/2\}\in\Gsig_{\ell,t}$.

\emph{Step 1.} On $\run_{\ell,t}$ with $\ell\ge\bar\ell$, (V2) and (G1) give
\[
 \Prob(A_{\ell,t}\mid\cF_{\ell,t})\ge\E\bigl[\mathbf 1_{Q_{\ell,t}}\Prob(A_{\ell,t}\mid\Gsig_{\ell,t})\mid\cF_{\ell,t}\bigr]
 \ge(1-\delta_{\ell,t})\Prob(Q_{\ell,t}\mid\cF_{\ell,t})\ge q .
\]

\emph{Step 2.} Trial $(\ell,t)$ with $\ell\ge\bar\ell$ is executed only if the $S_\ell+t-1$ trials at levels $\ge\bar\ell$ that precede it are executed and reject.  Since $\run_{\ell',t'}\in\cF_{\ell',t'}$, conditioning successively on the corresponding $\sigma$-fields and using Step~1 yields
\begin{equation}\label{eq:run-bound}
   \Prob(\run_{\ell,t})\le(1-q)^{S_\ell+t-1},\qquad\ell\ge\bar\ell .
\end{equation}
As $R_\ell\ge1$, $S_\ell\to\infty$; since executed calls terminate almost surely, the probability that the method does not stop is $\lim_{\ell}\Prob(\run_{\ell,1})=0$, which is (i).

\emph{Step 3.} Let $E_{\ell,t}$ be the event that trial $(\ell,t)$ is executed and its validator accepts although $\norm{G_{\eta_\ell}(z_{\ell,t})}>\eps$, or rejects although $\norm{G_{\eta_\ell}(z_{\ell,t})}\le\eps/2$.  Since $\run_{\ell,t}$ and the two residual events belong to $\Gsig_{\ell,t}$, (V2) gives $\Prob(E_{\ell,t})\le\delta_{\ell,t}$, and the union bound gives $\Prob(\bigcup_{\ell,t}E_{\ell,t})\le\bar p$.  By (i) the output exists almost surely and is an accepted candidate, which proves (ii).

\emph{Step 4.} Since $\run_{\ell,t}\in\cF_{\ell,t}$, $\E[c_{\ell,t}\mathbf 1_{\run_{\ell,t}}]\le C_\ell\Prob(\run_{\ell,t})$.  Bounding $\Prob(\run_{\ell,t})$ by $1$ for $\ell<\bar\ell$ and by \eqref{eq:run-bound} otherwise, and using $\sum_{t=1}^{R_\ell}(1-q)^{t-1}\le\min\{R_\ell,1/q\}$,
\[
 \E\sum_{\ell,t}c_{\ell,t}\mathbf 1_{\run_{\ell,t}}\le\sum_{\ell<\bar\ell}R_\ell C_\ell+\sum_{\ell\ge\bar\ell}(1-q)^{S_\ell}C_\ell\min\{R_\ell,1/q\}\le W(C).\qedhere
\]
\end{proof}

Part (ii) concerns every executed call, not only the last one, so the guarantee on the output does not depend on when the method stops.  Its first assertion uses only Condition~\ref{cond:V} (Step~3 of the proof): whatever the generator does, the probability that the method stops at a point with residual above $\eps$ is at most $\bar p$, and Condition~\ref{cond:G} is needed for termination and for the cost bounds.  The second half of (V2), on rejections of candidates with residual at most $\eps/2$, is what yields the acceptance probability $q$ in Step~1.  Part (iii) splits the expected cost into the levels below $\bar\ell$, at which the generator is not assumed to succeed and all $R_\ell$ trials may be executed, and a tail over the safe levels, weighted by the bound $(1-q)^{S_\ell}$ on the probability of reaching them; the two terms of the minimum in $W(C)$ correspond to the bound $\min\{R_\ell,1/q\}$ on the expected number of trials executed at a safe level that is reached.

\begin{corollary}[Linear restart schedule]\label{cor:linear}
Let $\gamma\in(0,1)$, $q'\in(0,q]$ with $q'<1$, and $R_\ell:=\ceil{a_\gamma(\ell+1)}$ with $a_\gamma:=2\log(1/\gamma)/(-\log(1-q'))$.  Then $(1-q)^{S_\ell}\le\gamma^{\ell(\ell+1)-\bar\ell(\bar\ell+1)}$ for $\ell\ge\bar\ell$, and hence
\begin{equation}\label{eq:frakT}
   W(C)\le\sum_{\ell<\bar\ell}R_\ell C_\ell+\mathfrak T_\gamma(\bar\ell;C),\qquad
   \mathfrak T_\gamma(\bar\ell;C):=\gamma^{-\bar\ell(\bar\ell+1)}\sum_{\ell\ge\bar\ell}R_\ell C_\ell\gamma^{\ell(\ell+1)} ,
\end{equation}
which is finite whenever $\sup_\ell C_\ell\theta^{-\ell}<\infty$ for some $\theta\in(0,\infty)$.
\end{corollary}
\begin{proof}
By the choice of $R_j$, $(1-q)^{R_j}\le(1-q')^{R_j}\le\gamma^{2(j+1)}$, and $2\sum_{j=\bar\ell}^{\ell-1}(j+1)=\ell(\ell+1)-\bar\ell(\bar\ell+1)$; thus $U(C)\le\mathfrak T_\gamma(\bar\ell;C)$.  Finiteness follows from $R_\ell\le a_\gamma(\ell+1)+1$, since $\sum_\ell(\ell+1)\theta^\ell\gamma^{\ell(\ell+1)}<\infty$ for every $\theta<\infty$ by the ratio test.
\end{proof}

The constant $a_\gamma$ is chosen so that the $R_j$ trials of a level $j\ge\bar\ell$ all fail to produce an acceptance with probability at most $\gamma^{2(j+1)}$.  With linearly growing restart counts, the weight $\gamma^{\ell(\ell+1)-\bar\ell(\bar\ell+1)}$ in \eqref{eq:frakT} decays faster than any geometric sequence, which is why per-trial costs that grow geometrically with the level, such as those of section~\ref{sec:generators}, have a finite restart tail.  The schedule is built with a number $q'\le q$ because $q$ need not be known exactly: any lower bound can be used, and $q'<1$ ensures $a_\gamma>0$.

\begin{remark}[Scale of the certificate]\label{rem:scale}
The guarantee $\norm{G_{\eta_{\rm out}}(x_{\rm out})}\le\eps$ refers to the stepsize $\eta_{\rm out}=\eta_\ell$ of the level at which the method stops.  If $g\equiv0$ this is immaterial, since then $G_\eta(x)=\nabla f(x)$ for all $\eta$.  In general, by the last claim of Lemma~\ref{lem:perturb}, $\norm{G_\eta(x)}$ is nonincreasing in $\eta$, and the guarantee implies $\norm{G_\eta(x_{\rm out})}\le\max\{1,\eta_{\rm out}/\eta\}\,\eps$ for every $\eta>0$.  With the stepsizes of section~\ref{sec:generators}, $\eta_\ell\le1/(2L)$ at the safe levels, but below them $\eta_\ell$ can be much larger than $1/L$, and a certificate obtained there is correspondingly weaker at the scale $1/L$.  It can even be uninformative: if $\dom g$ is bounded with diameter $D$, then $\norm{G_\eta(x)}\le D/\eta$ for all $x\in\dom g$, so for $\eta_0\ge2D/\eps$ every candidate of level $0$ has residual at most $\eps/2$ and the first trial accepts with probability at least $1-\delta_{0,1}$, whatever $f$ is.  Since $\eta_\ell\le\eta_0$, every certified output satisfies $\norm{G_\eta(x_{\rm out})}\le\eps$ for all $\eta\ge\eta_0$.  The initial proxy $L_0$ is therefore more than an initial guess: it should be such that a certificate at the stepsize $\eta_0$ is meaningful for the problem at hand, and if a certificate at a prescribed stepsize $\bar\eta$ is required, it suffices that $\eta_0\le\bar\eta$.
\end{remark}

\section{Stochastic proximal-gradient generators}\label{sec:generators}
Fix $\gamma\in(0,1)$ and initial proxies $L_0,\sigma_0>0$, and set
\begin{equation}\label{eq:proxies}
\begin{gathered}
   L_\ell:=L_0\gamma^{-\ell},\qquad\sigma_\ell:=\sigma_0\gamma^{-\ell},\qquad
   \widehat L:=L_{\bar\ell},\qquad\widehat\sigma:=\sigma_{\bar\ell},\\
   \bar\ell:=\ceil{\log_{1/\gamma}\max\{1,L/L_0,\sigma/\sigma_0\}}.
\end{gathered}
\end{equation}
Then $L_\ell\ge L$ and $\sigma_\ell\ge\sigma$ for all $\ell\ge\bar\ell$, and $\gamma^{-\bar\ell}<\gamma^{-1}\max\{1,L/L_0,\sigma/\sigma_0\}$.  Thus $\bar\ell$ is the first level at which both proxies are at least as large as the constants they replace, and Propositions~\ref{prop:psg} and~\ref{prop:vr} show that the levels $\ell\ge\bar\ell$ are safe in the sense of Condition~\ref{cond:G}.  We call $\widehat L$ and $\widehat\sigma$ the \emph{safe proxies}; they appear only in the analysis.  Since the two proxy sequences share the index $\ell$, we only have $\widehat L<\gamma^{-1}\max\{L_0,L,L_0\sigma/\sigma_0\}$ and $\widehat\sigma<\gamma^{-1}\max\{\sigma_0,\sigma,\sigma_0L/L_0\}$, so that either safe proxy may exceed the constant it replaces by more than the factor $1/\gamma$.

Both generators below start every trial at $x_0:=x^0$, use samples independent of the past, iterate $x_{k+1}=\prox_{\eta_\ell g}(x_k-\eta_\ell v_k)$ for $k=0,\ldots,K-1$ with a gradient estimator $v_k$, and return $x_\tau$ with $\tau$ uniform on $\{0,\ldots,K-1\}$ and independent of everything else.  Returning an iterate chosen uniformly at random converts a bound on the average of $\E\norm{G_{\eta_\ell}(x_k)}^2$ into a constant-probability bound on the residual of the candidate, without evaluating the objective.  At levels $\ell<\bar\ell$ no such bound is claimed: these trials only consume samples, and their candidates are screened by the validator like all others, at the stepsize $\eta_\ell$ of their level (Remark~\ref{rem:scale}).  Both analyses rest on the following inequality, which for $g\equiv0$ is \cite[Lemma~2 of Appendix A]{li2021page}.

\begin{lemma}[Inexact proximal-gradient descent]\label{lem:descent}
Let Assumption~\ref{ass:smooth} hold, $x\in\dom g$, $v\in\R^d$, $\eta>0$, $x^+:=\prox_{\eta g}(x-\eta v)$, and $e:=v-\nabla f(x)$.  Then
\begin{equation}\label{eq:descent}
   \Phi(x^+)\le\Phi(x)-\tfrac\eta2\norm{G_\eta(x)}^2-\bigl(\tfrac1{2\eta}-\tfrac L2\bigr)\norm{x^+-x}^2+\tfrac\eta2\norm e^2 .
\end{equation}
\end{lemma}
\begin{proof}
For $w\in\R^d$, the point $p:=\prox_{\eta g}(x-\eta w)$ minimizes the $\eta^{-1}$-strongly convex function $u\mapsto g(u)+\ip wu+\frac1{2\eta}\norm{u-x}^2$, so that, for all $z\in\dom g$,
\begin{equation}\label{eq:three-point}
 g(p)+\ip w{p-z}+\tfrac1{2\eta}\norm{p-x}^2+\tfrac1{2\eta}\norm{z-p}^2\le g(z)+\tfrac1{2\eta}\norm{z-x}^2 .
\end{equation}
Let $\bar x:=\prox_{\eta g}(x-\eta\nabla f(x))=x-\eta\,G_\eta(x)$.  Adding \eqref{eq:three-point} for $(w,p,z)=(v,x^+,\bar x)$ and for $(w,p,z)=(\nabla f(x),\bar x,x)$ to the inequality $f(x^+)\le f(x)+\ip{\nabla f(x)}{x^+-x}+\frac L2\norm{x^+-x}^2$, which holds by smoothness, the segment $[x,x^+]$ being contained in the convex set $\dom g$, gives
\[
 \Phi(x^+)\le\Phi(x)+\ip e{\bar x-x^+}-\tfrac1{2\eta}\norm{\bar x-x^+}^2-\tfrac1{2\eta}\norm{\bar x-x}^2-\bigl(\tfrac1{2\eta}-\tfrac L2\bigr)\norm{x^+-x}^2 ,
\]
and \eqref{eq:descent} follows from $\ip ey-\frac1{2\eta}\norm y^2\le\frac\eta2\norm e^2$ for all $y$ and $\norm{\bar x-x}=\eta\norm{G_\eta(x)}$.
\end{proof}

\subsection{Fixed-batch proximal stochastic gradient (PSG)} This generator is a Euclidean implementation of the randomized stochastic projected gradient method of \cite{ghadimi2016}, with a constant stepsize and batch size, uniform random output from a fixed horizon, and proxies in place of $L$ and $\sigma$.
At level $\ell$, $\GEN^{\rm PSG}_\ell$ uses
\begin{equation}\label{eq:psg-params}
  \eta_\ell:=\frac1{2L_\ell},\qquad M_\ell:=\ceil{\frac{16\sigma_\ell^2}{\eps^2}},\qquad K_\ell:=\ceil{\frac{32\Delta_0}{\eta_\ell\eps^2}},
\end{equation}
and takes $v_k$ to be the average of $M_\ell$ fresh stochastic gradients at $x_k$.

\begin{proposition}[PSG generator]\label{prop:psg}
Under Assumptions~\ref{ass:smooth} and~\ref{ass:oracle}, $\GEN^{\rm PSG}_\ell$ satisfies Condition~\ref{cond:G} with $\bar\ell$ from \eqref{eq:proxies}, $q_{\rm gen}=\frac12$, and
\begin{equation}\label{eq:Cfb}
  C^{\rm gen}_\ell=C^{\rm fb}_\ell:=\Bigl(1+\frac{64\Delta_0L_\ell}{\eps^2}\Bigr)\Bigl(1+\frac{16\sigma_\ell^2}{\eps^2}\Bigr).
\end{equation}
\end{proposition}
\begin{proof}
Let $\ell\ge\bar\ell$, so that $\eta_\ell\le1/(2L)$ and $\sigma_\ell\ge\sigma$, and let $e_k:=v_k-\nabla f(x_k)$; then $\E[\norm{e_k}^2\mid x_k]\le\sigma^2/M_\ell$.  Summing \eqref{eq:descent} at $x=x_k$ over $k<K_\ell$, dropping its third term, which is nonpositive, using $\Phi(x_{K_\ell})\ge\Phiinf$, and taking expectations gives
\[
  \E\norm{G_{\eta_\ell}(x_\tau)}^2=\frac1{K_\ell}\sum_{k<K_\ell}\E\norm{G_{\eta_\ell}(x_k)}^2\le\frac{2\Delta_0}{\eta_\ell K_\ell}+\frac{\sigma^2}{M_\ell}\le\frac{\eps^2}{16}+\frac{\eps^2}{16},
\]
so $\Prob\{\norm{G_{\eta_\ell}(x_\tau)}>\eps/2\}\le\frac12$ by Markov's inequality.  The trial is independent of $\cF_{\ell,t}$, which gives (G1).  At any level, one call uses exactly $K_\ell M_\ell$ stochastic gradients, and $K_\ell\le1+64\Delta_0L_\ell/\eps^2$, $M_\ell\le1+16\sigma_\ell^2/\eps^2$; this is (G2).
\end{proof}

\subsection{A variance-reduced generator of SARAH/SPIDER type}
Under the following assumption, the recursive gradient estimator of SARAH \cite{nguyen2017sarah} and SPIDER \cite{fang2018spider}, used with a constant stepsize and a proximal step as in \cite{pham2020,wang2019spiderboost}, lowers the dependence of the per-trial cost on $\eps$ from $\eps^{-4}$ to $\eps^{-3}$.
\begin{assumption}[Mean-square smoothness]\label{ass:mss}
There is a finite constant, again denoted by $L$, such that for all $x,y\in\dom g$,
\[\E\norm{\nabla F(x,\xi)-\nabla F(y,\xi)}^2\le L^2\norm{x-y}^2 .\]
By unbiasedness and Jensen's inequality, $\nabla f$ is then $L$-Lipschitz on $\dom g$; whenever this assumption is in force, $L$ in Assumption~\ref{ass:smooth} and in \eqref{eq:proxies} denotes this constant.
\end{assumption}
At level $\ell$, $\GEN^{\rm VR}_\ell$ uses
\begin{equation}\label{eq:vr-params}
  \eta_\ell:=\frac1{4L_\ell},\quad b_\ell:=\ceil{\frac{\sigma_\ell}\eps},\quad q_\ell:=12b_\ell,\quad N_\ell:=\ceil{\frac{24\sigma_\ell^2}{\eps^2}},\quad K^{\rm vr}_\ell:=\ceil{\frac{24\Delta_0}{\eta_\ell\eps^2}},
\end{equation}
and the estimator $v_k:=N_\ell^{-1}\sum_{i=1}^{N_\ell}\nabla F(x_k,\xi_i^k)$ if $q_\ell$ divides $k$, and otherwise
\[
  v_k:=v_{k-1}+\frac1{b_\ell}\sum_{i=1}^{b_\ell}\bigl(\nabla F(x_k,\xi_i^k)-\nabla F(x_{k-1},\xi_i^k)\bigr),
\]
with fresh samples $\xi_i^k$ at every step, the same sample being used in both terms of each difference.

\begin{lemma}[Variance recursion]\label{lem:vr}
Let Assumptions~\ref{ass:smooth}, \ref{ass:oracle}, and~\ref{ass:mss} hold.  Then, for every $K\ge1$ and with $e_k:=v_k-\nabla f(x_k)$,
\begin{equation}\label{eq:vr-rec}
  S_e\le\frac{K\sigma^2}{N_\ell}+\frac{L^2(q_\ell-1)}{b_\ell}S_x ,\quad\
  S_e:=\sum_{k<K}\E\norm{e_k}^2,\ \ S_x:=\sum_{k<K}\E\norm{x_{k+1}-x_k}^2 .
\end{equation}
\end{lemma}
\begin{proof}
Let $k<K$, and let $k_0:=\lfloor k/q_\ell\rfloor q_\ell$ be the refresh index of its epoch.  By Assumption~\ref{ass:oracle}, $\E\norm{e_{k_0}}^2\le\sigma^2/N_\ell$.  For $k_0<i\le k$, the increment $e_i-e_{i-1}$ is the average of $b_\ell$ terms that are, conditionally on the past of the trial, independent, centered (Assumption~\ref{ass:oracle}), and of second moment at most $L^2\norm{x_i-x_{i-1}}^2$ (Assumption~\ref{ass:mss}).  Hence $\E\norm{e_i}^2\le\E\norm{e_{i-1}}^2+(L^2/b_\ell)\E\norm{x_i-x_{i-1}}^2$, the cross term $\E\ip{e_{i-1}}{e_i-e_{i-1}}$ being zero when the right-hand side is finite, and therefore
$\E\norm{e_k}^2\le\frac{\sigma^2}{N_\ell}+\frac{L^2}{b_\ell}\sum_{i=k_0+1}^{k}\E\norm{x_i-x_{i-1}}^2$.
In the sum of these bounds over $k<K$, the term with $x_i-x_{i-1}$ occurs only if $q_\ell$ does not divide $i$, and then for at most $q_\ell-1$ indices $k\ge i$ of its epoch; hence \eqref{eq:vr-rec}.
\end{proof}

\begin{proposition}[Variance-reduced generator]\label{prop:vr}
Under Assumptions~\ref{ass:smooth}, \ref{ass:oracle}, and~\ref{ass:mss}, $\GEN^{\rm VR}_\ell$ satisfies Condition~\ref{cond:G} with $\bar\ell$ from \eqref{eq:proxies}, $q_{\rm gen}=\frac12$, and
\begin{equation}\label{eq:Cvr}
  C^{\rm gen}_\ell=C^{\rm vr}_\ell:=\frac{384\Delta_0L_\ell\sigma_\ell}{\eps^3}+\frac{192\Delta_0L_\ell}{\eps^2}+\frac{24\sigma_\ell^2}{\eps^2}+\frac{4\sigma_\ell}{\eps}+3 .
\end{equation}
\end{proposition}
\begin{proof}
Let $\ell\ge\bar\ell$ and $K=K^{\rm vr}_\ell$, so that $L\eta_\ell\le\frac14$ and $(q_\ell-1)/b_\ell<12$.  All expectations below are finite, by induction on $k$: \eqref{eq:descent}, in which $\frac1{2\eta_\ell}-\frac L2\ge\frac3{8\eta_\ell}$, bounds $\E[\Phi(x_{k+1})-\Phiinf]$, $\E\norm{G_{\eta_\ell}(x_k)}^2$, and $\E\norm{x_{k+1}-x_k}^2$ in terms of $\E[\Phi(x_k)-\Phiinf]$ and $\E\norm{e_k}^2$, and the proof of Lemma~\ref{lem:vr} then bounds $\E\norm{e_{k+1}}^2$.  Taking expectations in \eqref{eq:descent} at $x=x_k$, summing over $k<K$, and using $\Phi(x_K)\ge\Phiinf$ and \eqref{eq:vr-rec}, we obtain, with $S_G:=\sum_{k<K}\E\norm{G_{\eta_\ell}(x_k)}^2$,
\[
 \frac{\eta_\ell}2S_G+\frac3{8\eta_\ell}S_x\le\Delta_0+\frac{\eta_\ell}2S_e\le\Delta_0+\frac{\eta_\ell K\sigma^2}{2N_\ell}+6L^2\eta_\ell S_x ,
 \qquad\text{where}\quad6L^2\eta_\ell\le\frac3{8\eta_\ell} .
\]
Hence $\E\norm{G_{\eta_\ell}(x_\tau)}^2=S_G/K\le2\Delta_0/(\eta_\ell K)+\sigma^2/N_\ell\le\eps^2/12+\eps^2/24=\eps^2/8$, and (G1) follows as in Proposition~\ref{prop:psg}.  For (G2), at any level~$\ell$, write $a:=\sigma_\ell/\eps$, so that $a\le b_\ell\le a+1$ and $N_\ell\le24a^2+1$.  A refresh step costs $N_\ell$ gradients and any other step $2b_\ell$; there are $N_{\rm ref}\le K/q_\ell+1$ refresh steps.  If $N_\ell\ge2b_\ell$, the cost is
$2b_\ell K+N_{\rm ref}(N_\ell-2b_\ell)\le K\bigl(2b_\ell+(N_\ell-2b_\ell)/q_\ell\bigr)+N_\ell\le K(4a+2)+N_\ell$,
using $2b_\ell\le2a+2$ and $(N_\ell-2b_\ell)/q_\ell\le(24a^2+1)/(12b_\ell)-\frac16\le2a$.  If $N_\ell<2b_\ell$, the cost is at most $2b_\ell K\le K(2a+2)$.  Hence the cost is at most
$K(4a+2)+N_\ell$, which is bounded by $(1+96\Delta_0L_\ell/\eps^2)(4\sigma_\ell/\eps+2)+24\sigma_\ell^2/\eps^2+1=C^{\rm vr}_\ell$.
\end{proof}

\section{Bennett validation}\label{sec:bennett}
By Lemma~\ref{lem:perturb}, a validator may decide according to whether $\norm{G_\eta(z;S)}\le3\eps/4$, provided that the sample mean $S$ of the stochastic gradients drawn at the candidate $z$ is within $\eps/4$ of $\nabla f(z)$.  The batch size that guarantees this accuracy depends on the unknown noise level at $z$.  The validator of this section (Algorithm~\ref{alg:bennett}) searches over geometric variance proxies at a fixed candidate: at stage $h$ it draws a batch whose size is determined by a proxy $\sigma_{{\rm v},h}^2$ and tests whether the sample variance is consistent with that proxy; it decides at the first stage at which the test passes.  \mgrev{The test and its tail bounds (Lemma~\ref{lem:bennett}) are from SGDA-B \cite{aybat2026sgdab}, where a failed variance test restarts the optimization; here it only raises the variance proxy.}

For i.i.d.\ validation samples $\xi_1,\ldots,\xi_m$ at a point $x$, let
\begin{gather*}
  S_m(x):=\frac1m\sum_{i=1}^m\nabla F(x,\xi_i),\qquad\widehat G_m(x):=G_\eta(x;S_m(x)),\\
  V_m(x):=\frac1{m-1}\sum_{i=1}^m\norm{\nabla F(x,\xi_i)-S_m(x)}^2\quad(m\ge2).
\end{gather*}
Fix $c\in(0,1]$, $\gamma_{\rm v}\in(0,1)$, and $\sigma_{{\rm v},0}>0$, and let $\sigma_{{\rm v},h}:=\sigma_{{\rm v},0}\gamma_{\rm v}^{-h}$: $\sigma_{{\rm v},0}^2$ is an initial guess of the noise variance at a candidate, $\gamma_{\rm v}^{-2}$ is the factor by which the guess is raised, and $c$ is the slack of the variance test.  For the call of trial $(\ell,t)$ and \emph{stage} $h\ge0$ set
\begin{equation}\label{eq:budget}
\begin{gathered}
  \delta_{\ell,t,h}:=\frac{216\,\bar p}{\pi^6(\ell+1)^2t^2(h+1)^2},\qquad
  \Lambda_{\ell,t,h}:=\log\frac{6(d+1)}{\delta_{\ell,t,h}},\\
  \delta_{\ell,t}:=\sum_{h\ge0}\delta_{\ell,t,h}=\frac{36\,\bar p}{\pi^4(\ell+1)^2t^2},
\end{gathered}
\end{equation}
so that $\sum_{\ell\ge0}\sum_{t\ge1}\delta_{\ell,t}=\bar p$; we call these numbers the \emph{shares} of the failure budget.  The batch size of stage $h$ is
\begin{equation}\label{eq:Mval}
  M_{\ell,t,h}:=\ceil{\Lambda_{\ell,t,h}\Bigl(\frac{65(1+c)\sigma_{{\rm v},h}^2}{\eps^2}+\frac{\Bin^2}{2(1+c)\Hfun(1/4)\sigma_{{\rm v},h}^2}+\frac{4\Bin}\eps\Bigr)}\vee2
\end{equation}
when a bound $\Bin\ge B$ is supplied (\emph{known range}); when no bound is supplied (\emph{unknown range}), the second and third terms are omitted. When the noise variance is at most
$2(1+c)\sigma_{{\rm v},h}^2$, the first and third terms
in \eqref{eq:Mval} control the variance and range
contributions to the sample mean error bound, respectively.
For larger variances, the second term ensures that the
variance test fails with high probability. In the
unknown-range case, the restriction on $\eps$ in
Theorem~\ref{thm:bennett} allows us to omit the
second and third terms.

\begin{algorithm}[t]
\caption{Bennett validator $\VAL_{\ell,t}(z,\eta,\eps)$}\label{alg:bennett}
\begin{algorithmic}[1]
\Require candidate $z$; $\eta$; $\eps$; indices $(\ell,t)$; $c,\gamma_{\rm v},\sigma_{{\rm v},0},\bar p$; optionally $\Bin\ge B$
\Ensure a decision in $\{\accept,\reject\}$
\For{$h=0,1,2,\ldots$}
  \State $m\gets M_{\ell,t,h}$ from \eqref{eq:Mval}; draw $m$ fresh samples at $z$; compute $S_m(z)$, $\widehat G_m(z)$, $V_m(z)$
  \If{$(1-\frac1m)V_m(z)\le(1+c)\sigma_{{\rm v},h}^2$} \Comment{variance test passes}
     \State \Return $\accept$ if $\norm{\widehat G_m(z)}\le3\eps/4$, and $\reject$ otherwise
  \EndIf
\EndFor
\end{algorithmic}
\end{algorithm}

\begin{lemma}[Bennett bounds \rev{\cite[Theorem~4]{aybat2026sgdab}}]\label{lem:bennett}
Let $X_1,\ldots,X_m$ $(m\ge2)$ be independent copies of a mean-zero random vector $X\in\R^d$ with $\norm X\le B$ almost surely and $s^2:=\E\norm X^2>0$, and let $\bar X_m:=\frac1m\sum_iX_i$ and $V_m:=\frac1{m-1}\sum_i\norm{X_i-\bar X_m}^2$.  Then, for all $r>0$ and $a>0$,
\begin{align}
 \Prob\{\norm{\bar X_m}\ge r\}&\le(d+1)\exp\Bigl[-\frac{ms^2}{B^2}\Hfun\Bigl(\frac{Br}{s^2}\Bigr)\Bigr],\label{eq:ben-mean}\\
 \Prob\Bigl\{\bigl(1-\tfrac1m\bigr)V_m\le s^2-a\Bigr\}&\le\exp\Bigl[-\frac{ms^2}{B^2}\Hfun\Bigl(\frac a{2s^2}\Bigr)\Bigr]\notag\\
 &\quad+(d+1)\exp\Bigl[-\frac{ms^2}{B^2}\Hfun\Bigl(\frac{B\sqrt{a/2}}{s^2}\Bigr)\Bigr].\label{eq:ben-var}
\end{align}
\end{lemma}
\begin{proof}
\mgrev{A detailed proof is in \cite[Appendix~A.1]{aybat2026sgdab}; we give a compact one.} It uses the matrix Bennett inequality \cite[Theorem~6.1]{Tropp2012} in the following form: if $Y_1,\ldots,Y_m$ are independent self-adjoint $D\times D$ random matrices with $\E Y_i=0$ and $\lambda_{\max}(Y_i)\le R$ almost surely, where $R>0$, and if $v>0$ satisfies $v\ge\norm{\sum_i\E Y_i^2}$, then for all $\tau\ge0$
\begin{equation}\label{eq:tropp}
  \Prob\Bigl\{\lambda_{\max}\Bigl(\sum_iY_i\Bigr)\ge\tau\Bigr\}\le D\exp\Bigl[-\frac v{R^2}\Hfun\Bigl(\frac{R\tau}v\Bigr)\Bigr]\le D\exp\Bigl[-\frac{\tau^2}{2v+\frac23R\tau}\Bigr].
\end{equation}
The theorem is stated with $v=\norm{\sum_i\E Y_i^2}$.  Its proof \cite[Theorem~3.6, Corollary~3.7, and Lemma~6.7]{Tropp2012} bounds the left-hand side by $\inf_{\theta>0}e^{-\theta\tau}\,\mathrm{tr}\exp\bigl(\sum_i\log\E e^{\theta Y_i}\bigr)$ and this quantity by $D\inf_{\theta>0}\exp\bigl(-\theta\tau+\psi(\theta)\norm{\sum_i\E Y_i^2}\bigr)$, where $\psi(\theta):=(e^{\theta R}-\theta R-1)/R^2\ge0$; since $\psi\ge0$ the variance may be replaced by $v$, and $D\inf_{\theta>0}\exp(-\theta\tau+\psi(\theta)v)$ is the middle term of \eqref{eq:tropp}. The last inequality in \eqref{eq:tropp} is due to $\Hfun(u)\ge u^2/(2+2u/3)$ for all $u\geq0$.

For \eqref{eq:ben-mean}, take the dilations $Y_i:=\bigl(\begin{smallmatrix}0&X_i^\top\\X_i&0\end{smallmatrix}\bigr)$, of dimension $D=d+1$: then $\lambda_{\max}(Y_i)=\norm{X_i}\le B$, $\lambda_{\max}(\sum_iY_i)=\norm{\sum_iX_i}$, and $\E Y_i^2=\mathrm{diag}(s^2,\E X_iX_i^\top)$ has spectral norm $s^2$, so we may take $v=ms^2$, $R=B$, and $\tau=mr$.

For \eqref{eq:ben-var}, the identity $(1-\frac1m)V_m=\frac1m\sum_i\norm{X_i}^2-\norm{\bar X_m}^2$ shows that the event on the left implies $\frac1m\sum_i(s^2-\norm{X_i}^2)\ge a/2$ or $\norm{\bar X_m}^2\ge a/2$.  The first event is handled by \eqref{eq:tropp} with $D=1$, $Y_i:=s^2-\norm{X_i}^2\le B^2=:R$, $\E Y_i^2\le\E\norm{X_i}^4\le B^2s^2$, $v:=mB^2s^2$, and $\tau:=ma/2$; the second by \eqref{eq:ben-mean} with $r=\sqrt{a/2}$.
\end{proof}

\begin{lemma}[Validation consequence]\label{lem:val-conc}
Let $X_1,\ldots,X_m$ be as in Lemma~\ref{lem:bennett}, allowing $s^2\ge0$ and $B\ge0$.  Let $u>0$, $c\in(0,1]$, $\eps>0$, $\Lambda>0$, and $m\ge65(1+c)u^2\Lambda/\eps^2$, and suppose that either
\begin{enumerate}[label=(\Alph*),leftmargin=2.4em,nosep]
\item $B\eps\le cu^2/64$; or
\item $m\ge\bigl[65(1+c)u^2/\eps^2+\Bin^2/(2(1+c)\Hfun(1/4)u^2)+4\Bin/\eps\bigr]\Lambda$ for some $\Bin\ge B$.
\end{enumerate}
Then
\begin{equation}\label{eq:joint}
  \Prob\Bigl\{\bigl(1-\tfrac1m\bigr)V_m\le(1+c)u^2\ \text{ and }\ \norm{\bar X_m}>\eps/4\Bigr\}\le(d+2)e^{-\Lambda},
\end{equation}
which is at most $\delta$ whenever $\Lambda\ge\log(6(d+1)/\delta)$.
\end{lemma}
\begin{proof} \mgrev{Following the variance split in
\cite[proof of Theorem~27, (54) and (56)]{aybat2026sgdab},
we distinguish two cases according to whether
$s^2\le 2(1+c)u^2$. To extend the guarantee in (A)
to arbitrary $\eps>0$, we introduce in (B) two
additional batch-size terms that exploit the known
range bound $\Bin$.}\looseness=-1

\emph{Case $s^2\le2(1+c)u^2$.}  If $s=0$ then $\bar X_m=0$ almost surely.  Otherwise, by \eqref{eq:ben-mean} and $\Hfun(w)\ge w^2/(2+\frac23w)$, $\Prob\{\norm{\bar X_m}>\eps/4\}\le(d+1)\exp[-m\eps^2/(32s^2+\frac83B\eps)]$, and $32s^2+\frac83B\eps\le64(1+c)u^2+\frac83B\eps$.  Under (A) the right-hand side is at most $65(1+c)u^2\le m\eps^2/\Lambda$; under (B) it is at most $65(1+c)u^2+4\Bin\eps\le m\eps^2/\Lambda$.  Hence the probability is at most $(d+1)e^{-\Lambda}$.

\emph{Case $s^2>2(1+c)u^2$} (so $B\ge s>0$).  If the variance test passes, then $(1-\frac1m)V_m\le s^2-a$ with $a:=s^2-(1+c)u^2>s^2/2$, so that $a/(2s^2)>\frac14$ and $B\sqrt{a/2}/s^2>B/(2s)\ge\frac12$.  By \eqref{eq:ben-var} and the monotonicity of $\Hfun$, the probability of a pass is at most $(d+2)\exp[-m(s^2/B^2)\Hfun(1/4)]$.  Under (A), $B^2\le c^2u^4/(4096\eps^2)$ and $m\ge65(1+c)u^2\Lambda/\eps^2$ give $ms^2/B^2\ge2\cdot65\cdot4096(1+c)^2\Lambda/c^2\ge2^{19}\Lambda$, and $2^{19}\Hfun(1/4)>1$.  Under (B), $m(s^2/B^2)\Hfun(1/4)\ge\frac{\Bin^2}{B^2}\cdot\frac{s^2}{2(1+c)u^2}\,\Lambda>\Lambda$.  In both cases the probability is at most $(d+2)e^{-\Lambda}$.  The last claim holds since $(d+2)/(6(d+1))\le1$.
\end{proof}

\begin{theorem}[Bennett validator]\label{thm:bennett}
Let Assumption~\ref{ass:bounded} hold with $B>0$, let the validation samples of each call be independent of $\Gsig_{\ell,t}$, and consider Algorithm~\ref{alg:bennett} in one of the following cases:
\begin{enumerate}[label=(\Alph*),leftmargin=2.4em,nosep]
\item \emph{unknown range}: no bound on $B$ is supplied, and $0<\eps\le c\,\sigma_{{\rm v},0}^2/(64B)$;
\item \emph{known range}: a bound $\Bin\ge B$ is supplied, and $\eps>0$ is arbitrary.
\end{enumerate}
Let $\widetilde B:=B$ in case (A) and $\widetilde B:=\Bin$ in case (B), $\bar h:=\ceil{\log_{1/\gamma_{\rm v}}\bigl(2\widetilde B/(\sqrt{1+c}\,\sigma_{{\rm v},0})\bigr)}_+$, and $\bar\Lambda_{\ell,t}:=\Lambda_{\ell,t,\bar h}$.  Then, for every call $(\ell,t)$:
\begin{enumerate}[label=(\roman*),leftmargin=2.4em,nosep]
\item almost surely, the validator stops at a stage $h\le\bar h$ and $N^{\rm val}_{\ell,t}\le\overline N{}^{\rm Ben}_{\ell,t}$, where
\begin{align*}
 \overline N{}^{\rm Ben}_{\ell,t}:={}&2(\bar h+1)+\frac{65(1+c)\sigma_{{\rm v},\bar h}^2}{(1-\gamma_{\rm v}^2)\eps^2}\bar\Lambda_{\ell,t}\\
 &+\mathbf 1_{\rm (B)}\Bigl[\frac{\Bin^2}{2(1+c)\Hfun(1/4)\sigma_{{\rm v},0}^2(1-\gamma_{\rm v}^2)}+\frac{4(\bar h+1)\Bin}{\eps}\Bigr]\bar\Lambda_{\ell,t} ,
\end{align*}
the bracket being present only in case (B);
\item with conditional probability at least $1-\delta_{\ell,t}$ given $\Gsig_{\ell,t}$, the batch at which the validator stops satisfies $\norm{S_m(z_{\ell,t})-\nabla f(z_{\ell,t})}\le\eps/4$.  Consequently Condition~\ref{cond:V} holds with $\delta_{\ell,t}$ from \eqref{eq:budget}.
\end{enumerate}
Moreover $\sigma_{{\rm v},\bar h}^2\le\max\{\sigma_{{\rm v},0}^2,\,4\widetilde B^2/(\gamma_{\rm v}^2(1+c))\}$, so that $\overline N{}^{\rm Ben}_{\ell,t}\le2(\bar h+1)+C_{c,\gamma_{\rm v}}(B^2+\sigma_{{\rm v},0}^2)\eps^{-2}\bar\Lambda_{\ell,t}$ in case (A) and $\overline N{}^{\rm Ben}_{\ell,t}\le(\bar h+1)(2+4\Bin\eps^{-1}\bar\Lambda_{\ell,t})+C_{c,\gamma_{\rm v}}\bigl[(\Bin^2+\sigma_{{\rm v},0}^2)\eps^{-2}+\Bin^2\sigma_{{\rm v},0}^{-2}\bigr]\bar\Lambda_{\ell,t}$ in case (B), with a constant $C_{c,\gamma_{\rm v}}$ depending only on $c$ and $\gamma_{\rm v}$.
\end{theorem}
\begin{proof}
(i) For any batch, almost surely $(1-\frac1m)V_m(z)=\frac1m\sum_i\norm{Z_i-\bar Z_m}^2\le4B^2$, where $Z_i:=Z(z,\xi_i)$.  If $h\ge\bar h$ then $(1+c)\sigma_{{\rm v},h}^2\ge4\widetilde B^2\ge4B^2$, so the test passes.  The sample bound follows by summing \eqref{eq:Mval} over $h\le\bar h$, using $\ceil w\vee2\le w+2$, $\sum_{h\le\bar h}\sigma_{{\rm v},h}^2\le\sigma_{{\rm v},\bar h}^2/(1-\gamma_{\rm v}^2)$, $\sum_{h\ge0}\sigma_{{\rm v},h}^{-2}\le[\sigma_{{\rm v},0}^2(1-\gamma_{\rm v}^2)]^{-1}$, and $\Lambda_{\ell,t,h}\le\bar\Lambda_{\ell,t}$ for $h\le\bar h$.

(ii) Condition on $\Gsig_{\ell,t}$, so that $z=z_{\ell,t}$ is fixed and the noises $Z_i$ are i.i.d., mean zero, and bounded by $B$.  Stage $h$ is reached if and only if the tests at stages $0,\ldots,h-1$ fail, an event determined by earlier batches and therefore independent of the batch of stage $h$.  Lemma~\ref{lem:val-conc} with $u=\sigma_{{\rm v},h}$, $\Lambda=\Lambda_{\ell,t,h}$, and $m=M_{\ell,t,h}$ (in case (A), $B\eps\le c\sigma_{{\rm v},0}^2/64\le cu^2/64$) shows that, with conditional probability at most $\delta_{\ell,t,h}$, stage $h$ is reached, its test passes, and $\norm{S_m(z)-\nabla f(z)}>\eps/4$.  Summing over $h$ gives the first claim of (ii); Lemma~\ref{lem:perturb} then yields (V2), and (V1) is (i).  Finally, if $\bar h\ge1$ then $\gamma_{\rm v}^{-\bar h}<\gamma_{\rm v}^{-1}\cdot2\widetilde B/(\sqrt{1+c}\,\sigma_{{\rm v},0})$.
\end{proof}
\begin{remark}\label{rem:bennett}
(a) If $B=0$, then $S_m(z)=\nabla f(z)$ and $V_m(z)=0$, so the test passes at $h=0$ and the decision is exact; the call uses $M_{\ell,t,0}$ samples (a single exact gradient suffices if the absence of noise is known in advance).  (b) In case (A) the validator does not take $B$ as an input, but its guarantee is conditional on the regime $\eps\le c\sigma_{{\rm v},0}^2/(64B)$, which cannot be checked at run time; case (B) removes this restriction at the price of supplying a valid upper bound. A larger $\sigma_{{\rm v},0}$ widens the admissible range of $\eps$, at the price of larger batches. (c) Passing the variance test does not certify $\sigma_{{\rm v},h}\ge B$; the analysis only uses that a pass together with an inaccurate sample mean is improbable.
\end{remark}

\section{Empirical Bernstein validation}\label{sec:eb}
The sample bound of the Bennett validator has the leading term $(\widetilde B^2+\sigma_{{\rm v},0}^2)\eps^{-2}$, whatever the noise at the tested candidate.  When a range bound is available, empirical Bernstein inequalities \cite{maurer2009} allow the range to be replaced by the sample variance in the leading term, and a stopping rule in the spirit of \cite{mnih2008} can monitor a data-dependent confidence radius along a dyadic sequence of sample sizes.  The validator of this section does this for vector-valued gradients.

Suppose a bound $\Bin\ge B$, $\Bin>0$, is supplied.  Let $m_0\ge2$ be an integer and $m_h:=2^hm_0$.  For the call of trial $(\ell,t)$ and stage $h\ge0$, let $\delta_{\ell,t,h}$ and $\delta_{\ell,t}$ be the shares \eqref{eq:budget} and
\begin{equation}\label{eq:eb-radius}
  \Lambda^{\rm EB}_{\ell,t,h}:=\log\frac{2(d+1)}{\delta_{\ell,t,h}},\qquad
  \rho_{\ell,t,h}(x):=\sqrt{\frac{2V_{m_h}(x)\Lambda^{\rm EB}_{\ell,t,h}}{m_h}}+\frac{4\Bin\Lambda^{\rm EB}_{\ell,t,h}}{m_h},
\end{equation}
where $S_{m}(x)$, $\widehat G_m(x)$, and $V_m(x)$ are computed from the first $m$ validation samples.  The validator (Algorithm~\ref{alg:eb}) doubles the sample until the radius is at most $\eps/4$ and then decides as in Lemma~\ref{lem:perturb}.  Remark~\ref{rem:early} describes an implementation that
allows earlier decisions while preserving the certification
guarantees.

\begin{algorithm}[t]
\caption{Empirical Bernstein validator $\VAL^{\rm EB}_{\ell,t}(z,\eta,\eps)$}\label{alg:eb}
\begin{algorithmic}[1]
\Require candidate $z$; $\eta$; $\eps$; indices $(\ell,t)$; range bound $\Bin\ge B$, $\Bin>0$; $m_0\ge2$; $\bar p$
\Ensure a decision in $\{\accept,\reject\}$
\For{$h=0,1,2,\ldots$}
  \State draw fresh samples at $z$ until $m_h$ samples are available; compute $S_{m_h}(z)$, $\widehat G_{m_h}(z)$, $V_{m_h}(z)$, $\rho_{\ell,t,h}(z)$
  \If{$\rho_{\ell,t,h}(z)\le\eps/4$}
     \State \Return $\accept$ if $\norm{\widehat G_{m_h}(z)}\le3\eps/4$, and $\reject$ otherwise
  \EndIf
\EndFor
\end{algorithmic}
\end{algorithm}

\begin{lemma}[Uniform vector empirical Bernstein]\label{lem:eb}
Let $X_1,X_2,\ldots$ be independent copies of a mean-zero random vector $X\in\R^d$ with $\norm X\le b$ almost surely, $b>0$, and let $s^2:=\E\norm X^2$, $\bar X_m:=\frac1m\sum_{i\le m}X_i$, and $V_m:=\frac1{m-1}\sum_{i\le m}\norm{X_i-\bar X_m}^2$.  Let $\mathcal M\subset\{2,3,\ldots\}$ and $\delta_m>0$, $m\in\mathcal M$, with $\sum_{m\in\mathcal M}\delta_m\le\delta<1$, and set $\Lambda_m:=\log(2(d+1)/\delta_m)$.  Then, with probability at least $1-\delta$, for all $m\in\mathcal M$ simultaneously,
\begin{equation}\label{eq:eb-two}
  \norm{\bar X_m}\le\sqrt{\frac{2V_m\Lambda_m}m}+\frac{4b\Lambda_m}m
  \qquad\text{and}\qquad
  \sqrt{V_m}\le\sqrt{\frac m{m-1}}\,\biggl(s+b\sqrt{\frac{\Lambda_m}{2m}}\biggr).
\end{equation}
Moreover, for every $m\ge2$ and $\Lambda>0$, with probability at least $1-e^{-\Lambda}$,
the second bound in \eqref{eq:eb-two} holds with $\Lambda$ in place of $\Lambda_m$.
\end{lemma}
\begin{proof}
Fix $m$ and $\Lambda>0$.  If $s^2=0$ then $X=0$ almost surely and all claims are trivial, so let $s^2>0$. We use the first bound in \eqref{eq:tropp} in inverted form: if $\Prob\{W\ge\tau\}\le D\exp[-\frac v{R^2}\Hfun(\frac{R\tau}v)]$ for some $W$ and $\forall\tau\ge0$, then $\Prob\{W\ge\sqrt{2v\Lambda}+\frac13R\Lambda\}\le De^{-\Lambda}$. Indeed, for $\tau=\sqrt{2v\Lambda}+\frac13R\Lambda$ and $z:=R\sqrt{2\Lambda/v}$ we have $R\tau/v=z+\frac{z^2}6$, and $\Hfun(z+\frac{z^2}6)\ge\frac{z^2}2=R^2\Lambda/v$ follows by integrating twice from $0$: $(1+\frac z3)/(1+z+\frac{z^2}6)\ge(1+\frac z3)^{-2}$ gives $\log(1+z+\frac{z^2}6)\ge z/(1+\frac z3)$, so that $\frac{d}{dz}\Hfun(z+\frac{z^2}6)=(1+\frac z3)\log(1+z+\frac{z^2}6)\ge z$. The proof consists of four steps and studies the following events related to $\bar X_m$ and $V_m$.\looseness=-1

\emph{(i)} By \eqref{eq:tropp} applied to the dilations of $X_1,\ldots,X_m$ as in the proof of Lemma~\ref{lem:bennett} ($D=d+1$, $R=b$, $v=ms^2$), with probability at least $1-(d+1)e^{-\Lambda}$,
$\norm{\bar X_m}\le\sqrt{2s^2\Lambda/m}+b\Lambda/(3m)$.

\emph{(ii)} The variables $\norm{X_i}^2-s^2$ are centered, bounded above by $b^2$, with second moment at most $b^2s^2$; \eqref{eq:tropp} with $D=1$, $R=b^2$, $v=mb^2s^2$ gives, with probability at least $1-e^{-\Lambda}$, $\frac1m\sum_i\norm{X_i}^2\le s^2+\sqrt{2s^2b^2\Lambda/m}+b^2\Lambda/(3m)\le(s+b\sqrt{\Lambda/(2m)})^2$,
and the second bound in \eqref{eq:eb-two}, with $\Lambda$ in place of $\Lambda_m$, follows from $V_m\le\frac m{m-1}\cdot\frac1m\sum_i\norm{X_i}^2$.

\emph{(iii)} Since $e^{-y}\le1-y+y^2/2$ for $y\ge0$, we have $\E e^{-\theta\norm X^2}\le1-\theta s^2+\frac12\theta^2b^2s^2\le\exp(-\theta s^2+\frac12\theta^2b^2s^2)$ for $\theta\ge0$, and using the independence of $X_i$, Chernoff's bound with $\theta=\sqrt{2\Lambda/(mb^2s^2)}$ gives, with probability at least $1-e^{-\Lambda}$, $\frac1m\sum_i\norm{X_i}^2\ge s^2-\sqrt{2s^2\kappa}$, where $\kappa:=b^2\Lambda/m$.  Since $V_m=\frac{m}{m-1}\bigl(\frac1m\sum_i\norm{X_i}^2-\|\bar X_m\|^2\bigr)\ge\frac1m\sum_i\norm{X_i}^2-\norm{\bar X_m}^2$, this gives $s\le\sqrt{\kappa/2}+\sqrt{V_m+\norm{\bar X_m}^2+\kappa/2}$.

\emph{(iv)} On the intersection of the three events (studied in $(i), (ii), (iii)$ above), of probability at least $1-(d+3)e^{-\Lambda}$, the first bound in \eqref{eq:eb-two}, with $\Lambda$ in place of $\Lambda_m$, is trivial if $\Lambda/m\ge\frac14$, as $\norm{\bar X_m}\le b$.  Otherwise, \emph{(i)} and $s\le b$ give $\norm{\bar X_m}^2\le(\sqrt2+\frac16)^2\kappa\le\frac52\kappa$, so that $s\le\sqrt{V_m}+(\sqrt{1/2}+\sqrt3)\sqrt\kappa$ by \emph{(iii)}, and by \emph{(i)}
\[
 \norm{\bar X_m}\le\sqrt{\frac{2V_m\Lambda}m}+\Bigl(1+\sqrt6+\frac13\Bigr)\frac{b\Lambda}m
 \le\sqrt{\frac{2V_m\Lambda}m}+\frac{4b\Lambda}m .
\]
Hence both parts of \eqref{eq:eb-two} hold.  With $\Lambda=\Lambda_m$, $(d+3)e^{-\Lambda_m}\le\delta_m$, and a union bound over $m\in\mathcal M$ completes the proof.
\end{proof}

The next lemma bounds the sample size at which a dyadic sequence reaches
a logarithmic threshold. In Theorem~\ref{thm:eb}, we use it to bound the validator's sample cost
and Lemma~\ref{lem:eb} to establish its accuracy.
\begin{lemma}[Dyadic stopping index]\label{lem:index}
Let $A\ge1$, $H\ge1$, $m_0\ge1$, $m_h:=2^hm_0$, $\Lambda_h:=\log\bigl(\frac{\pi^6}{108}H(h+1)^2\bigr)$, and $\mathcal L:=6+\log\bigl(H\log^2(e+A)\bigr)$.  If $Q$ is the smallest index with $m_Q\ge64A\mathcal L$, then $m_Q\ge36A\Lambda_Q$ and $m_Q\le m_0+128A\mathcal L$.
\end{lemma}
\begin{proof}
Let $\varrho:=\log(e+A)\ge1$, and note $\mathcal L\ge6$.  If $Q\ge1$, then $2^{Q-1}\le m_{Q-1}<64A\mathcal L$, so in all cases (including the $Q=0$ case) $Q+1 < 8+\log_2A+\log_2\mathcal L\le(\frac43+2/\log2)\varrho\mathcal L\le e^{3/2}\varrho\mathcal L$.  Hence $\Lambda_Q\le\log(\frac{\pi^6}{108}e^3)+\log(H\varrho^2)+2\log\mathcal L\le6+(\mathcal L-6)+\frac79\mathcal L=\frac{16}9\mathcal L$ where we used $\log(H\varrho^2)=\mathcal{L}-6$, and $m_Q\ge64A\mathcal L\ge36A\Lambda_Q$.  The upper bound holds because $m_Q=m_0$ if $Q=0$ and $m_Q=2m_{Q-1}<128A\mathcal L$ otherwise.
\end{proof}

\begin{theorem}[Empirical Bernstein validator]\label{thm:eb}
Let Assumption~\ref{ass:bounded} hold, let $\Bin\ge B$ with $\Bin>0$, and let the validation samples of each call be independent of $\Gsig_{\ell,t}$.  Define $H_{\ell,t}:=(d+1)(\ell+1)^2t^2/\bar p$, $A(v):=v/\eps^2+\Bin/\eps+1$, and
\[
  \overline N(v,H):=m_0+128A(v)\Bigl[6+\log\bigl(H\log^2(e+A(v))\bigr)\Bigr].
\]
Then, for every call $(\ell,t)$ of Algorithm~\ref{alg:eb}, conditionally on $\Gsig_{\ell,t}$ and with $x=z_{\ell,t}$:
\begin{enumerate}[label=(\roman*),leftmargin=2.4em,nosep]
\item $N^{\rm val}_{\ell,t}\le D_{\ell,t}:=\overline N(\Bin^2,H_{\ell,t})$ almost surely;
\item with probability at least $1-\delta_{\ell,t}$, $\norm{S_{m_h}(x)-\nabla f(x)}\le\rho_{\ell,t,h}(x)$ for all $h\ge0$, so that $\norm{S_m(x)-\nabla f(x)}\le\eps/4$ at the sample size $m$ at which the validator stops, and $N^{\rm val}_{\ell,t}\le\overline N(s^2(x),H_{\ell,t})$; consequently Condition~\ref{cond:V} holds with $\delta_{\ell,t}$ from \eqref{eq:budget};
\item $\E[N^{\rm val}_{\ell,t}\mid\Gsig_{\ell,t}]\le\overline N\bigl(s^2(x),H_{\ell,t}(1+D_{\ell,t})\bigr)+1$.
\end{enumerate}
In particular, $N^{\rm val}_{\ell,t}=\widetilde O\bigl(1+s^2(x)\eps^{-2}+\Bin\eps^{-1}\bigr)$ with conditional probability at least $1-\delta_{\ell,t}$ and in conditional expectation, given $\Gsig_{\ell,t}$, with no restriction on $\eps$; here $\widetilde O$ hides $m_0$ and factors logarithmic in $d$, $1/\bar p$, $\ell$, $t$, and $\Bin/\eps$.
\end{theorem}
\begin{proof}
Conditionally on $\Gsig_{\ell,t}$, the noises $Z_i:=Z(x,\xi_i)$ are i.i.d., mean zero, with $\norm{Z_i}\le B\le\Bin$, and $S_m(x)-\nabla f(x)=\bar Z_m$.  Write $\Lambda_h:=\Lambda^{\rm EB}_{\ell,t,h}=\log(\frac{\pi^6}{108}H_{\ell,t}(h+1)^2)$ and $\rho_h:=\rho_{\ell,t,h}(x)$; since samples are accumulated across stages,
$N^{\rm val}_{\ell,t}
=m_0+\sum_{h=1}^{h_\star}(m_h-m_{h-1})
=m_{h_\star}$,
where $h_\star$ is the first $h$ with $\rho_h\le\eps/4$.
 Note also that if $v\ge0$, $\Lambda'_h\ge\Lambda_h$, and
$\sqrt{V_{m_h}(x)}\le\sqrt{m_h/(m_h-1)}\,\bigl(\sqrt v+\Bin\sqrt{\Lambda'_h/(2m_h)}\bigr)$, then
\begin{equation}\label{eq:eb-stop}
m_h\ge36A(v)\Lambda'_h
\quad\Longrightarrow\quad \rho_h\le\eps/4.
\end{equation}
Indeed, the sample-size condition and $H_{\ell,t}>2$ give
$m_h\ge36\Lambda_h\ge36\log(\pi^6/54)>101$, hence
$m_h/(m_h-1)<1.01$.
Set $\alpha:=v/(\eps^2A(v))$ and
$\beta:=\Bin/(\eps A(v))$; then $\alpha+\beta\le1$
by the definition of $A(v)$. The assumed variance bound yields
\[
\begin{aligned}
\rho_h
&\le\sqrt{2.02\,v\Lambda'_h/m_h}
   +5.01\Bin\Lambda'_h/m_h\\
&\le\eps(0.24\sqrt\alpha+0.14\beta)
 \le\eps[0.11+0.14(\alpha+\beta)]
 \le\eps/4,
\end{aligned}
\]
where the second line uses $m_h\ge36A(v)\Lambda'_h$ and
$0.24\sqrt\alpha\le0.11+0.14\alpha$.
We next proceed in three steps.

(i) Almost surely, $V_m(x)\le\frac m{m-1}\Bin^2$ for all $m\ge2$.  By applying \eqref{eq:eb-stop} with $v=\Bin^2$ and $\Lambda'_h=\Lambda_h$, and Lemma~\ref{lem:index} with $A=A(\Bin^2)$ and $H=H_{\ell,t}$, we get $h_\star\le Q$ and $N^{\rm val}_{\ell,t}\le m_Q\le D_{\ell,t}$.

(ii) Apply Lemma~\ref{lem:eb} with $b=\Bin$, $\mathcal M=\{m_h:h\ge0\}$, and $\delta_{m_h}=\delta_{\ell,t,h}$.
With conditional probability at least $1-\delta_{\ell,t}$, both bounds in \eqref{eq:eb-two} hold simultaneously for all $h$.
By the definition of $\rho_h$ in \eqref{eq:eb-radius} and the stopping rule, the first gives $\norm{S_{m_{h_\star}}(x)-\nabla f(x)}\le\rho_{h_\star}\le\eps/4$; Lemma~\ref{lem:perturb} then yields Condition (V2) of the validator.
The second, together with \eqref{eq:eb-stop} (with $v=s^2(x)$ and $\Lambda'_h=\Lambda_h$) and Lemma~\ref{lem:index}, yields $N^{\rm val}_{\ell,t}\le\overline N(s^2(x),H_{\ell,t})$.
Part (i) gives Condition (V1).

(iii) Let $\Lambda'_h:=\Lambda_h+\log(1+D_{\ell,t})=\log(\frac{\pi^6}{108}H_{\ell,t}(1+D_{\ell,t})(h+1)^2)$.  By the last claim of Lemma~\ref{lem:eb} and a union bound, with probability at least $1-\sum_he^{-\Lambda'_h}\ge1-(1+D_{\ell,t})^{-1}$ the condition on $V_{m_h}(x)$ stated before \eqref{eq:eb-stop} holds with $v=s^2(x)$ for all $h$; on this event \eqref{eq:eb-stop} and Lemma~\ref{lem:index} (with $H=H_{\ell,t}(1+D_{\ell,t})$) give $N^{\rm val}_{\ell,t}\le\overline N(s^2(x),H_{\ell,t}(1+D_{\ell,t}))$, and on its complement $N^{\rm val}_{\ell,t}\le D_{\ell,t}$ by (i).  Hence $\E[N^{\rm val}_{\ell,t}\mid\Gsig_{\ell,t}]\le\overline N(s^2(x),H_{\ell,t}(1+D_{\ell,t}))+D_{\ell,t}(1+D_{\ell,t})^{-1}$, which gives (iii).
\end{proof}
\begin{remark}[Early decisions]\label{rem:early}
A validation decision often requires less accuracy than
estimating the gradient to within $\eps/4$. In particular,
candidates far from stationarity can be rejected cheaply.
Write $r:=\norm{G_\eta(x)}$, $r_h:=\norm{\widehat G_{m_h}(x)}$,
and $\rho_h:=\rho_{\ell,t,h}(x)$. On the event of
Theorem~\ref{thm:eb}(ii), Lemma~\ref{lem:perturb} gives
$r_h-\rho_h\le r\le r_h+\rho_h$ simultaneously for all $h$.
Thus, in our implementation, even when $\rho_h>\eps/4$,
we accept if $r_h+\rho_h\le\eps$ and reject if
$r_h-\rho_h>\eps/2$. These decisions preserve
Condition~\ref{cond:V} with the same $\delta_{\ell,t}$.
Since early decisions can only reduce the number of samples
used per validation call, all sample and cost bounds remain
valid, with the gradient accuracy $\eps/4$ replaced by
$\rho_h$ at an early decision.

The savings can be substantial for large residuals.
Indeed, if $r>\eps$, then $\rho_h\le r/4$ implies
$r_h-\rho_h\ge r-2\rho_h\ge r/2>\eps/2$.
Since the radii are independent of $\eps$, the sample
bound of Theorem~\ref{thm:eb}(ii) therefore holds with
$r$ in place of $\eps$.
\end{remark}
\begin{remark}\label{rem:eb}
Compared with Theorem~\ref{thm:bennett}, the leading $\eps^{-2}$ term is multiplied by the local variance $s^2(x)$ of the tested candidate instead of $\widetilde B^2+\sigma_{{\rm v},0}^2$, at the price of requiring a valid range bound. The bound of Theorem~\ref{thm:bennett}(i) is a worst case over candidates, and a Bennett call may stop below stage $\bar h$ when the variance at the candidate is small; but every such call draws at least $M_{\ell,t,0}\ge65(1+c)\sigma_{{\rm v},0}^2\Lambda_{\ell,t,0}\eps^{-2}$ samples, where $\sigma_{{\rm v},0}^2\ge64B\eps/c$ in case (A), so its cost depends on the choice of $\sigma_{{\rm v},0}$, whereas the empirical Bernstein validator has no variance proxy to choose (its parameters are $\Bin$ and $m_0$).  The radius \eqref{eq:eb-radius} and the constants are not optimized.
\end{remark}

\begin{remark}[Sub-Gaussian validation]\label{rem:subgaussian}
Appendix~\ref{app:sg} extends both validators to norm-sub-Gaussian
noise with proxy $\nu^2(x)\le r_\sigma s^2(x)$ for a known
$r_\sigma\ge1$. The Bennett test uses the batch sizes
in \eqref{sm:batch}. For EB, $2(1-1/m)V_m(x)$ bounds
$s^2(x)$ from above with high probability simultaneously
at all stages meeting the sample threshold in
\eqref{sm:eb-radius}.
Neither validator requires a range bound. Both stop almost
surely and preserve the certificate for every $\eps>0$.
For fixed $r_\sigma$ and tuning parameters, the conditional
expected sample costs per call at $x$ are
$\widetilde O(1+(\sigma_{{\rm v},0}^2+s^2(x))\eps^{-2})$
for Bennett and $\widetilde O(1+s^2(x)\eps^{-2})$ for EB
(Propositions~\ref{sm:prop} and~\ref{sm:eb-cost}).
\end{remark}

\section{Complexity of the four pairings}\label{sec:complexity}
Theorem~\ref{thm:main} and Table~\ref{tab:summary} give the complexity of all four pairings under bounded validation noise, including both cases of the Bennett validator. \mgrev{Under \eqref{sm:tail}, Corollary~\ref{cor:sg}
gives the corresponding guarantees, with explicit
parameter dependence in Appendix~\ref{app:sg-orders}.}  The restart counts are those of Corollary~\ref{cor:linear} with $q'=q$: for $q_{\rm gen}=\frac12$ and the shares \eqref{eq:budget} we have $\delta_{\max}=\delta_{0,1}=36\bar p/\pi^4$, so the constant $q$ of section~\ref{sec:framework} is $q_{\rm acc}:=\frac12(1-36\bar p/\pi^4)\in(\frac14,\frac12)$.

\begin{theorem}[Certified stationarity and complexity]\label{thm:main}
Let Assumptions~\ref{ass:smooth}, \ref{ass:oracle}, and~\ref{ass:bounded} hold.  Run Algorithm~\ref{alg:spectra} with the restart counts $R_\ell=\ceil{a_\gamma(\ell+1)}$, where $a_\gamma=2\log(1/\gamma)/(-\log(1-q_{\rm acc}))$ and $\gamma$ is the factor of the proxies \eqref{eq:proxies}; with $\GEN_\ell\in\{\GEN^{\rm PSG}_\ell,\GEN^{\rm VR}_\ell\}$ and the corresponding stepsizes $\eta_\ell$ (assuming also Assumption~\ref{ass:mss} for $\GEN^{\rm VR}_\ell$); and with Algorithm~\ref{alg:bennett} in case (A) or (B) of Theorem~\ref{thm:bennett} (assuming $B>0$) or Algorithm~\ref{alg:eb} with $\Bin\ge B$, $\Bin>0$, as validator, the validation samples of each call being independent of $\Gsig_{\ell,t}$.  Then the method stops almost surely.  With probability at least $1-\bar p$, every executed validation call stops at a batch whose sample mean satisfies $\norm{S_m(z_{\ell,t})-\nabla f(z_{\ell,t})}\le\eps/4$; on this event every executed validation decision is correct in the sense of Theorem~\ref{thm:abstract}(ii), so that $\norm{G_{\eta_{\rm out}}(x_{\rm out})}\le\eps$ with probability at least $1-\bar p$.  Moreover,
\begin{equation}\label{eq:main-cost}
  \E N_{\rm gen}\le\sum_{\ell<\bar\ell}R_\ell C^{\rm gen}_\ell+\mathfrak T_\gamma(\bar\ell;C^{\rm gen}),
  \qquad
  \E N_{\rm val}\le\sum_{\ell<\bar\ell}R_\ell C^{\rm val}_\ell+\mathfrak T_\gamma(\bar\ell;C^{\rm val}),
\end{equation}
where $C^{\rm gen}_\ell$ is $C^{\rm fb}_\ell$ of \eqref{eq:Cfb} or $C^{\rm vr}_\ell$ of \eqref{eq:Cvr}, and $C^{\rm val}_\ell$ is $\overline N{}^{\rm Ben}_{\ell,R_\ell}$ for the Bennett validator and $\overline N\bigl(\sv^2,H_{\ell,R_\ell}(1+D_{\ell,R_\ell})\bigr)+1$ for the empirical Bernstein validator.  All series in \eqref{eq:main-cost} are finite, and
\begin{align}
 \sum_{\ell<\bar\ell}R_\ell C^{\rm fb}_\ell&\le R_{\bar\ell}\Bigl[\bar\ell+\frac{64\Delta_0\widehat L}{(1-\gamma)\eps^2}+\frac{16\widehat\sigma^2}{(1-\gamma^2)\eps^2}+\frac{1024\Delta_0\widehat L\widehat\sigma^2}{(1-\gamma^3)\eps^4}\Bigr],\label{eq:fb-expanded}\\
 \sum_{\ell<\bar\ell}R_\ell C^{\rm vr}_\ell&\le R_{\bar\ell}\Bigl[3\bar\ell+\frac{384\Delta_0\widehat L\widehat\sigma}{(1-\gamma^2)\eps^3}+\frac{192\Delta_0\widehat L}{(1-\gamma)\eps^2}+\frac{24\widehat\sigma^2}{(1-\gamma^2)\eps^2}+\frac{4\widehat\sigma}{(1-\gamma)\eps}\Bigr].\label{eq:vr-expanded}
\end{align}
\end{theorem}
\begin{proof}
Propositions~\ref{prop:psg} and~\ref{prop:vr} verify Condition~\ref{cond:G} with $q_{\rm gen}=\frac12$, and Theorems~\ref{thm:bennett} and~\ref{thm:eb} verify Condition~\ref{cond:V} with the shares \eqref{eq:budget}, so the method stops almost surely by Theorem~\ref{thm:abstract}(i).  Since $\run_{\ell,t}\in\Gsig_{\ell,t}$, Theorems~\ref{thm:bennett}(ii) and~\ref{thm:eb}(ii) show that, with probability at most $\delta_{\ell,t}$, call $(\ell,t)$ is executed and stops at a batch with $\norm{S_m(z_{\ell,t})-\nabla f(z_{\ell,t})}>\eps/4$; the union bound and Lemma~\ref{lem:perturb} give the second claim.  For the costs we use Theorem~\ref{thm:abstract}(iii) and Corollary~\ref{cor:linear}: the generator costs are deterministic; $N^{\rm val}_{\ell,t}\le\overline N{}^{\rm Ben}_{\ell,t}\le\overline N{}^{\rm Ben}_{\ell,R_\ell}$ for the Bennett validator; and, for the empirical Bernstein validator, Theorem~\ref{thm:eb}(iii), $s^2(x)\le\sv^2$, the monotonicity of $\overline N(v,H)$ in $v$ and in $H$ (as $A(v)\ge1$ is nondecreasing and $H_{\ell,t}>1$), and that of $H_{\ell,t}$ and $D_{\ell,t}$ in $t$ give $\E[N^{\rm val}_{\ell,t}\mid\Gsig_{\ell,t}]\le C^{\rm val}_\ell$, hence the same bound given $\cF_{\ell,t}\subset\Gsig_{\ell,t}$. The generator bounds $C^{\rm fb}_\ell$ and $C^{\rm vr}_\ell$
grow geometrically, whereas both validation cost bounds
grow at most logarithmically in $\ell$. Hence
$\mathfrak T_\gamma$ is finite by Corollary~\ref{cor:linear}. Finally, \eqref{eq:fb-expanded}--\eqref{eq:vr-expanded} follow from $R_\ell\le R_{\bar\ell}$ and the sums $\sum_{\ell<\bar\ell}\gamma^{-j\ell}\le\gamma^{-j\bar\ell}/(1-\gamma^j)$ for $j\in\{1,2,3\}$.
\end{proof}

\begin{table}[ht]
\caption{Cost orders in stochastic gradient evaluations for
Theorem~{\rm\ref{thm:main}}, with $\Lambda:=\log((d+1)/\bar p)$.
Generator rows give the expected total generation cost over the whole run,
including restarts, for $\eps\le\min\{\widehat\sigma,(\Delta_0\widehat L)^{1/2}\}$,
up to a factor depending only on $\gamma$, $\bar\ell$, and $q_{\rm acc}$.
Validator rows give the cost per call at a candidate $x$, up to factors
depending only on $c$, $\gamma_{\rm v}$, and $m_0$ and logarithmic factors
other than $\Lambda$. The Bennett bounds hold almost surely; the empirical
Bernstein bounds hold conditionally on $\Gsig_{\ell,t}$, with probability
at least $1-\delta_{\ell,t}$ and in expectation.
The last column lists requirements in addition to
Assumptions~{\rm\ref{ass:smooth}} and~{\rm\ref{ass:oracle}} and,
for the validators, Assumption~{\rm\ref{ass:bounded}}.}
\label{tab:summary}
\centering\footnotesize
\begin{tabular}{@{}lll@{}}
\toprule
Component & Order of the cost & Requirements\\
\midrule
Generator $\GEN^{\rm PSG}_\ell$ & $\Delta_0\widehat L\widehat\sigma^2\eps^{-4}$ & ---\\
Generator $\GEN^{\rm VR}_\ell$ & $\Delta_0\widehat L\widehat\sigma\eps^{-3}+\widehat\sigma^2\eps^{-2}$ & Assumption~\ref{ass:mss}\\
\midrule
Bennett, case (A) & $1+(B^2+\sigma_{{\rm v},0}^2)\eps^{-2}\Lambda$ & $0<\eps\le c\,\sigma_{{\rm v},0}^2/(64B)$\\
Bennett, case (B) & $1+\bigl[(\Bin^2+\sigma_{{\rm v},0}^2)\eps^{-2}+\Bin^2\sigma_{{\rm v},0}^{-2}+\Bin\eps^{-1}\bigr]\Lambda$ & $\Bin\ge B$\\
Empirical Bernstein & $\bigl(1+s^2(x)\eps^{-2}+\Bin\eps^{-1}\bigr)\Lambda$ & $\Bin\ge B$, $\Bin>0$\\
\bottomrule
\end{tabular}
\end{table}

Since $C^{\rm fb}_{\bar\ell+j}\le\gamma^{-3j}C^{\rm fb}_{\bar\ell}$ and $C^{\rm vr}_{\bar\ell+j}\le\gamma^{-2j}C^{\rm vr}_{\bar\ell}$, using \eqref{eq:frakT}, \eqref{eq:main-cost} gives $\E N_{\rm gen}\le K\,C^{\rm gen}_{\bar\ell}$ with a factor $K$ that depends only on $\gamma$, $\bar\ell$, and $q_{\rm acc}$; no logarithm of $\eps$ is hidden. Since $q_{\rm acc}>1/4$ for every $\bar p\in(0,1)$, $K$ is bounded uniformly in $\bar p$, so the expected optimization cost carries
no $\log(1/\bar p)$ factor. Here $C^{\rm fb}_{\bar\ell}\le65\cdot17\,\Delta_0\widehat L\widehat\sigma^2\eps^{-4}$ when $\eps\le\min\{\widehat\sigma,(\Delta_0\widehat L)^{1/2}\}$, and $C^{\rm vr}_{\bar\ell}\le576\,\Delta_0\widehat L\widehat\sigma\eps^{-3}+31\,\widehat\sigma^2\eps^{-2}$ when $\eps\le\widehat\sigma$, the first term dominating when also $\eps\le\Delta_0\widehat L/\widehat\sigma$.

Theorem~\ref{thm:abstract}(iii) with $c_{\ell,t}\equiv1$ and Corollary~\ref{cor:linear} show that the expected number of trials, and hence of validation calls, is at most $\sum_{\ell<\bar\ell}R_\ell+\mathfrak T_\gamma(\bar\ell;\mathbf 1)$, where $\mathbf 1:=(1)_{\ell\ge0}$ is the constant sequence of ones; this bound depends only on $\gamma$, $\bar\ell$, and $q_{\rm acc}$. The validation cost carries the factor $\log(1/\bar p)$, through $\Lambda_{\ell,t,h}$ or $H_{\ell,t}$; its orders per call are listed in Table~\ref{tab:summary}.  For example, for the PSG generator with the Bennett validator in case~(A) and $\eps\le\min\{\widehat\sigma,(\Delta_0\widehat L)^{1/2}\}$,
\[
  \E[N_{\rm gen}+N_{\rm val}]\le K'\Bigl[\frac{\Delta_0\widehat L\widehat\sigma^2}{\eps^4}+\Bigl(1+\frac{B^2+\sigma_{{\rm v},0}^2}{\eps^2}\Bigr)\log\frac{d+1}{\bar p}\Bigr],
\]
where $K'$ depends only on $\gamma$, $\gamma_{\rm v}$, $c$, $\bar\ell$, $\bar h$, and $q_{\rm acc}$; the other pairings are analogous. For empirical Bernstein, Table~\ref{tab:summary} gives a per-call bound
using $s^2(x)$, whereas \eqref{eq:main-cost} uses $\sv^2$ to bound the
total expected validation cost; without this replacement,
Theorem~\ref{thm:eb}(iii) and $\run_{\ell,t}\in\Gsig_{\ell,t}$ give
$\E N_{\rm val}\le\E\sum_{\ell,t}\mathbf 1_{\run_{\ell,t}}
\bigl[\overline N\bigl(s^2(z_{\ell,t}),H_{\ell,t}(1+D_{\ell,t})\bigr)+1\bigr]$,
with contributions only from executed calls.
By Theorem~\ref{thm:bennett}(i) and the monotonicity of
$\overline N{}^{\rm Ben}_{\ell,t}$ in $t$, the total number of
Bennett validation samples used through any level $\ell'$ is almost surely
at most $\sum_{\ell\le\ell'}R_\ell\overline N{}^{\rm Ben}_{\ell,R_\ell}$.

The total cost bounds in \eqref{eq:main-cost} hold in expectation. By \eqref{eq:run-bound} and $q_{\rm acc}>1/4$, the number of trials \(N_{\rm safe}\)
executed at safe levels exceeds $n$ with probability at most
$(1-q_{\rm acc})^n\le(3/4)^n$; hence $\Prob(N_{\rm safe}\le n_\star)\ge1-\bar p$
with $n_\star:=\ceil{\log(1/\bar p)/(-\log(3/4))}$, and
\rev{summing the tail bound over $n\ge0$ gives
$\E N_{\rm safe}\le1/q_{\rm acc}<4$.}
A cost bound holding with probability at least $1-\bar p$ must allow
for longer runs, through $\bar p$-dependent bounds on $N_{\rm safe}$
and the levels reached.  With the above $R_\ell$ the resulting bound grows faster than every power of $\log(1/\bar p)$: since a level $\ell>\bar\ell$ is reached with probability at most $\gamma^{\ell(\ell+1)-\bar\ell(\bar\ell+1)}$ by Corollary~\ref{cor:linear}, about $(\log(1/\bar p)/\log(1/\gamma))^{1/2}$ levels above $\bar\ell$, with geometrically growing costs, are allowed for. Alternatively, with
$R_\ell=\max\{n_\star,\ceil{a_\gamma(\ell+1)}\}$, the method
stops by level $\bar\ell$ with probability at least $1-\bar p$,
using $O(n_\star C^{\rm gen}_{\bar\ell})$ optimization gradients
for fixed $\gamma,\bar\ell$; the price to pay is that, for $\bar\ell\ge1$,
the additional trials at unsafe levels introduce a factor
$n_\star$ into the expected optimization cost bound.
\begin{corollary}[Deterministic specialization]\label{cor:det}
Let Assumption~\ref{ass:smooth} hold and suppose exact gradients are
available. Write
$\bar\ell_L:=\ceil{\log_{1/\gamma}\max\{1,L/L_0\}}$ and
$\widehat L_L:=L_{\bar\ell_L}$.
Run Algorithm~\ref{alg:spectra} with the restart counts of
Corollary~\ref{cor:linear} for $q'=\frac34$ and the generator
$\GEN^{\rm PSG}_\ell$ with $v_k=\nabla f(x_k)$, $M_\ell=1$,
and only the smoothness proxy $L_\ell$.
Accept the candidate $z_{\ell,t}=x_\tau$ if and only if
$\norm{G_{\eta_\ell}(x_\tau)}\le\eps$.
Since $G_{\eta_\ell}(x_\tau)=(x_\tau-x_{\tau+1})/\eta_\ell$,
this test uses the computed step and requires no additional gradient
or proximal evaluation.
Then the method stops almost surely, every returned point is
$(\eps,\eta_{\rm out})$-stationary, and the expected number of gradient
evaluations is at most
\begin{gather*}
 \sum_{\ell<\bar\ell_L}R_\ell C^{\rm det}_\ell
 +\mathfrak T_\gamma(\bar\ell_L;C^{\rm det}),
 \qquad
 C^{\rm det}_\ell:=1+\frac{64\Delta_0L_\ell}{\eps^2},
 \\
 \text{where}\quad
 \sum_{\ell<\bar\ell_L}R_\ell C^{\rm det}_\ell
 \le R_{\bar\ell_L}\Bigl[
 \bar\ell_L+\frac{64\Delta_0\widehat L_L}{(1-\gamma)\eps^2}
 \Bigr].
\end{gather*}
\end{corollary}
\begin{proof}
For $\ell\ge\bar\ell_L$, the proof of Proposition~\ref{prop:psg}
with $e_k=0$ gives
$\E\norm{G_{\eta_\ell}(x_\tau)}^2
\le2\Delta_0/(\eta_\ell K_\ell)\le\eps^2/16$.
Thus (G1) holds with $q_{\rm gen}=\frac34$ by Markov's inequality.
The exact test satisfies Condition~\ref{cond:V} with
$\delta_{\ell,t}=0$ and certifies every accepted candidate.
One trial uses $K_\ell\le C^{\rm det}_\ell$ gradient evaluations,
so Theorem~\ref{thm:abstract} and Corollary~\ref{cor:linear}
apply with $q=q'=\frac34$.
The final inequality follows from $R_\ell\le R_{\bar\ell_L}$
for $\ell<\bar\ell_L$ and
$\sum_{\ell<\bar\ell_L}L_\ell\le\widehat L_L/(1-\gamma)$.
\end{proof}
\begin{remark}[Fully deterministic version] In Corollary~\ref{cor:det}, the $R_\ell$ trials at each level follow
the same deterministic trajectory and differ only in $\tau$.
In practice, one can instead run a single trajectory per level and
test each iterate using its computed step, returning the first $x_k$
with $\norm{G_{\eta_\ell}(x_k)}\le\eps$. Since $\min_{k<K_\ell}\norm{G_{\eta_\ell}(x_k)}\le\eps/4$ at
$\ell=\bar\ell_L$, this fully deterministic variant stops by level
$\bar\ell_L$ after at most
$\sum_{0\le\ell\le\bar\ell_L}K_\ell\le\bar\ell_L+1+64\Delta_0\widehat L_L/((1-\gamma)\eps^2)$
gradient evaluations. Thus, our framework recovers the classical $O(\eps^{-2})$
dependence on the stationarity tolerance for deterministic
proximal-gradient methods \cite[Theorem~10.15(c)]{beck2017}, without requiring $L$ or objective
function evaluations, but given $\Delta_0$.\looseness=-1
\end{remark}
\begin{remark}[Unknown initial objective gap]\label{rem:unknown-gap}
The valid bound $\Delta_0$ required in
Assumption~\ref{ass:smooth} can be dispensed with: the gap
can be searched for in the same way as $L$ and $\sigma$.
Let $\Delta_\star:=\Phi(x^0)-\Phiinf$, let $\Delta_0>0$ be
arbitrary, possibly smaller than $\Delta_\star$, and set
$\Delta_\ell:=\Delta_0\gamma^{-\ell}$.  At level $\ell$, use
$\Delta_\ell$ in place of $\Delta_0$ in \eqref{eq:psg-params}
and \eqref{eq:vr-params}, with the validators and the restart
counts unchanged, and let
\[
 \bar\ell_\Delta:=\ceil{\log_{1/\gamma}\max\{1,L/L_0,
 \sigma/\sigma_0,\Delta_\star/\Delta_0\}},
\]
so that $L_\ell\ge L$, $\sigma_\ell\ge\sigma$, and
$\Delta_\ell\ge\Delta_\star$ for all $\ell\ge\bar\ell_\Delta$.
The proofs of Propositions~\ref{prop:psg} and~\ref{prop:vr}
use $\Delta_0$ only as an upper bound on $\Phi(x^0)-\Phiinf$
and in the horizons $K_\ell$ and $K^{\rm vr}_\ell$.  With
$\Delta_\ell$ in its place, they give (G1) with
$q_{\rm gen}=\frac12$ for $\ell\ge\bar\ell_\Delta$, and (G2)
at every level with $\Delta_\ell$ in place of $\Delta_0$ in
\eqref{eq:Cfb} and \eqref{eq:Cvr}.  These cost bounds satisfy
$C^{\rm fb}_{\ell+j}\le\gamma^{-4j}C^{\rm fb}_\ell$ and
$C^{\rm vr}_{\ell+j}\le\gamma^{-3j}C^{\rm vr}_\ell$ for all
$\ell,j\ge0$.  Hence Theorem~\ref{thm:abstract} and
Corollary~\ref{cor:linear} apply as in the proof of
Theorem~\ref{thm:main}: the method stops almost surely, the
certification statement of Theorem~\ref{thm:main} is
unchanged, and \eqref{eq:main-cost} holds with
$\bar\ell_\Delta$ in place of $\bar\ell$ and with these
$C^{\rm gen}_\ell$.  As in the discussion following
Table~\ref{tab:summary}, \eqref{eq:frakT} gives
$\E N_{\rm gen}\le K\,C^{\rm gen}_{\bar\ell_\Delta}$ with a
factor $K$ that depends only on $\gamma$, $\bar\ell_\Delta$,
and $q_{\rm acc}$; thus, for fixed remaining parameters, the
expected generation cost is still $O(\eps^{-4})$ for PSG and
$O(\eps^{-3})$ for VR, uniformly in $\bar p$.
The dependence on the constants can be worse than with a
tight valid bound, since the three proxies share the index
$\ell$: as $\eps\downarrow0$, the leading terms of
$C^{\rm fb}_{\bar\ell_\Delta}$ and
$C^{\rm vr}_{\bar\ell_\Delta}$ are
$1024\,\gamma^{-4\bar\ell_\Delta}\Delta_0L_0\sigma_0^2\eps^{-4}$
and
$384\,\gamma^{-3\bar\ell_\Delta}\Delta_0L_0\sigma_0\eps^{-3}$,
where $\gamma^{-\bar\ell_\Delta}<\gamma^{-1}\max\{1,L/L_0,
\sigma/\sigma_0,\Delta_\star/\Delta_0\}$.  They are
$O(\Delta_\star L\sigma^2\eps^{-4})$ and
$O(\Delta_\star L\sigma\eps^{-3})$ when $\Delta_0$, $L_0$,
and $\sigma_0$ are within fixed factors of $\Delta_\star$,
$L$, and $\sigma$.  The same modification applies to
Corollary~\ref{cor:det}, with $\sigma/\sigma_0$ omitted from
the maximum, and, under \eqref{sm:tail}, to
Corollary~\ref{cor:sg}.  The requirements of the validators
are not affected.
\end{remark}
\section{Numerical experiments}\label{sec:experiments}
We compare the work needed to reach a tolerance with the
work needed to certify it, on a synthetic problem with known gradient
and on comment-moderation classifiers,
where the residual can only be estimated.

\subsection{A nonconvex test problem with exact residuals}\label{sec:exp-toy}
Let $d=10$, $g=0$ and
\begin{equation}\label{eq:toy}
 f(x):=\varphi(x_1)+\tfrac1{20}x_1^2+32\sum_{i=2}^{10}x_i^2,\qquad
 \varphi(t):=\frac{t^2}{2(1+t^2)} .
\end{equation}
This function is nonconvex in $x_1$ and strongly convex in the other nine coordinates; $L=64$, and
$x=0$ is its only stationary point. We start at
$x^0=(\frac{3}{2},\frac1{192},\ldots,\frac1{192})$, which allows us to take $\Delta_0=1/2$. We use $\nabla F(x,\xi)=\nabla f(x)+Z$, with $F(0,\xi)=f(0)$.
With probability $0.9975$, $Z=(\pm0.4\,\varphi'(x_1),
\pm1/6,\ldots,\pm1/6)$ with independent Rademacher signs, and with
probability $0.0025$, $Z$ is uniform on the unit sphere.
The additive noise in the
last nine coordinates persists near stationarity but cancels in
VR gradient differences, whereas the state-dependent noise in
the first generally does not; the rare unit-norm perturbations
allow us to compare the two validators when the typical noise
magnitude is about half its uniform bound. Assumptions~\ref{ass:oracle},
\ref{ass:bounded} and~\ref{ass:mss} hold with
$\sigma=0.52$, $B=1$, and $L=64$, respectively.

\emph{Methods.}
\SPECTRA{} runs with $\bar p=0.01$, $\gamma=1/2$, $R_\ell=3,5,7,\ldots$
as in Theorem~\ref{thm:main}. Its generators PSG and VR follow \eqref{eq:psg-params} and \eqref{eq:vr-params}
with $L_0=32=L/2$. Candidates are tested by the EB validator
(Algorithm~\ref{alg:eb}, $m_0=64$, early decisions as in Remark~\ref{rem:early}) or, in a
second set of runs with the same generator samples, by the Bennett validator
(Algorithm~\ref{alg:bennett}, known range, $c=1/2$, $\sigma_{{\rm v},0}^2=2/3$), both with
$\Bin=1$. Four adaptive methods run alone, with batches of $256$ and no validation: the line search SLAM
\cite{wang2025slam} (backtracking factor $0.9$, Armijo constant $0.1$, stepsize reset to $s$ every $50$ updates),
AdaGrad-Norm \cite{ward2020}, STORM+ \cite{levy2021}
with a multiplier on its stepsize (scaled STORM+), and Adam \cite{kingma2015}. An oracle
call is one sample gradient or value; a SLAM update costs a batch of gradients
and a batch of values at $x$ and at each stepsize tried, and a trial of \SPECTRA{} is charged up to its output $x_\tau$.
Each method has one scale ($\sigma_0$ for
PSG and VR, $s$ for SLAM, and a stepsize scale for the other three methods),
selected separately at $\eps=0.25$ and at $\eps=0.125$ on $12$ pilot seeds, among seven
values, for reaching $\norm{\nabla f}\le\eps$ early and staying there; this gives
$\sigma_0=0.25$, except for VR at $\eps=0.125$, where $\sigma_0\approx0.177$. \rev{We use the exact gradient for parameter tuning, but no
method has access to it during optimization or validation.
For each method and tolerance, we then perform $50$
independent runs from the same initial point $x^0$.}

\begin{figure}[!t]
\centering
\setlength{\abovecaptionskip}{4pt}
\includegraphics[width=0.86\linewidth,trim=0 2 0 3.5,clip]{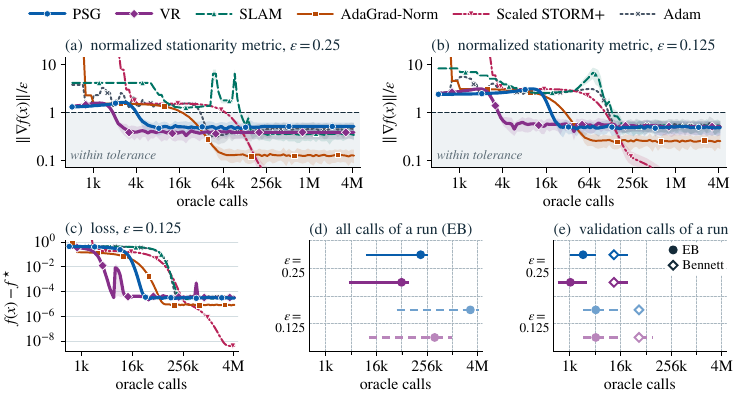}
\caption{Test problem \eqref{eq:toy}, $50$ runs per method. \textup{(a),(b)} Mean
of $\norm{\nabla f(x)}/\eps$ with $10$th to $90$th percentile band versus the oracle calls
spent on optimization; PSG and VR are \SPECTRA{} runs with EB validation, whose validation samples
are excluded from this axis, and a run that has stopped is shown at its accepted output. Scaled STORM+ and AdaGrad-Norm
start above the frame, and scaled STORM+ ends below it. \textup{(c)} Mean of $f(x)-f(0)$ for the runs of \textup{(b)}, with one
standard error; each bump of VR is a single run restarting after a rejection.
\textup{(d)} Total oracle calls per certified run, including EB validation.
\textup{(e)} Validation samples per run with EB or Bennett.
Both panels report medians and ranges.}\label{fig:toy}
\end{figure}

\emph{Reaching the tolerance.}
Both generators reach the target rapidly (panels (a) and (b) of Figure~\ref{fig:toy}),
although they start from proxies below the smoothness and noise bounds
($L_0=L/2$ and $\sigma_0\le0.25$, against $\sigma=0.52$). \mgrev{While panels (a) and (b) measure optimization cost alone,
we also assess how quickly individual runs reach and
maintain the tolerance, counting all oracle calls,
including validation. Using logarithmically spaced
checkpoints, we record retrospectively for each run the
earliest checkpoint at which the residual is within
tolerance and remains so at all subsequent checkpoints.} At $\eps=0.25$ and $0.125$,
respectively, the median budgets over $50$ runs (in thousands
of calls) are $1.9$ and $3.8$ for VR, $4.1$ and $19.5$
for PSG, $17.9$ and $30.0$ for AdaGrad-Norm, and
between $32.8$ and $142.9$ for the remaining three methods. The ranking changes at larger budgets: certified outputs have
mean residuals between $0.39\eps$ and $0.51\eps$, whereas at
$2^{22}$ calls scaled STORM+ achieves $0.003\eps$ and
$0.005\eps$, and AdaGrad-Norm $0.13\eps$ and $0.25\eps$,
respectively; these two methods also attain the lowest
objective values in panel (c), which are computed solely for assessment. \mgrev{Some stand-alone methods attain smaller residuals
at larger budgets. However, the budget needed to reach
the prescribed tolerance is unknown in advance.
\SPECTRA{} determines when to stop by certifying
$\eps$-stationarity at the prescribed confidence level.
Its curves flatten because accepted outputs are retained.}

\emph{Certification cost.}
Panel (d) of Figure~\ref{fig:toy} shows
the total number of oracle calls per certified run, including
both optimization and EB validation: VR incurs a lower median
total cost than PSG at both tolerances.
\rev{Panel (e) isolates the validation cost: for both generators
and both tolerances, the median number of validation samples
was lower for EB than for Bennett. EB adapts to the observed variance and permits
early decisions, whereas Bennett must draw a full initial
batch determined in part by its variance proxy
(Remarks~\ref{rem:early} and~\ref{rem:eb}).}

\emph{A nonsmooth term.}
To examine whether the advantages of VR and EB persist in
the nonsmooth setting, we add $g(x)=0.05\norm{x}_1$
to \eqref{eq:toy} and replace $x_i^2$ by
$(x_i-\frac1{96})^2$ for $i\ge6$, so that the unique
stationary point has five zero and five nonzero coordinates,
and repeat the experiment with the same tuning protocol and \rev{$\Delta_0=0.55$, since $\Phi(x^0)\approx0.544$ and $\Phi\ge0$.} All $400$ runs ($50$ seeds per combination of generator,
validator, and tolerance) terminated with an
$\eps$-stationarity certificate. Evaluating the residual
using the exact gradient and the trial stepsize revealed
that every output satisfied $\norm{G_\eta(x)}\le0.755\eps$. Both advantages persist: with EB validation, the median total cost of PSG was
$2.4$ and $3.7$ times that of VR at $\eps=0.25$ and
$\eps=0.125$, respectively, and EB again required fewer validation
samples than Bennett. Moreover, the fraction of outputs
recovering the exact sparsity pattern increased from
$14\%$ to $77\%$ as the tolerance was halved.
\subsection{Comment moderation}\label{sec:exp-problem}
To detect harmful online comments, we train one binary
classifier (a \emph{head}) per label following the approach of \cite{markov2023} using the $1{,}804{,}874$ training examples from the
Civil Comments dataset \cite{borkan2019}.\footnote{The
dataset is publicly available at
\url{https://huggingface.co/datasets/google/civil_comments}.}
For each of six labels from this dataset, including \emph{toxicity} and \emph{identity attack}, $y=1$
if at least half the raters assigned it and $y=-1$ otherwise. We use the fixed pretrained encoder
\texttt{all-MiniLM-L6-v2}\footnote{Available at
\url{https://huggingface.co/sentence-transformers/all-MiniLM-L6-v2}.},
which combines Sentence-BERT \cite{reimers2019} with the
MiniLM architecture \cite{wang2020minilm}, to map each comment
to a unit vector in $\R^{384}$. We center these vectors by
the training mean and rescale them so that $\norm{u_i}\le1$
in training. Only the classification heads are trained.
To balance the classes, we select a label sign uniformly
and then a training comment uniformly from that class.
We apply mixup \cite{zhang2018} to two independent draws
$(u,y)$ and $(u',y')$, choosing the mixing weight
$\theta$ independently and uniformly on $[0,1]$
(the case $\alpha=1$ in \cite{zhang2018}).
For the mixed input $w=\theta u+(1-\theta)u'$,
the classifier score is
$\zeta=\sum_{j=1}^{256}a_j\tanh(x_j^\top w)$.
We train $x=(x_1,\ldots,x_{256})\in\R^{98{,}304}$, with $x_j\in\R^{384}$,
and fix $a_j=-a_{j+128}=1/16$ for $j\le128$ so that $\norm a=1$.
For $\xi=(u,y,u',y',\theta)$, the sample loss is
\begin{equation}\label{eq:head}
 F(x,\xi):=\theta\log(1+e^{-y\zeta})+(1-\theta)\log(1+e^{-y'\zeta})
 +\tfrac12\lambda_{\rm reg}\norm x^2,\qquad \lambda_{\rm reg}=10^{-4}.
\end{equation}
We draw $x_1^0,\ldots,x_{128}^0$ once
with independent $N(0,(0.02)^2)$ entries and set
$x_{j+128}^0=x_j^0$ for $j\le128$, so that $\zeta(x^0, w) = 0$ and
$\Delta_0=\log 2+\lambda_{\rm reg}\norm{x^0}^2/2+g(x^0)$.
The logistic loss and $\tanh$ have slopes bounded by one. Thus
$\norm{\nabla\zeta}\le\norm a\norm w\le1$, giving $\sigma\le1$ and
$\Bin=2$ since the quadratic adds no noise. The score Hessian is block
diagonal with blocks $a_j\tanh''(x_j^\top w)ww^\top$ of norm at most
$4/(16\cdot3\sqrt3)$. Logistic curvature at most $1/4$ gives sample
smoothness $L_*:=1/4+1/(12\sqrt3)+10^{-4}<0.2983$.

\emph{Protocol.}
\SPECTRA{} runs as in section~\ref{sec:exp-toy}, with EB validation, $\Bin=2$,
$(L_0,\sigma_0)=c_0\,(L_*,1)$ for a scale $c_0>0$
and, unless stated otherwise, $g=0$. We cannot evaluate $\nabla f$ in closed form, as the expectation is over all pairs of training comments and over $\theta$; as a diagnostic we use
$\widehat r=\sqrt{\max\{0,\ip{G_\eta(x;v_1)}{G_\eta(x;v_2)}\}}$ with two
independent mean gradients $v_1,v_2$ and the trial
stepsize $\eta$. For $g=0$ the inner product is unbiased for
$\norm{\nabla f(x)}^2$; $\widehat r$ itself can be biased. We use $\widehat r$ solely to evaluate the methods and to tune their parameters;
it never enters an update or a validation decision, and its samples are not charged.
For each method, we tune one scale ($c_0$ for PSG and VR, and the
scale of section~\ref{sec:exp-toy} otherwise)
on \emph{identity attack} using five pilot seeds,
separately for $\eps=0.005$ and $\eps=0.0005$. \rev{We maximize the number of pilot runs satisfying
$\widehat r\le\eps$ after $10^5$ and $8\cdot10^6$
oracle calls, respectively, and reuse the selected
settings for \emph{toxicity}.} The stand-alone methods use batches of $256$; at $\eps=0.0005$ their batch size
is selected together with the scale.
This gives $c_0=10^{-3/2}$ for PSG, $c_0=0.1$ for VR and scale $1$ with batches of $256$ for AdaGrad-Norm at both tolerances;
SLAM, scaled STORM+ and Adam have the scales $10$, $\sqrt{10}$ and $0.001$ at $\eps=0.005$, and $10^{-1/2}$, $1$ and $0.001$ at $\eps=0.0005$. All subsequent comparisons use $50$ new seeds. Calls are counted as in section~\ref{sec:exp-toy}, except that the batch value at $x$ comes with the
batch gradient at no charge. At fixed budgets, which
exclude validation, $\widehat r$ uses $16{,}384$ fresh samples per mean ($1{,}638{,}400$ at
$\eps=0.0005$); a run meets the estimated target if
$\widehat r\le\eps$.

\begin{figure}[!t]
\centering
\setlength{\abovecaptionskip}{4pt}
\includegraphics[width=0.86\linewidth,trim=0 2 0 3.5,clip]{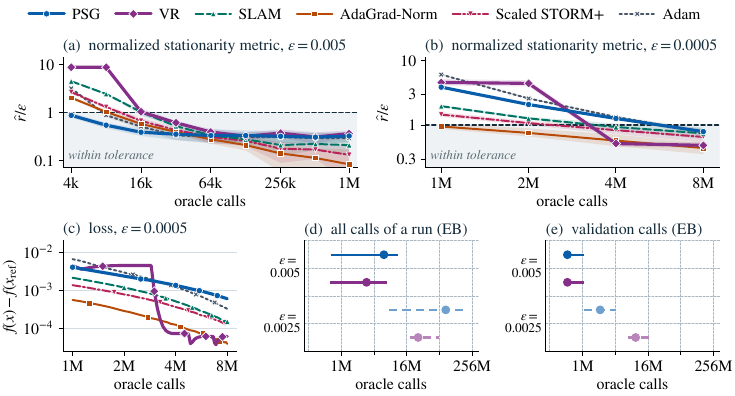}
\caption{Identity attack, $50$ runs per method, with the setting selected at the
tolerance of the panel. Panels as in Figure~\ref{fig:toy}, with the estimate $\widehat r$
in place of $\norm{\nabla f(x)}$ (the shaded region marks $\widehat r\le\eps$) and an estimate of
$f(x)-f(x_{\rm ref})$ in \textup{(c)}, where $x_{\rm ref}$ is the average
of the last $4{,}096$ iterates of a separate run of
stochastic gradient descent with $8{,}192$ steps
and batch size $4{,}096$. For certified runs with EB validation at $\eps=0.005$ and
$\eps=0.0025$, panels \textup{(d)} and \textup{(e)} report
the median and range of total oracle calls and validation
samples per run, respectively.}\label{fig:runs}
\end{figure}

\begin{figure}[!t]
\centering
\setlength{\abovecaptionskip}{4pt}
\includegraphics[width=0.86\linewidth,trim=0 2 0 3.5,clip]{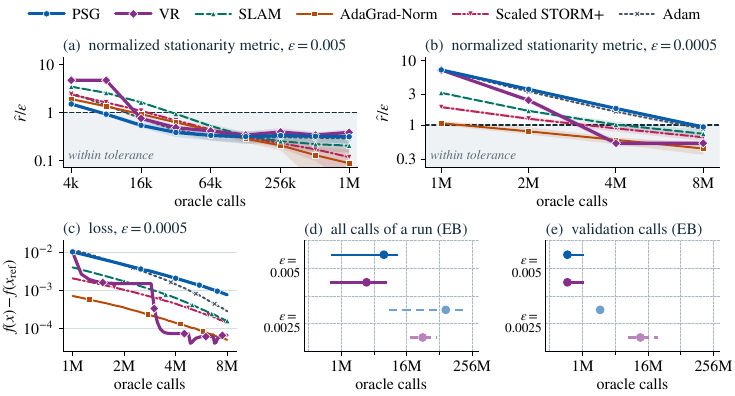}
\caption{Toxicity, $50$ runs per method, with the settings, seeds, axes and
panels of Figure~\ref{fig:runs}; no setting was selected on this label.}\label{fig:runs-tox}
\end{figure}

\emph{Reaching the tolerance.}
Figures~\ref{fig:runs} and~\ref{fig:runs-tox} are the analogues of Figure~\ref{fig:toy}. At $\eps=0.005$ (panels (a)), PSG is the first method
whose mean estimated residual falls below the tolerance
on both labels, and at later checkpoints all methods meet
the estimated target in all $50$ runs. Later SLAM, AdaGrad-Norm and scaled
STORM+ go lower, whereas PSG and VR, with batch sizes set for the tolerance,
and Adam level off.
\rev{At $\eps=0.0005$ (panels (b)), the advantage of
VR becomes apparent. At a budget of $4$ million oracle calls, VR meets the estimated target
in all $50$ runs on each label, whereas PSG meets it
in none. At $8$ million calls, both generators meet
the target in every run, and the remaining methods
in nearly all runs. On both labels, VR achieves the lowest mean estimated
residual at $4$ million oracle calls and AdaGrad-Norm
at $1$, $2$, and $8$ million calls.}
At each of these four budgets, the same method also
achieves the lowest mean estimated loss in panels (c).

\emph{Certified stopping.}
\SPECTRA{} needs no diagnostic to stop. We ran it with PSG and with VR to
acceptance at $\eps=0.005$ and at $\eps=0.0025$
(where the same procedure with a pilot budget of $10^5$ calls
gave $c_0=10^{-3/2}$ for both generators), on $50$
further seeds, on both labels (panels (d) and (e)). \rev{We repeated the experiment on the remaining four
labels and performed $50$ additional VR
runs on identity attack with $g(x)=3\cdot10^{-5}\norm{x}_1$
at $\eps=0.005$. For each of the $1{,}250$ accepted outputs, we
computed $\widehat r$ using two independent sample
means of $2^{20}$ fresh stochastic gradients each.
All  outputs satisfied $\widehat r<0.753\eps$,
well below the prescribed tolerance. For the true
residual, Theorem~\ref{thm:abstract}(ii) guarantees
$\eps$-stationarity with probability at least
$1-\bar p$ in each run.} \rev{Here we used only EB validation, which required fewer
samples than Bennett validation on the synthetic problem.
As in the synthetic experiment, VR achieved a lower
median total cost than PSG at both tolerances, on each of the six labels.}

\section{Conclusion}\label{sec:conclusion}

Under bounded noise or the norm-sub-Gaussian condition of Appendix~\ref{app:sg}, a stochastic
first-order method for nonconvex composite optimization
can certify $\eps$-stationarity of its output without
knowing the smoothness or variance constants or prescribing
a total iteration budget. Whatever the generator, the validator
alone ensures that a point with residual above $\eps$ is returned
with probability at most $\bar p$ (Theorem~\ref{thm:abstract}).
\rev{With either generator (the variance-reduced one under mean-square smoothness),
\SPECTRA{} stops almost surely (Theorem~\ref{thm:main} and Corollary~\ref{cor:sg}), and with linearly growing
restart counts its expected optimization cost is at most
a constant multiple of the cost bound for a single trial
at the first safe level:} $O(\eps^{-4})$ for
the fixed-batch generator and
$O(\eps^{-3})$ for the variance-reduced generator, matching
the $\eps$-dependence of the lower bounds
for the corresponding bounded-variance oracle models
\cite{arjevani2023}. By validating candidates individually, \SPECTRA{} confines
the factor $\log(1/\bar p)$ to
the lower-order expected validation cost, and its sequential empirical
Bernstein validator adapts
its sample size to the local noise variance without an initial variance estimate.
In our experiments, all
certified outputs had exact or estimated residuals below
tolerance, variance reduction lowered the median total
cost, and empirical Bernstein validation required fewer
samples than Bennett validation in the median on the
synthetic problem. Although some adaptive methods attained smaller residuals
at larger budgets, \SPECTRA{} additionally determines
when to stop and certifies stationarity at the prescribed
confidence level without requiring a computational budget
in advance.

For bounded noise, EB requires a known range bound. The Bennett
validator can dispense with it under a small-tolerance condition
that cannot be checked at run time (Remark~\ref{rem:bennett}).
For norm-sub-Gaussian noise, both variants instead require a known
bound on the ratio of the proxy to the local variance wherever
the latter is positive (Remark~\ref{rem:subgaussian}).
For both generators, the termination and complexity
guarantees are stated for a valid upper bound $\Delta_0$ on
the initial objective gap. Without one, the gap can be
searched for in the same way as $L$ and $\sigma$, at the
price of a possibly weaker dependence on the problem
constants (Remark~\ref{rem:unknown-gap}). The validity of the
certificate is independent of this bound. Future research directions include sharpening the
empirical Bernstein bounds building on \cite{martinez2026},
extending validation to heavy-tailed noise through
clipping, and developing warm-started trials and
adaptive generators.

\Needspace{8\baselineskip}
\appendix
\section{Validation under norm-sub-Gaussian noise}\label{app:sg}
We retain Assumption~\ref{ass:oracle} and replace Assumption~\ref{ass:bounded}
by the following condition. For every $x\in\dom g$ with $s^2(x)>0$, there
is a proxy $\nu^2(x)>0$ such that
\begin{equation}\label{sm:tail}
 \Prob\{\norm{Z(x,\xi)}>a\}\le 2\exp\!\left(-\frac{a^2}{2\nu^2(x)}\right)
 \quad(a>0),\qquad \nu^2(x)\le r_\sigma s^2(x).
\end{equation}
Here $r_\sigma\ge1$ is a known uniform bound. The proxy $\nu^2(x)$ and the variance
$s^2(x)$ may both be unknown. If $s^2(x)=0$, the noise vanishes almost surely.
\mgrev{This condition adapts Assumptions~5--6 of
\cite{aybat2026sgdab}, imposed there on the stochastic
gradients with respect to both minimization and
maximization variables, to our single stochastic
gradient oracle}. Moreover, $\nu^2(x)\le r_\sigma\sigma^2$
wherever the variance is positive. \mgrev{For example, let $Z(x,\xi)=\lambda(x)Y(\xi)$,
where $Y$ is a centered random vector with a fixed
distribution and positive variance. A finite tail proxy
$\nu_Y^2$ exists for all compactly supported distributions,
Gaussian and skew-normal distributions, generalized normal
distributions with shape parameter at least two, and finite
mixtures thereof. Since both the proxy and the variance
scale by $\lambda(x)^2$, any known upper bound on
$\nu_Y^2/\E\norm{Y}^2$ applies uniformly in $x$.
When $\lambda(x)=0$, the noise vanishes.}
For bounded noise, a finite uniform ratio also exists
whenever $\dom g$ is compact and $s^2(x)$ is continuous
and strictly positive on $\dom g$, in which case one may take
$r_\sigma=B^2/\min_{x\in\dom g}s^2(x)$.
Positive variance is natural in machine learning applications
with noisy or heterogeneous data, where individual sample
gradients may differ even at a minimizer.

For each call $(\ell,t)$, use an i.i.d.\ validation stream independent of
$\Gsig_{\ell,t}$. Fix an executed call and condition on $\Gsig_{\ell,t}$,
so that $x=z_{\ell,t}$ is fixed. Until
Corollary~\ref{cor:sg}, probabilities and expectations are conditional
on this information. Write $v=s^2(x)$, $\nu^2=\nu^2(x)$ when $v>0$,
and, for $m\ge2$ i.i.d.\ validation samples
$\xi_1,\ldots,\xi_m$ at $x$, set
\[
 \bar Z_m=S_m(x)-\nabla f(x),\qquad
 W_m=\Bigl(1-\frac1m\Bigr)V_m(x)
     =\frac1m\sum_{i=1}^m\norm{Z(x,\xi_i)}^2-\norm{\bar Z_m}^2 .
\]
\mgrev{We retain the failure budgets in \eqref{eq:budget} and
use the concentration inequalities of
\cite[Theorem~33]{aybat2026sgdab}, where (71) controls
the sample mean error and (72a)--(72b) control the lower
and upper tails of $W_m-v$, respectively}. For unbounded noise,
we cannot invoke the deterministic sample bounds of
Theorems~\ref{thm:bennett}(i) and~\ref{thm:eb}(i).
We bound the expected cost by controlling the probability of reaching
each successive stage.

\subsection{Bennett validation}\label{sm:section}
Keep $c,\gamma_{\rm v},\sigma_{{\rm v},0}$ as in section~\ref{sec:bennett}.
Write $u_h=\sigma_{{\rm v},0}\gamma_{\rm v}^{-h}$ and
$\Lambda_h=\Lambda_{\ell,t,h}$. In Algorithm~\ref{alg:bennett}
replace \eqref{eq:Mval} by
\begin{equation}\label{sm:batch}
 M_h=\ceil{\Lambda_h D_h},\qquad
 D_h=\max\left\{\frac{512r_\sigma(1+c)u_h^2}{\eps^2},\,4096r_\sigma^2\right\}.
\end{equation}
At each stage $h=0,1,\ldots$, use a fresh batch of $m=M_h$ samples from the stream.
Stop at the first stage with $W_m\le(1+c)u_h^2$ and accept if and only if
$\norm{G_{\eta_\ell}(x;S_m(x))}\le3\eps/4$. The first term in $D_h$
controls the mean error at small variance. The second makes a pass
unlikely at large variance.

\begin{proposition}[Bennett validation]\label{sm:prop}
For every $\eps>0$, the modified validator satisfies Condition~\ref{cond:V}.
With probability at least $1-\delta_{\ell,t}$ the sample mean at stopping
is within $\eps/4$ of $\nabla f(x)$. For $w\ge0$, define
\begin{equation}\label{sm:cost}
 H(w)=\min\{h\ge0:(1+c)u_h^2\ge 2w/\gamma_{\rm v}^2\},\qquad
 \mathcal N_{\ell,t}(w)=(H(w)+4)M_{H(w)}+2 .
\end{equation}
Then $\E[N^{\rm val}_{\ell,t}\mid\Gsig_{\ell,t}]
\le\mathcal N_{\ell,t}(v)$.
\end{proposition}
\begin{proof}
If $v=s^2(x)=0$, the first batch passes with the exact gradient and $H(0)=0$.
Suppose $v>0$. Write $\Prob_h$ and $\E_h$ for probability and expectation
conditional also on reaching stage $h$, whenever this event has positive
probability. It depends only on earlier batches, so the $m=M_h$ samples
at this stage are still i.i.d.\ at $x$.

\emph{Accuracy.}
\mgrev{For the fixed candidate $x$, we use the variance split of
Lemma~\ref{lem:val-conc} and adapt the tail estimates in
\cite[proof of Theorem~37]{aybat2026sgdab}}. If $v\le2(1+c)u_h^2$, then \eqref{sm:tail} gives
$\nu^2\le2r_\sigma(1+c)u_h^2$. \mgrev{Applying
\cite[Theorem~33, (71)]{aybat2026sgdab} with
$t=\eps/4$ and $m=M_h$ yields}
\[
 \Prob_h\{\norm{\bar Z_m}>\eps/4\}
 \le(d+1)\exp\!\left(-\frac{m\eps^2}{256\nu^2}\right)
 \le(d+1)e^{-\Lambda_h}.
\]
If $v>2(1+c)u_h^2$, a pass implies
$W_m\le(1+c)u_h^2<v/2$. \mgrev{We apply
\cite[Theorem~33, (72a)]{aybat2026sgdab} with
$t=v/2$, so that}
$b:=t/(32\nu^2)=v/(64\nu^2)\ge1/(64r_\sigma)$
by \eqref{sm:tail}.
Since $r_\sigma\ge1$, $\min\{b^2,b\}\ge1/(4096r_\sigma^2)$,
and hence
\[
 \Prob_h\{W_m\le v/2\}
 \le e^{-m\min\{b^2,b\}}+(d+1)e^{-mb}\le(d+2)e^{-\Lambda_h}.
\]
In the first case, an inaccurate gradient estimate is unlikely,
whereas in the second case, a pass is unlikely. Thus, the
probability of a pass with an inaccurate gradient estimate satisfies
\[
\begin{aligned}
\Prob_h\{W_m\le(1+c)u_h^2,\ \norm{\bar Z_m}>\eps/4\}
&\le
\begin{cases}
\Prob_h\{\norm{\bar Z_m}>\eps/4\},
  & v\le2(1+c)u_h^2,\\
\Prob_h\{W_m\le v/2\},
  & v>2(1+c)u_h^2,
\end{cases}\\
&\quad\le(d+2)e^{-\Lambda_h}
=\frac{d+2}{6(d+1)}\delta_{\ell,t,h}
\le\delta_{\ell,t,h},
\end{aligned}
\]
where the equality follows from the definition of $\Lambda_h$.
Multiplying by the probability of reaching each stage and summing over
$h$ bounds the probability of stopping with mean error above $\eps/4$
by $\sum_h\delta_{\ell,t,h}=\delta_{\ell,t}$. Lemma~\ref{lem:perturb}
then gives both inequalities in (V2).

\emph{Termination and cost.}
Let $T$ be the first passing stage, with $T=\infty$ if none passes.
Set $H=H(v)$ and $\alpha=\gamma_{\rm v}^2/2$. Since $V_m(x)$ is unbiased,
$\E_h W_m=(1-1/m)v$. For $h\ge H$, Markov's inequality
and the definition of $H$ give
\[
 \Prob_h\{W_m>(1+c)u_h^2\}\le\frac{v}{(1+c)u_h^2}\le\alpha .
\]
Successive conditioning gives $\Prob\{T\ge H+j\}\le\alpha^j$ for $j\ge0$,
which proves (V1). By \eqref{eq:budget} and $\Lambda_H\ge2$,
$\Lambda_{H+j}\le\Lambda_H+2\log(1+j)\le(1+j)\Lambda_H$.
As $D_{H+j}\le\gamma_{\rm v}^{-2j}D_H$,
$M_{H+j}\le(1+j)\gamma_{\rm v}^{-2j}M_H+1$.
Since $M_h$ is nondecreasing, $\alpha\gamma_{\rm v}^{-2}=1/2$ and $\alpha<1/2$,
\begin{align*}
 \E N^{\rm val}_{\ell,t}
 &=\sum_{h\ge0}M_h\Prob\{T\ge h\}\\
 &\le H M_H+M_H\sum_{j\ge0}(1+j)2^{-j}+\sum_{j\ge0}\alpha^j
 \le(H+4)M_H+2 .
\end{align*}
\end{proof}
Only the analysis uses $H$. If $H>0$, the minimality of $H$ gives
$(1+c)\gamma_{\rm v}^2u_H^2=(1+c)u_{H-1}^2<2v/\gamma_{\rm v}^2$,
so in all cases
$u_H^2\le\max\{u_0^2,2v/((1+c)\gamma_{\rm v}^4)\}$.
For fixed $r_\sigma,c,\gamma_{\rm v}$, \eqref{sm:batch} thus gives
$M_H=O(\Lambda_H(1+(u_0^2+v)/\eps^2))$.
Since $H=O(\log(e+v/u_0^2))$ and
$\Lambda_H=\Lambda_0+2\log(H+1)$, suppressing logarithmic
factors in $(H+4)M_H+2$ yields a conditional expected cost
of $\widetilde O(1+(u_0^2+v)/\eps^2)$.

\subsection{Empirical Bernstein validation}\label{sm:eb}
We retain the cumulative sampling scheme of
Algorithm~\ref{alg:eb} but replace the confidence radius
in \eqref{eq:eb-radius}, since \eqref{sm:tail} allows
unbounded noise and hence a finite range bound $\Bin$
need not exist. Instead, we use $2W_m$ as a high-probability
upper bound on $v$ once the sample size is sufficiently large.
To see why we impose a minimum sample size, consider
$f(x)=x^2/2$, $g\equiv0$, and $\nabla F(x,\xi)=x+Z$,
where $Z$ takes values $\pm1$ with equal probability.
At $x=1$, two independent stochastic gradients are both
zero with probability $1/4$, giving $S_2(1)=W_2=0$,
although $\nabla f(1)=1$. Without a minimum sample-size
requirement, a confidence radius proportional to
$\sqrt{W_m}$ would then vanish. With $m_0=2$, the rule
below would therefore incorrectly accept $x=1$ with
probability at least $1/4$ for every $0<\eps<1$.

At stage $h\ge0$, use the first $m_h=2^hm_0$ samples of the same
validation stream, with integer $m_0\ge2$, and set
$\Lambda_h=\Lambda^{\rm EB}_{\ell,t,h}$ as in \eqref{eq:eb-radius}.
Replace the radius there by
\begin{equation}\label{sm:eb-radius}
 \rho_h=
 \begin{cases}
 \displaystyle\sqrt{\frac{32r_\sigma W_{m_h}\Lambda_h}{m_h}},
                  &m_h\ge256r_\sigma^2\Lambda_h,\\[4pt]
 +\infty,         &m_h<256r_\sigma^2\Lambda_h .
 \end{cases}
\end{equation}
Call a stage \emph{eligible} if $\rho_h$ is finite. Stop at the first
stage $T$ with $\rho_T\le\eps/4$ and accept if and only if
$\norm{G_{\eta_\ell}(x;S_{m_T}(x))}\le3\eps/4$.

\begin{lemma}[Simultaneous coverage]\label{sm:eb-uniform}
With probability at least $1-\delta_{\ell,t}$, at every eligible stage $h$,
\begin{equation}\label{sm:eb-event}
 \tfrac12v\le W_{m_h}\le2v,\qquad \norm{\bar Z_{m_h}}\le\rho_h ,
\end{equation}
where $\rho_h$ is as in \eqref{sm:eb-radius}.
\end{lemma}
\begin{proof}
For $v=0$ the observations are exact. Suppose $v>0$ and fix an
eligible $h$. Write $m=m_h$, $\Lambda=\Lambda_h$, and $Z_i=Z(x,\xi_i)$.
Since successive stages reuse samples, we analyze the first $m$ observations
without conditioning on whether the rule reaches $h$. \mgrev{Applying \cite[Theorem~33, (71)]{aybat2026sgdab} with
deviation} $t=4\nu\sqrt{\Lambda/m}$ gives
$\norm{\bar Z_m}^2\le16\nu^2\Lambda/m$ except on an event
of probability at most $(d+1)e^{-\Lambda}$.
Thus, by \eqref{sm:tail} and eligibility,
\begin{equation}\label{sm:mean}
 \norm{\bar Z_m}^2\le\frac{16r_\sigma v\Lambda}{m}
 \le\frac{v}{16r_\sigma}\le\frac{v}{16}.
\end{equation}
For the lower bound on $W_m$, we adapt step~(iii) of the proof of
Lemma~\ref{lem:eb}. With $Y=\norm{Z_1}^2$, integration of \eqref{sm:tail} gives
\[
 \E Y^2=\int_0^\infty 2y\Prob\{Y>y\}\,dy
 \le4\int_0^\infty y e^{-y/(2\nu^2)}\,dy
 =16\nu^4\le16r_\sigma^2v^2 .
\]
For $\theta\ge0$, using $e^{-z}\le1-z+z^2/2$ for $z\ge0$,
\[
 \E e^{\theta(v-Y)}
 \le e^{\theta v}(1-\theta v+\tfrac12\theta^2\E Y^2)
 \leq e^{\theta v}
\left(1-\theta v+8\theta^2r_\sigma^2v^2\right)
 \le e^{8\theta^2r_\sigma^2v^2},
\]
where in the last inequality we used $1+u\le e^u$ for $u\in \mathbb{R}$, with the specific choice $u = -\theta v+8\theta^2r_\sigma^2v^2$. Writing $Y_i:=\norm{Z_i}^2$, Chernoff's inequality and
independence give, for $a,\theta>0$,
\[
 \Prob\left\{\sum_{i=1}^m(v-Y_i)\ge ma\right\}
 \le e^{-m\theta a}\prod_{i=1}^m\E e^{\theta(v-Y_i)}
 \le e^{m(8\theta^2r_\sigma^2v^2-\theta a)}.
\]
Minimizing the exponent over $\theta>0$ gives
$\theta=a/(16r_\sigma^2v^2)$ and hence
\[
 \Prob\left\{\frac1m\sum_{i=1}^m\norm{Z_i}^2\le v-a\right\}
 \le \exp\!\left(-\frac{ma^2}{32r_\sigma^2v^2}\right),\qquad a>0 .
\]
\mgrev{Taking $a=v\sqrt{32r_\sigma^2\Lambda/m}\le v/\sqrt8$
by eligibility, we obtain
$\frac1m\sum_{i=1}^m\norm{Z_i}^2\ge v(1-1/\sqrt8)$
with probability at least $1-e^{-\Lambda}$.
Combining this with \eqref{sm:mean} by a union bound,
with probability at least $1-(d+2)e^{-\Lambda}$,
\[
 W_m=\frac1m\sum_{i=1}^m\norm{Z_i}^2-\norm{\bar Z_m}^2
 \ge v(1-1/\sqrt8-1/16)\ge v/2 .
\]}On the same event, since $v\le2W_m$, \eqref{sm:mean} gives
$\norm{\bar Z_m}^2\le16r_\sigma v\Lambda/m
\le32r_\sigma W_m\Lambda/m=\rho_h^2$.
Hence $\norm{\bar Z_{m_h}}\le\rho_h$, explaining the choice of the 
coefficient 32 in \eqref{sm:eb-radius}.

For the upper tail, recall that $W_m=(1-1/m)V_m(x)$.
By \eqref{sm:tail}, $z:=v/(16\nu^2)\ge1/(16r_\sigma)$,
so $\min\{z^2,z\}\ge1/(256r_\sigma^2)$ since $r_\sigma\ge1$.
\mgrev{Applying \cite[Theorem~33, (72b)]{aybat2026sgdab} with}
deviation $t=v$ therefore gives, for every $m\ge2$,
\begin{equation}\label{sm:upper}
 \Prob\{W_m>2v\}=\Prob\{W_m-v>v\}
 \le e^{-m\min\{z^2,z\}}
 \le e^{-m/(256r_\sigma^2)}.
\end{equation}
The eligibility threshold makes this at most $e^{-\Lambda}$.
The three failure probabilities sum to at most
$(d+3)e^{-\Lambda}\le\delta_{\ell,t,h}$ since $d+3\le2(d+1)$.
Summing over $h$ using \eqref{eq:budget} proves \eqref{sm:eb-event}.
\end{proof}

The constants in \eqref{sm:batch} and \eqref{sm:eb-radius}
have not been optimized. The next proposition bounds the
number of samples used by the EB validator at trial
$(\ell,t)$, both with high probability and in conditional
expectation. %
\begin{proposition}[EB stopping and local cost]\label{sm:eb-cost}
For $w\ge0$, use $H_{\ell,t}$ from Theorem~\ref{thm:eb} and define
\begin{align*}
 A_*(w)&=\tfrac1{36}\max\{256r_\sigma^2,1024r_\sigma w/\eps^2\},\\
 \mathcal M_{\ell,t}(w)
 &=m_0+128A_*(w)\big[6+\log\big(H_{\ell,t}\log^2(e+A_*(w))\big)\big].
\end{align*}
For every $\eps>0$, the rule \eqref{sm:eb-radius} satisfies
Condition~\ref{cond:V}. With probability at least $1-\delta_{\ell,t}$,
$\norm{\bar Z_{m_T}}\le\eps/4$ and
$N^{\rm val}_{\ell,t}\le\mathcal M_{\ell,t}(v)$.
Moreover, $\E[N^{\rm val}_{\ell,t}\mid\Gsig_{\ell,t}]
\le\tfrac32\mathcal M_{\ell,t}(v)$.
\end{proposition}
\begin{proof} We first outline the proof strategy. The stopping stage $T$
is random because it depends on the observed validation
samples. For a fixed candidate $x$, we show that $T\le Q$
with high probability, where $Q$ is a deterministic index
depending only on the true variance $v$ and the algorithmic
parameters. We then control the tail of $T$ beyond $Q$
to bound the expected sample cost.

Note that $H_{\ell,t}\ge 2/\bar p>2$ by definition,
since $d\ge1$, $\ell\ge0$, $t\ge1$, and $\bar p\in(0,1)$. Apply Lemma~\ref{lem:index} with $A=A_*(v)\ge1$ and
$H=H_{\ell,t}>2$. By \eqref{eq:budget}, the validator
and Lemma~\ref{lem:index} use the same logarithmic factor
$\Lambda_h=\Lambda^{\rm EB}_{\ell,t,h}
=\log((\pi^6/108)H_{\ell,t}(h+1)^2)$.
Hence the index $Q$ given by the lemma satisfies
\begin{equation}\label{ineq-eb-sample-lb-and-upper-bd}
 m_Q\ge36A_*(v)\Lambda_Q,\qquad m_Q\le\mathcal M_{\ell,t}(v).
\end{equation}
Since $H_{\ell,t}>2$ and $(h+1)^2\ge1$, we have
$\Lambda_h\ge\log(\pi^6/54)>\log 4$. Hence
\[
 \Lambda_{h+1}
 =\Lambda_h+2\log\left(\frac{h+2}{h+1}\right)
 \le\Lambda_h+2\log 2\le2\Lambda_h.
\]
Since $m_{h+1}=2m_h$, the ratio $m_h/\Lambda_h$
is nondecreasing. Thus the lower bound in
\eqref{ineq-eb-sample-lb-and-upper-bd} persists
for all $h\ge Q$. By definition of $A_*(v)$,
\[
36A_*(v)=\max\left\{
256r_\sigma^2,\frac{1024r_\sigma v}{\eps^2}
\right\}.
\] 
Therefore, for every \(h\ge Q\), we have simultaneously
\begin{equation}
\underbrace{m_h\ge256r_\sigma^2\Lambda_h}_{\text{Eligibility condition}}
\quad \mbox{and} \quad
m_h\ge\frac{1024r_\sigma v\Lambda_h}{\eps^2}.\label{ineq-eb-eligibility-sufficient-sample-size}
\end{equation}
Hence, each such stage is eligible and $W_{m_h}\le2v$ implies
\[
\begin{aligned}
\rho_h^2
&=\frac{32r_\sigma W_{m_h}\Lambda_h}{m_h}
\le\frac{64r_\sigma v\Lambda_h}{m_h}
\le\frac{64\eps^2}{1024}
=\frac{\eps^2}{16} \implies \rho_h\leq \frac{\eps}{4}, 
\end{aligned}
\]
where in the second inequality we used the second bound in
\eqref{ineq-eb-eligibility-sufficient-sample-size}. On the event of Lemma~\ref{sm:eb-uniform}, we have
$W_{m_Q}\le2v$, so $\rho_Q\le\eps/4$. Thus the stopping
criterion is met by stage $Q$, giving $T\le Q$ and, by
cumulative sampling, $N^{\rm val}_{\ell,t}=m_T\le m_Q$. Since $T$ depends on the observed samples, a concentration
bound for a fixed stage alone would not suffice. However,
Lemma~\ref{sm:eb-uniform} bounds the estimation error
simultaneously at all eligible stages. Since $\rho_h=\infty$
at ineligible stages, the stopping stage $T$ is necessarily
eligible. Thus, on the same event,
$\norm{\bar Z_{m_T}}\le\rho_T\le\eps/4$, where the second
inequality follows from the stopping rule.
Lemma~\ref{lem:perturb} then gives (V2).

Set $T=\infty$ if the validator never stops. If $v=0$,
then $W_{m_h}=0$ almost surely at every stage. Since
$\rho_h=\infty$ at ineligible stages and $\rho_h=0$
at eligible ones, the validator stops at the first
eligible stage. Suppose now that $v>0$. As shown above,
for $h\ge Q$, $W_{m_h}\le2v$ implies $T\le h$.
Thus, for $j\ge0$, by \eqref{sm:upper}, the dyadic
sampling schedule and the eligibility of stage $Q$,
\[
  \Prob\{T>Q+j\}
  \le\Prob\{W_{m_{Q+j}}>2v\}
  \le e^{-2^jm_Q/(256r_\sigma^2)}
  \le e^{-2^j\Lambda_Q}.
\]
Letting $j\to\infty$ gives $\Prob\{T=\infty\}=0$,
establishing (V1). By cumulative sampling, at most $m_Q$ samples are drawn
through stage $Q$. Each subsequent stage $Q+j+1$ with $j\geq 0$ requires
$m_{Q+j+1}-m_{Q+j}=m_{Q+j}$ additional samples and is
reached only if $T>Q+j$. Taking expectations and using $m_{Q+j}=2^jm_Q$ together
with the preceding tail bound, we obtain
\begin{align*}
  \E N^{\rm val}_{\ell,t}
  &\le m_Q+\sum_{j\ge0}m_{Q+j}\Prob\{T>Q+j\}\\
  &\le m_Q\left(1+\sum_{j\ge0}2^j e^{-2^j\Lambda_Q}\right)\\
  &\le m_Q\left(1+e^{-\Lambda_Q}
      \sum_{j\ge0}(2e^{-\Lambda_Q})^j\right)
  =m_Q\left(1+\frac{e^{-\Lambda_Q}}{1-2e^{-\Lambda_Q}}\right)
  \le\tfrac32m_Q,
\end{align*}
where the third inequality follows from $2^j\ge j+1$,
and the last from $e^{-\Lambda_Q}\le1/4$, which also
ensures convergence of the geometric series.
\mgrev{When $v=0$, the validator stops at the first
eligible stage. Since stage $Q$ is eligible, $T\le Q$
and $N^{\rm val}_{\ell,t}\le m_Q$ almost surely.
Thus, in both cases, the claimed conditional expectation
bound follows from $m_Q\le\mathcal M_{\ell,t}(v)$
in \eqref{ineq-eb-sample-lb-and-upper-bd}.}
\end{proof}

For fixed $r_\sigma$ and $m_0$, we have
$A_*(v)=O(1+v/\eps^2)$, and the remaining factors in
$\mathcal M_{\ell,t}(v)$ are logarithmic. Thus,
Proposition~\ref{sm:eb-cost} yields a per-call validation
cost of $\widetilde O(1+s^2(x)/\eps^2)$, both with high probability and in conditional expectation. The early decisions of Remark~\ref{rem:early}
remain valid at eligible stages by \eqref{sm:eb-event}. They can only
reduce the cost, and the error bound at an early decision is $\rho_h$
in place of $\eps/4$.

\subsection{Certification and total cost}\label{app:sg-total}
\begin{corollary}[Certified stationarity under norm-sub-Gaussian noise]
\label{cor:sg}
Let Assumptions~\ref{ass:smooth} and~\ref{ass:oracle}
and condition~\eqref{sm:tail} hold.
Run Algorithm~\ref{alg:spectra} with the generators,
stepsizes, and restart schedule of Theorem~\ref{thm:main}
(assuming also Assumption~\ref{ass:mss} for VR)
and either validator of this appendix, with validation
samples independent of $\Gsig_{\ell,t}$ at each call.
Then, for every $\eps>0$, the method stops almost surely,
\[
 \Prob\{\norm{G_{\eta_{\rm out}}(x_{\rm out})}\le\eps\}
 \ge1-\bar p,
\]
and the expected cost bounds \eqref{eq:main-cost} hold
with unchanged generation costs and
\[
 C_\ell^{\rm val}=
 \begin{cases}
  \mathcal N_{\ell,R_\ell}(\sv^2)
  & \text{for Bennett},\\
  \tfrac32\mathcal M_{\ell,R_\ell}(\sv^2)
  & \text{for EB},
 \end{cases}
\]
where $\mathcal N_{\ell,R_\ell}(\sv^2)$ and
$\mathcal M_{\ell,R_\ell}(\sv^2)$ are defined in
\eqref{sm:cost} and Proposition~\ref{sm:eb-cost},
respectively.
\end{corollary}
\begin{proof}
Propositions~\ref{prop:psg} and~\ref{prop:vr} do not
require Assumption~\ref{ass:bounded} and thus still establish Condition~\ref{cond:G}.
Propositions~\ref{sm:prop} and~\ref{sm:eb-cost} establish
Condition~\ref{cond:V} with the same failure budgets
\eqref{eq:budget}. Almost-sure termination and the
stationarity guarantee follow from
Theorem~\ref{thm:abstract}(i)--(ii).

\mgrev{The per-call expectation bounds $\mathcal N_{\ell,t}(w)$
and $\tfrac32\mathcal M_{\ell,t}(w)$ in
Propositions~\ref{sm:prop} and~\ref{sm:eb-cost},
respectively, are nondecreasing in $w$ and $t$.
Since $s^2(x)\le\sv^2$ and $t\le R_\ell$, these
propositions give
$\E[N^{\rm val}_{\ell,t}\mid\Gsig_{\ell,t}]
\le C_\ell^{\rm val}$.
The tower property and $\cF_{\ell,t}\subset\Gsig_{\ell,t}$
then yield
$\E[N^{\rm val}_{\ell,t}\mid\cF_{\ell,t}]
\le C_\ell^{\rm val}$ on $\run_{\ell,t}$.
Theorem~\ref{thm:abstract}(iii) and
Corollary~\ref{cor:linear} now yield \eqref{eq:main-cost}.
The series are finite since the generation cost bounds
grow geometrically and the validation cost bounds
at most logarithmically in $\ell$.}
\end{proof}

\subsection{Dependence on the problem parameters}\label{app:sg-orders}
We make explicit the dependence of the expected costs on
the tolerance, noise variance, dimension, and failure
probability. Write
\begin{equation}\label{def-J-hv}
 J:=\bar\ell+1,\qquad
 \Lambda_J:=\log\frac{(d+1)J^4}{\bar p},
 \qquad h_{\rm v}:=H(\sv^2),
\end{equation}
where $H$ is defined in \eqref{sm:cost}. Recall from
\eqref{eq:proxies} that
\[
 \bar\ell=\left\lceil
 \log_{1/\gamma}
 \max\left\{1,\frac{L}{L_0},\frac{\sigma}{\sigma_0}\right\}
 \right\rceil.
\]
The implied constants depend only on
$\gamma,\gamma_{\rm v},c,r_\sigma$ and $m_0$.
When the initial proxies are assumed to be within
fixed factors of $L$ and $\sigma$, these constants
may also depend on those factors.

\subsubsection{Validation cost} \mgrev{We first examine how the per-call validation bounds
depend on the level $\ell$ and trial $t$.
By \eqref{eq:budget}, the logarithmic factors for
the Bennett and EB validators are, respectively,
\begin{align}
 \Lambda_{\ell,t,h}
 &=\log\frac{6(d+1)}{\delta_{\ell,t,h}}
 =\log\left(\frac{\pi^6}{36}
 \frac{(d+1)(\ell+1)^2t^2(h+1)^2}{\bar p}\right), \label{eq-Lambda-bennett-appendix}\\
 \Lambda^{\rm EB}_{\ell,t,h}
 &=\log\frac{2(d+1)}{\delta_{\ell,t,h}}
 =\log\left(\frac{\pi^6}{108}
 \frac{(d+1)(\ell+1)^2t^2(h+1)^2}{\bar p}\right).\label{eq-Lambda-EB-appendix}
\end{align}
Both $\Lambda_{\ell,t,h}$ and  $\Lambda^{\rm EB}_{\ell,t,h}$ depend on $(\ell,t)$ only through
$H_{\ell,t}=(d+1)(\ell+1)^2t^2/\bar p$.
Since $q_{\rm acc}>1/4$, the linear restart schedule
gives $R_\ell=O(\ell+1)$ uniformly in $\bar p$.
Consequently, relative to the first trial $(0,1)$,
the largest increase in either logarithmic factor
at level $\ell$ is
\[
 \log\frac{H_{\ell,R_\ell}}{H_{0,1}}
 =2\log(\ell+1)+2\log R_\ell
 \le 4\log(\ell+1)+O(1).
\]
Since $R_\ell\le C_\gamma(\ell+1)$
for some constant $C_\gamma$ depending only on $\gamma$,
\[
 H_{\ell,R_\ell}
 \le\frac{C_\gamma^2(d+1)(\ell+1)^4}{\bar p}.
\]
Therefore, 
$$\log H_{\ell,R_\ell}\le\Lambda_J +2\log C_\gamma = \Lambda_J + O(1) 
 \quad \mbox{for} \quad \ell\le\bar\ell. $$
Similarly, for $\ell=\bar\ell+j$ with $j\geq 0$, using $J+j\le J(j+1)$ gives the bound
\[
\begin{aligned}
\log H_{\ell,R_\ell}
&\le\log\left(
\frac{C_\gamma^2(d+1)J^4(j+1)^4}{\bar p}
\right)= \Lambda_J
+4\log(j+1)
+O(1).
\end{aligned}
\]
The additional logarithmic term is summable against
the rapidly decaying restart weights in \eqref{eq:frakT}. Since $R_{\bar\ell+j}\leq C_\gamma J(j+1)$, the contribution
of the additional logarithmic term to the weighted
sum in \eqref{eq:frakT} satisfies
\[
 \sum_{j\ge0}R_{\bar\ell+j}\log(j+1)
 \gamma^{j(2\bar\ell+j+1)}
 \le C_\gamma J\sum_{j\ge0}(j+1)\log(j+1)
 \gamma^{j(j+1)}
 =O(J),
\]
where the series converges because $0<\gamma<1$.}
\mgrev{We now derive the total expected validation costs from
the per-call bounds in Propositions~\ref{sm:prop}
and~\ref{sm:eb-cost}.

\emph{Bennett validation.}
By Proposition~\ref{sm:prop} and \eqref{sm:batch},
\[
 C_\ell^{\rm val}
 =(h_{\rm v}+4)
 \ceil{\Lambda_{\ell,R_\ell,h_{\rm v}}D_{h_{\rm v}}}+2.
\]
Applying the bound on $u_H^2$ derived immediately after
the proof of Proposition~\ref{sm:prop} with $v=\sv^2$ gives
\[
 u_{h_{\rm v}}^2
 \le\max\left\{\sigma_{{\rm v},0}^2,
 \frac{2\sv^2}{(1+c)\gamma_{\rm v}^4}\right\}.
\]
Hence, by \eqref{sm:batch}, for fixed
$r_\sigma,c,\gamma_{\rm v}$,
\[
 D_{h_{\rm v}}
 =O\left(1+
 \frac{\sigma_{{\rm v},0}^2+\sv^2}{\eps^2}\right).
\]
Moreover, by \eqref{eq-Lambda-bennett-appendix},
$\Lambda_{\ell,R_\ell,h_{\rm v}}
=\log H_{\ell,R_\ell}+2\log(h_{\rm v}+1)+O(1)$.
Consequently,
\[
 C_\ell^{\rm val}
 =O\left(
 (h_{\rm v}+1)
 \left(1+\frac{\sigma_{{\rm v},0}^2+\sv^2}{\eps^2}\right)
 \bigl[\log H_{\ell,R_\ell}+\log(h_{\rm v}+1)\bigr]
 \right).
\]

\emph{Empirical Bernstein validation.}
Writing $A=A_*(\sv^2)$, Proposition~\ref{sm:eb-cost}
gives
\[
 C_\ell^{\rm val}
 =\tfrac32\left\{m_0+128A
 \bigl[6+\log H_{\ell,R_\ell}
       +2\log\log(e+A)\bigr]\right\}.
\]
For fixed $r_\sigma$, we have $A=O(1+\sv^2/\eps^2)$
and hence
\[
 \log\log(e+A)
 \le\log\log\left(e+\frac{\sv^2}{\eps^2}\right)+O(1).
\]
Since $\log H_{\ell,R_\ell}\ge\log 2$, the additive
constant can be absorbed into this term, yielding
\[
 C_\ell^{\rm val}
 =O\left(
 \left(1+\frac{\sv^2}{\eps^2}\right)
 \left[\log H_{\ell,R_\ell}
 +\log\log\left(e+\frac{\sv^2}{\eps^2}\right)\right]
 \right).
\]

\emph{Total validation cost.}
Both per-call bounds have the form
$C_\ell^{\rm val}=O(a[\log H_{\ell,R_\ell}+b])$,
where $a>0$ and $b\ge0$ are independent of $\ell$.
Since $\sum_{\ell<\bar\ell}R_\ell=O(J^2)$,
the preceding logarithmic and restart-weight estimates
give
\begin{align*}
 \sum_{\ell<\bar\ell}R_\ell C_\ell^{\rm val}
 =O\bigl(J^2a[\Lambda_J+b]\bigr),\quad
 \mathfrak T_\gamma(\bar\ell;C^{\rm val})
 =O\bigl(Ja[\Lambda_J+b]\bigr).
\end{align*}
For either validator, the expected total number of
validation samples per run is
\[
 \E N_{\rm val}
 =\E\left[
 \sum_{\ell\ge0}\sum_{t=1}^{R_\ell}
 \mathbf 1_{\run_{\ell,t}}N^{\rm val}_{\ell,t}
 \right],
\]
where the indicator restricts the sum to executed trials.
The expectation is over all algorithmic randomness,
including candidate generation, which affects both the
number and the cost of validation calls. Combining the
preceding estimates with \eqref{eq:main-cost} and using
$J\ge1$, we obtain
\begin{align*}
 \E N_{\rm val}^{\rm Ben}
 &=O\left(
 J^2(h_{\rm v}+1)
 \left(1+\frac{\sigma_{{\rm v},0}^2+\sv^2}{\eps^2}\right)
 \bigl[\Lambda_J+\log(h_{\rm v}+1)\bigr]
 \right),\\
 \E N_{\rm val}^{\rm EB}
 &=O\left(
 J^2\left(1+\frac{\sv^2}{\eps^2}\right)
 \left[\Lambda_J+
 \log\log\left(e+\frac{\sv^2}{\eps^2}\right)\right]
 \right).
\end{align*}

To clarify the dependence on the initial variance proxy,
recall from \eqref{def-J-hv} that $h_{\rm v}=H(\sv^2)$.
Substituting $u_h^2=\sigma_{{\rm v},0}^2\gamma_{\rm v}^{-2h}$
and $w=\sv^2$ into \eqref{sm:cost} yields
\[
 h_{\rm v}
 =\ceil{\frac{\log\max\left\{1,
 \frac{2\sv^2}{(1+c)\gamma_{\rm v}^2\sigma_{{\rm v},0}^2}
 \right\}}{2\log(1/\gamma_{\rm v})}}
 =O\left(\log\left(e+
 \frac{\sv^2}{\sigma_{{\rm v},0}^2}\right)\right).
\]
Thus, the number of proxy increases required to reach
the threshold in \eqref{sm:cost} grows only logarithmically
with the degree of variance underestimation. Overestimating
the variance, however, can increase the Bennett cost
through the term $\sigma_{{\rm v},0}^2/\eps^2$.
EB avoids this dependence by adapting its sample size
to the empirical variance at each candidate.

To make the dependence on $\sigma^2$, $\eps$, $d$, and
$\bar p$ explicit, observe that $\sv^2\le\sigma^2$ and
\[
 \sigma_{{\rm v},0}^2+\sv^2
 \le2\max\{\sigma^2,\sigma_{{\rm v},0}^2\}.
\]
Since $J$ and $h_{\rm v}$ grow at most logarithmically
with the degree of proxy underestimation and
$\Lambda_J=\log((d+1)/\bar p)+4\log J$, the preceding
bounds simplify to
\begin{align*}
 \E N_{\rm val}^{\rm Ben}
 &=\widetilde O\left(
 \left(1+
 \frac{\max\{\sigma^2,\sigma_{{\rm v},0}^2\}}{\eps^2}
 \right)\log\frac{d+1}{\bar p}
 \right),\\
 \E N_{\rm val}^{\rm EB}
 &=\widetilde O\left(
 \left(1+\frac{\sigma^2}{\eps^2}\right)
 \log\frac{d+1}{\bar p}
 \right).
\end{align*}
Here $\widetilde O$ suppresses the logarithmic factors
arising from the proxy searches and the iterated
logarithm in the EB bound. \mgrev{Thus, up to these factors, the terms proportional to
$\eps^{-2}$ in the expected validation cost bounds
grow at most linearly in $\sigma^2$ for EB and in
$\max\{\sigma^2,\sigma_{{\rm v},0}^2\}$ for Bennett.
Both bounds depend logarithmically on the dimension
and the inverse failure probability}.
}

\subsubsection{Generation cost}\label{app:sg-generation}
The generator bounds remain unchanged under
\eqref{sm:tail}. For either generator,
$C^{\rm gen}_{\bar\ell+j}\le
\gamma^{-3j}C^{\rm gen}_{\bar\ell}$.
Since $R_{\bar\ell+j}=O(J(j+1))$ uniformly in $\bar p$,
the rapidly decaying weights in \eqref{eq:frakT} give
$\mathfrak T_\gamma(\bar\ell;C^{\rm gen})
=O(JC^{\rm gen}_{\bar\ell})$.
Combining this estimate with \eqref{eq:fb-expanded}
and \eqref{eq:vr-expanded} in \eqref{eq:main-cost}
yields
\begin{align*}
 \E N_{\rm gen}^{\rm PSG}
 &=O\left(
 J^2+J\frac{\Delta_0\widehat L+\widehat\sigma^2}{\eps^2}
 +J\frac{\Delta_0\widehat L\widehat\sigma^2}{\eps^4}
 \right),\\
 \E N_{\rm gen}^{\rm VR}
 &=O\left(
 J^2+J\frac{\Delta_0\widehat L+\widehat\sigma^2}{\eps^2}
 +J\frac{\Delta_0\widehat L\widehat\sigma}{\eps^3}
 \right).
\end{align*}
\mgrev{To make the dependence on the initial proxies
explicit, define
$$\kappa:=\max\{1,L/L_0,\sigma/\sigma_0\},$$
which measures the degree of underestimation of the
smoothness and noise constants. By \eqref{eq:proxies},
$\bar\ell=\ceil{\log_{1/\gamma}\kappa}$, so that
$\kappa\le\gamma^{-\bar\ell}<\kappa/\gamma$.
Consequently,
\[
 J=O(1+\log\kappa),\qquad
 \widehat L\le L_0\kappa/\gamma,\qquad
 \widehat\sigma\le\sigma_0\kappa/\gamma.
\]
Substituting these estimates into the preceding bounds
gives
\begin{align*}
 \E N_{\rm gen}^{\rm PSG}
 &=\widetilde O\left(
 1+\frac{\Delta_0L_0\kappa+\sigma_0^2\kappa^2}{\eps^2}
 +\frac{\Delta_0L_0\sigma_0^2\kappa^3}{\eps^4}
 \right),\\
 \E N_{\rm gen}^{\rm VR}
 &=\widetilde O\left(
 1+\frac{\Delta_0L_0\kappa+\sigma_0^2\kappa^2}{\eps^2}
 +\frac{\Delta_0L_0\sigma_0\kappa^2}{\eps^3}
 \right),
\end{align*}
where $\widetilde O$ suppresses only logarithmic factors
in $\kappa$. These bounds hold for arbitrary positive
initial proxies, uniformly in $\bar p$, and have no
explicit dependence on $d$.}

\mgrev{Consider first the initialization $L_0=\sigma_0=1$,
which requires no prior estimates of either constant.
Then $\kappa=\max\{1,L,\sigma\}$ and
$\kappa\le\widehat L=\widehat\sigma<\kappa/\gamma$
by \eqref{eq:proxies}. Hence, as $\eps\downarrow0$,
\begin{align*}
 \E N_{\rm gen}^{\rm PSG}
 &=\widetilde O\left(
 \Delta_0\max\{1,L,\sigma\}^3\eps^{-4}\right),\\
 \E N_{\rm gen}^{\rm VR}
 &=\widetilde O\left(
 \Delta_0\max\{1,L,\sigma\}^2\eps^{-3}\right).
\end{align*}
The cubic dependence on $\sigma$ for PSG arises when
$\sigma>\max\{1,L\}$. Since both proxies increase
together, the iteration horizon contributes one power
of $\sigma$ and the batch size contributes two,
by \eqref{eq:psg-params}. When $\sigma\le\max\{1,L\}$,
both bounds are independent of $\sigma$ for fixed $L$.}

\mgrev{Suppose now that the initial proxies approximate
$L$ and $\sigma$ within prescribed relative errors,
\[
 |L_0-L|\le\tau_L L,\qquad
 |\sigma_0-\sigma|\le\tau_\sigma\sigma,
 \qquad 0\le\tau_L,\tau_\sigma<1.
\]
Setting $\tau:=\max\{\tau_L,\tau_\sigma\}$ gives
\[
 \kappa\le\frac1{1-\tau},\qquad
 \widehat L\le\frac{1+\tau}{\gamma(1-\tau)}L,
 \qquad
 \widehat\sigma\le\frac{1+\tau}{\gamma(1-\tau)}\sigma.
\]
Thus, for fixed $\tau$ and $\gamma$, $J=O(1)$,
and the leading generation bounds as $\eps\downarrow0$
become
\[
 \E N_{\rm gen}^{\rm PSG}
 =O(\Delta_0L\sigma^2\eps^{-4}),\qquad
 \E N_{\rm gen}^{\rm VR}
 =O(\Delta_0L\sigma\eps^{-3}).
\]
The same orders hold whenever both initial proxies
are within fixed factors of their respective constants.
For example, with relative errors of at most $20\%$
and $\gamma=1/2$, the first safe level satisfies
$\bar\ell\le1$. Thus, even approximate initial estimates
suffice to recover the classical dependence on the
noise variance. Under mean-square smoothness, variance
reduction improves the leading dependence on both
the inverse tolerance and the noise standard deviation.}

Adding the corresponding generation and validation
bounds gives the total expected cost for each of the
four generator--validator pairings. The extension to
norm-sub-Gaussian noise therefore preserves a central
feature of \SPECTRA{}. The logarithmic dependence on
$d$ and $1/\bar p$ enters only the validation cost,
which, for fixed $d$ and $\bar p$, remains of lower
order in $\eps$ than the generation cost.
\section*{Disclosure on AI Use}
The authors developed the main algorithmic ideas (such as
the generation and validation framework) without the use
of generative AI. They used AI tools to assist with literature
searches, drafting and revising mathematical statements and
proofs, editing wording, implementing and running experiments,
and reviewing the manuscript. The authors assume responsibility
for all content.\looseness=-1

\bibliographystyle{plain}
\bibliography{references}

\begin{thebibliography}{10}

\bibitem{aolaritei2025}
Liviu Aolaritei and Michael~I. Jordan.
\newblock Stopping rules for stochastic gradient descent via anytime-valid
  confidence sequences.
\newblock Preprint,
  \href{https://arxiv.org/abs/2512.13123v5}{arXiv:2512.13123v5}, 2026.

\bibitem{arjevani2023}
Yossi Arjevani, Yair Carmon, John~C. Duchi, Dylan~J. Foster, Nathan Srebro, and
  Blake Woodworth.
\newblock Lower bounds for non-convex stochastic optimization.
\newblock {\em Math. Program.}, 199:165--214, 2023.

\bibitem{armijo1966}
Larry Armijo.
\newblock Minimization of functions having {L}ipschitz continuous first partial
  derivatives.
\newblock {\em Pacific J. Math.}, 16:1--3, 1966.

\bibitem{attia2023}
Amit Attia and Tomer Koren.
\newblock {SGD} with {AdaGrad} stepsizes: Full adaptivity with high probability
  to unknown parameters, unbounded gradients and affine variance.
\newblock In {\em Proc. 40th Int. Conf. Mach. Learn., PMLR 202}, pages
  1147--1171, 2023.

\bibitem{attia2024}
Amit Attia and Tomer Koren.
\newblock How free is parameter-free stochastic optimization?
\newblock In {\em Proc. 41st Int. Conf. Mach. Learn., PMLR 235}, pages
  2009--2034, 2024.

\bibitem{audibert2009}
Jean-Yves Audibert, R{\'e}mi Munos, and Csaba Szepesv{\'a}ri.
\newblock Exploration--exploitation tradeoff using variance estimates in
  multi-armed bandits.
\newblock {\em Theoret. Comput. Sci.}, 410:1876--1902, 2009.

\bibitem{aybat2026sgdab}
Necdet~Serhat Aybat, Qiushui Xu, Xuan Zhang, and Mert G{\"u}rb{\"u}zbalaban.
\newblock A stochastic {GDA} method with backtracking for solving nonconvex
  concave minimax problems.
\newblock Preprint,
  \href{https://arxiv.org/abs/2403.07806v2}{arXiv:2403.07806v2}, 2026.

\bibitem{bandeira2014}
Afonso~S. Bandeira, Katya Scheinberg, and Lu{\'i}s~N. Vicente.
\newblock Convergence of trust-region methods based on probabilistic models.
\newblock {\em SIAM J. Optim.}, 24:1238--1264, 2014.

\bibitem{bayraksan2011}
G{\"u}zin Bayraksan and David~P. Morton.
\newblock A sequential sampling procedure for stochastic programming.
\newblock {\em Oper. Res.}, 59:898--913, 2011.

\bibitem{beck2017}
Amir Beck.
\newblock {\em First-Order Methods in Optimization}.
\newblock SIAM, Philadelphia, 2017.

\bibitem{beck2009}
Amir Beck and Marc Teboulle.
\newblock A fast iterative shrinkage-thresholding algorithm for linear inverse
  problems.
\newblock {\em SIAM J. Imaging Sci.}, 2:183--202, 2009.

\bibitem{blanchet2019}
Jose Blanchet, Coralia Cartis, Matt Menickelly, and Katya Scheinberg.
\newblock Convergence rate analysis of a stochastic trust-region method via
  supermartingales.
\newblock {\em INFORMS J. Optim.}, 1:92--119, 2019.

\bibitem{bollapragada2018}
Raghu Bollapragada, Richard Byrd, and Jorge Nocedal.
\newblock Adaptive sampling strategies for stochastic optimization.
\newblock {\em SIAM J. Optim.}, 28:3312--3343, 2018.

\bibitem{borkan2019}
Daniel Borkan, Lucas Dixon, Jeffrey Sorensen, Nithum Thain, and Lucy Vasserman.
\newblock Nuanced metrics for measuring unintended bias with real data for text
  classification.
\newblock In {\em Companion Proc. 2019 World Wide Web Conf.}, pages 491--500,
  2019.

\bibitem{bottou2018}
L{\'e}on Bottou, Frank~E. Curtis, and Jorge Nocedal.
\newblock Optimization methods for large-scale machine learning.
\newblock {\em SIAM Rev.}, 60:223--311, 2018.

\bibitem{BoucheronLugosiMassart}
St{\'e}phane Boucheron, G{\'a}bor Lugosi, and Pascal Massart.
\newblock {\em Concentration Inequalities: A Nonasymptotic Theory of
  Independence}.
\newblock Oxford University Press, Oxford, 2013.

\bibitem{byrd2012}
Richard~H. Byrd, Gillian~M. Chin, Jorge Nocedal, and Yuchen Wu.
\newblock Sample size selection in optimization methods for machine learning.
\newblock {\em Math. Program.}, 134:127--155, 2012.

\bibitem{cao2024}
Liyuan Cao, Albert~S. Berahas, and Katya Scheinberg.
\newblock First- and second-order high probability complexity bounds for
  trust-region methods with noisy oracles.
\newblock {\em Math. Program.}, 207:55--106, 2024.

\bibitem{cartis2018}
Coralia Cartis and Katya Scheinberg.
\newblock Global convergence rate analysis of unconstrained optimization
  methods based on probabilistic models.
\newblock {\em Math. Program.}, 169:337--375, 2018.

\bibitem{chen2018}
Ruobing Chen, Matt Menickelly, and Katya Scheinberg.
\newblock Stochastic optimization using a trust-region method and random
  models.
\newblock {\em Math. Program.}, 169:447--487, 2018.

\bibitem{dingSequential}
Anjie Ding, Francesco Rinaldi, and Luis~Nunes Vicente.
\newblock Sequential test sampling for stochastic derivative-free optimization.
\newblock {\em SIAM Journal on Optimization}.
\newblock To appear.

\bibitem{fang2018spider}
Cong Fang, Chris~Junchi Li, Zhouchen Lin, and Tong Zhang.
\newblock {SPIDER}: Near-optimal non-convex optimization via stochastic
  path-integrated differential estimator.
\newblock In {\em Adv. Neural Inf. Process. Syst. 31}, pages 689--699, 2018.

\bibitem{fang2018spiderextended}
Cong Fang, Chris~Junchi Li, Zhouchen Lin, and Tong Zhang.
\newblock {SPIDER}: Near-optimal non-convex optimization via stochastic path
  integrated differential estimator.
\newblock Extended Arxiv Version,
  \href{https://arxiv.org/abs/1807.01695v2}{arXiv:1807.01695v2}, 2018.

\bibitem{feurer2022autosklearn}
Matthias Feurer, Katharina Eggensperger, Stefan Falkner, Marius Lindauer, and
  Frank Hutter.
\newblock {Auto-Sklearn} 2.0: Hands-free {AutoML} via meta-learning.
\newblock {\em Journal of Machine Learning Research}, 23(261):1--61, 2022.

\bibitem{ghadimi2013}
Saeed Ghadimi and Guanghui Lan.
\newblock Stochastic first- and zeroth-order methods for nonconvex stochastic
  programming.
\newblock {\em SIAM J. Optim.}, 23:2341--2368, 2013.

\bibitem{ghadimi2016}
Saeed Ghadimi, Guanghui Lan, and Hongchao Zhang.
\newblock Mini-batch stochastic approximation methods for nonconvex stochastic
  composite optimization.
\newblock {\em Math. Program.}, 155:267--305, 2016.

\bibitem{gratton2018}
S.~Gratton, C.~W. Royer, L.~N. Vicente, and Z.~Zhang.
\newblock Complexity and global rates of trust-region methods based on
  probabilistic models.
\newblock {\em IMA J. Numer. Anal.}, 38(3):1579--1597, 2018.

\bibitem{ha2025complexity}
Yunsoo Ha, Sara Shashaani, and Raghu Pasupathy.
\newblock Complexity of zeroth- and first-order stochastic trust-region
  algorithms.
\newblock {\em SIAM J. Optim.}, 35(3):2098--2127, 2025.

\bibitem{jin2024}
Billy Jin, Katya Scheinberg, and Miaolan Xie.
\newblock High probability complexity bounds for adaptive step search based on
  stochastic oracles.
\newblock {\em SIAM J. Optim.}, 34:2411--2439, 2024.

\bibitem{jin2025sample}
Billy Jin, Katya Scheinberg, and Miaolan Xie.
\newblock Sample complexity analysis for adaptive optimization algorithms with
  stochastic oracles.
\newblock {\em Math. Program.}, 209:651--679, 2025.

\bibitem{kavis2022}
Ali Kavis, Kfir~Yehuda Levy, and Volkan Cevher.
\newblock High probability bounds for a class of nonconvex algorithms with
  {AdaGrad} stepsize.
\newblock In {\em International Conference on Learning Representations}, 2022.
\newblock \url{https://iclr.cc/virtual/2022/poster/7173}.

\bibitem{khaled2024}
Ahmed Khaled and Chi Jin.
\newblock Tuning-free stochastic optimization.
\newblock In {\em Proc. 41st Int. Conf. Mach. Learn., PMLR 235}, pages
  23622--23661, 2024.

\bibitem{kingma2015}
Diederik~P. Kingma and Jimmy Ba.
\newblock {Adam}: A method for stochastic optimization.
\newblock In {\em International Conference on Learning Representations}, 2015.
\newblock \url{https://arxiv.org/abs/1412.6980}.

\bibitem{lan2024}
Guanghui Lan, Tianjiao Li, and Yangyang Xu.
\newblock Projected gradient methods for nonconvex and stochastic smooth
  optimization: New complexities and auto-conditioned stepsizes.
\newblock Preprint,
  \href{https://arxiv.org/abs/2412.14291v3}{arXiv:2412.14291v3}, 2026.

\bibitem{levy2021}
Kfir Levy, Ali Kavis, and Volkan Cevher.
\newblock {STORM+}: Fully adaptive {SGD} with recursive momentum for nonconvex
  optimization.
\newblock In {\em Adv. Neural Inf. Process. Syst. 34}, pages 20571--20582,
  2021.

\bibitem{li2018hyperband}
Lisha Li, Kevin Jamieson, Giulia DeSalvo, Afshin Rostamizadeh, and Ameet
  Talwalkar.
\newblock {Hyperband}: A novel bandit-based approach to hyperparameter
  optimization.
\newblock {\em Journal of Machine Learning Research}, 18(185):1--52, 2018.

\bibitem{li2021page}
Zhize Li, Hongyan Bao, Xiangliang Zhang, and Peter Richt{\'a}rik.
\newblock {PAGE}: A simple and optimal probabilistic gradient estimator for
  nonconvex optimization.
\newblock In {\em Proc. 38th Int. Conf. Mach. Learn., PMLR 139}, pages
  6286--6295, 2021.

\bibitem{liu2023}
Zijian Liu, Ta~Duy Nguyen, Thien~Hang Nguyen, Alina Ene, and Huy Nguyen.
\newblock High probability convergence of stochastic gradient methods.
\newblock In {\em Proc. 40th Int. Conf. Mach. Learn., PMLR 202}, pages
  21884--21914, 2023.

\bibitem{mahsereci2017}
Maren Mahsereci and Philipp Hennig.
\newblock Probabilistic line searches for stochastic optimization.
\newblock {\em J. Mach. Learn. Res.}, 18:1--59, 2017.

\bibitem{markov2023}
Todor Markov, Chong Zhang, Sandhini Agarwal, Florentine Eloundou~Nekoul,
  Theodore Lee, Steven Adler, Angela Jiang, and Lilian Weng.
\newblock A holistic approach to undesired content detection in the real world.
\newblock {\em Proc. AAAI Conf. Artif. Intell.}, 37:15009--15018, 2023.

\bibitem{martinez2026}
Diego Martinez-Taboada and Aaditya Ramdas.
\newblock Empirical {B}ernstein in smooth {B}anach spaces.
\newblock {\em Ann. Appl. Probab.}, 36:2199--2236, 2026.

\bibitem{maurer2009}
Andreas Maurer and Massimiliano Pontil.
\newblock Empirical {B}ernstein bounds and sample variance penalization.
\newblock In {\em Proc. 22nd Annu. Conf. Learn. Theory (COLT)}, 2009.

\bibitem{mnih2008}
Volodymyr Mnih, Csaba Szepesv{\'a}ri, and Jean-Yves Audibert.
\newblock Empirical {B}ernstein stopping.
\newblock In {\em Proc. 25th Int. Conf. Mach. Learn.}, pages 672--679, 2008.

\bibitem{nguyen2017sarah}
Lam~M. Nguyen, Jie Liu, Katya Scheinberg, and Martin Tak{\'a}{\v c}.
\newblock {SARAH}: A novel method for machine learning problems using
  stochastic recursive gradient.
\newblock In {\em Proc. 34th Int. Conf. Mach. Learn., PMLR 70}, pages
  2613--2621, 2017.

\bibitem{nocedal2006}
Jorge Nocedal and Stephen~J. Wright.
\newblock {\em Numerical Optimization}.
\newblock Springer, New York, 2nd edition, 2006.

\bibitem{paquette2020}
Courtney Paquette and Katya Scheinberg.
\newblock A stochastic line search method with expected complexity analysis.
\newblock {\em SIAM J. Optim.}, 30:349--376, 2020.

\bibitem{patel2022}
Vivak Patel.
\newblock Stopping criteria for, and strong convergence of, stochastic gradient
  descent on {B}ottou--{C}urtis--{N}ocedal functions.
\newblock {\em Math. Program.}, 195:693--734, 2022.

\bibitem{pham2020}
Nhan~H. Pham, Lam~M. Nguyen, Dzung~T. Phan, and Quoc Tran-Dinh.
\newblock {ProxSARAH}: An efficient algorithmic framework for stochastic
  composite nonconvex optimization.
\newblock {\em J. Mach. Learn. Res.}, 21:1--48, 2020.

\bibitem{reimers2019}
Nils Reimers and Iryna Gurevych.
\newblock Sentence-{BERT}: Sentence embeddings using {S}iamese {BERT}-networks.
\newblock In {\em Proc. EMNLP-IJCNLP}, pages 3982--3992, 2019.

\bibitem{robbins1951}
Herbert Robbins and Sutton Monro.
\newblock A stochastic approximation method.
\newblock {\em Ann. Math. Statist.}, 22:400--407, 1951.

\bibitem{Tropp2012}
Joel~A. Tropp.
\newblock User-friendly tail bounds for sums of random matrices.
\newblock {\em Found. Comput. Math.}, 12:389--434, 2012.

\bibitem{vaswani2019}
Sharan Vaswani, Aaron Mishkin, Issam Laradji, Mark Schmidt, Gauthier Gidel, and
  Simon Lacoste-Julien.
\newblock Painless stochastic gradient: Interpolation, line-search, and
  convergence rates.
\newblock In {\em Adv. Neural Inf. Process. Syst. 32}, 2019.

\bibitem{wang2025slam}
Qi~Wang, Uday~V. Shanbhag, and Yue Xie.
\newblock A stochastic linesearch method ({SLAM}) for minimizing expectation
  residuals.
\newblock Preprint,
  \href{https://arxiv.org/abs/2512.14979v2}{arXiv:2512.14979v2}, 2026.

\bibitem{wang2020minilm}
Wenhui Wang, Furu Wei, Li~Dong, Hangbo Bao, Nan Yang, and Ming Zhou.
\newblock {MiniLM}: Deep self-attention distillation for task-agnostic
  compression of pre-trained transformers.
\newblock In {\em Adv. Neural Inf. Process. Syst. 33}, pages 5776--5788, 2020.

\bibitem{wang2019spiderboost}
Zhe Wang, Kaiyi Ji, Yi~Zhou, Yingbin Liang, and Vahid Tarokh.
\newblock {SpiderBoost} and momentum: Faster variance reduction algorithms.
\newblock In {\em Adv. Neural Inf. Process. Syst. 32}, 2019.

\bibitem{ward2020}
Rachel Ward, Xiaoxia Wu, and L{\'e}on Bottou.
\newblock {AdaGrad} stepsizes: Sharp convergence over nonconvex landscapes.
\newblock {\em J. Mach. Learn. Res.}, 21:1--30, 2020.

\bibitem{yu2026reshuffling}
Hengxu Yu and Xiao Li.
\newblock High probability guarantees for random reshuffling.
\newblock Preprint,
  \href{https://arxiv.org/abs/2311.11841v4}{arXiv:2311.11841v4}, 2026.

\bibitem{yuan2025}
Ganzhao Yuan.
\newblock Adaptive {L}ipschitz-free proximal gradient methods for stochastic
  composite nonconvex optimization.
\newblock Preprint,
  \href{https://arxiv.org/abs/2502.21099v5}{arXiv:2502.21099v5}, 2026.

\bibitem{zhang2018}
Hongyi Zhang, Moustapha Cisse, Yann~N. Dauphin, and David Lopez-Paz.
\newblock {mixup}: Beyond empirical risk minimization.
\newblock In {\em International Conference on Learning Representations}, 2018.
\newblock \url{https://openreview.net/forum?id=r1Ddp1-Rb}.

\end{thebibliography}
\end{document}